\documentclass[11pt,letterpaper]{article}
\usepackage[margin=1in]{geometry}
\usepackage[T1]{fontenc}
\usepackage{lmodern,microtype}
\usepackage{amsfonts,amsmath,amssymb,amsthm,aliascnt}
\usepackage{mathtools,bm,mathrsfs,mleftright}
\usepackage{enumitem,autobreak,needspace,graphicx,longtable,placeins}
\usepackage[numbers,square,sort&compress]{natbib}
\usepackage{xcolor}
\definecolor{ink}{HTML}{174C70}
\usepackage[colorlinks,allcolors=ink,bookmarksnumbered]{hyperref}
\usepackage[nameinlink,noabbrev]{cleveref}
\crefname{theorem}{Theorem}{Theorems}
\Crefname{theorem}{Theorem}{Theorems}
\crefname{lemma}{Lemma}{Lemmas}
\Crefname{lemma}{Lemma}{Lemmas}
\crefname{corollary}{Corollary}{Corollaries}
\Crefname{corollary}{Corollary}{Corollaries}
\crefname{proposition}{Proposition}{Propositions}
\Crefname{proposition}{Proposition}{Propositions}
\crefname{definition}{Definition}{Definitions}
\Crefname{definition}{Definition}{Definitions}
\crefname{remark}{Remark}{Remarks}
\Crefname{remark}{Remark}{Remarks}
\crefname{example}{Example}{Examples}
\Crefname{example}{Example}{Examples}
\crefname{assumption}{Assumption}{Assumptions}
\Crefname{assumption}{Assumption}{Assumptions}
\crefname{condition}{Condition}{Conditions}
\Crefname{condition}{Condition}{Conditions}
\crefname{section}{Section}{Sections}
\Crefname{section}{Section}{Sections}
\crefname{subsection}{Subsection}{Subsections}
\Crefname{subsection}{Subsection}{Subsections}
\crefname{subsubsection}{Subsection}{Subsections}
\Crefname{subsubsection}{Subsection}{Subsections}

\crefformat{equation}{(#2#1#3)}
\crefrangeformat{equation}{(#3#1#4)--(#5#2#6)}
\crefmultiformat{equation}{(#2#1#3)}{ and (#2#1#3)}{, (#2#1#3)}{, and (#2#1#3)}

\newcommand{\R}{\mathbb{R}}
\newcommand{\E}{\mathbb{E}}

\newcommand{\bbP}{\mathbb{P}}

\newcommand{\caK}{\mathcal{K}}

\newcommand{\caX}{\mathcal{X}}
\newcommand{\caZ}{\mathcal{Z}}
\newcommand{\caL}{\mathcal{L}}

\renewcommand{\Pr}{\bbP}

\DeclareMathOperator{\Cov}{Cov}

\DeclareMathOperator{\sign}{sign}

\DeclareMathOperator{\Var}{Var}
\providecommand{\TV}{\mathrm{TV}}

\newcommand{\mfC}{\mathfrak{C}}

\newcommand{\pC}{\mfC^{(\kappa)}}
\newcommand{\pCt}{\pC_{\theta_0}}
\newcommand{\upC}{\mfC^{(\kappa,\lambda)}}

\providecommand{\norm}[1]{\left\lVert{#1}\right\rVert}

\providecommand{\ind}[1]{\mathbf{1}\{#1\}}

\newcommand{\pK}{\caK_\kappa^m(E_0)}

\theoremstyle{plain}
\newtheorem{theorem}{Theorem}[section]
\newaliascnt{lemma}{theorem}
\newtheorem{lemma}[lemma]{Lemma}
\aliascntresetthe{lemma}
\newaliascnt{corollary}{theorem}

\aliascntresetthe{corollary}

\theoremstyle{definition}
\newaliascnt{proposition}{theorem}
\newtheorem{proposition}[proposition]{Proposition}
\aliascntresetthe{proposition}
\newaliascnt{definition}{theorem}
\newtheorem{definition}[definition]{Definition}
\aliascntresetthe{definition}
\newaliascnt{remark}{theorem}

\aliascntresetthe{remark}

\newtheorem{assumption}{Assumption}

\allowdisplaybreaks[4]
\hypersetup{pdfauthor={T. Tony Cai and Yicheng Li},pdftitle={Exact Asymptotic Efficiency under Differential Privacy}}

\title{\bfseries\LARGE Exact Asymptotic Efficiency under Differential Privacy}
\author{T. Tony Cai\thanks{\raggedright Department of Statistics and Data Science, The Wharton School, University of Pennsylvania, Philadelphia, PA 19104, USA.
Corresponding author, \href{mailto:tcai@wharton.upenn.edu}{\texttt{tcai@wharton.upenn.edu}}.}
\and Yicheng Li\thanks{\raggedright KLATASDS-MOE, School of Statistics, East China Normal University, Shanghai 200062, China.
Email \href{mailto:ycli@sfs.ecnu.edu.cn}{\texttt{ycli@sfs.ecnu.edu.cn}}.}}
\date{\today}

\begin{document}
\maketitle
\begin{abstract}
Differential privacy changes both how precisely a population quantity can be estimated and which statistic is best to release. We determine exact local asymptotic minimax constants for differentiable targets in regular, fixed-dimensional models under quadratic loss and pure or approximate central differential privacy with vanishing privacy parameters.

We derive a limiting privacy profile that compares release laws even for perturbations outside the sampling model. When privacy dominates, the exact scalar constant over all private estimators is the squared total variation modulus times an explicit optimal noise variance. The same modulus determines the minimum sensitivity for matching the target to first order, and the corresponding noisy average attains the bound. At a fixed privacy scale, the leading constant can vary with the balance between the multiplicative and additive privacy terms.

When sampling and privacy errors are comparable, we characterize the exact constant through Gaussian count experiments. Privacy-preserving reconstruction from cell labels transfers the count lower bound to all private estimators, and calibrated count releases attain it. We recover the Fisher information bound when sampling dominates and give closed forms for bounded means, categorical contrasts, and joint stratified binary rates.

\end{abstract}

\section{Introduction}
\label{sec:introduction}

The growing use of individual-level data for scientific discovery and artificial intelligence has made privacy protection an integral part of statistical analysis. The 2020 U.S.\ Census redistricting release illustrates the challenge: the published counts must be accurate enough to inform the drawing of district boundaries while protecting respondents' confidentiality \citep{abowd2022_TopDown,abowd2023_ConfidentialityProtection}. For an agency publishing such counts, the practical question is how much precision it can retain under the required privacy protection.

Differential privacy (DP) formalizes this requirement by constraining the distribution of the release given the data, rather than the sampling distribution itself \citep{dwork2006_CalibratingNoise,dwork2014_AlgorithmicFoundations}. Under central DP, a trusted curator observes the full sample, but the release distributions must be sufficiently close for any two data sets that differ in one record. For a given sampling model, target, and loss, the question is how small the risk can be under this constraint.

Existing minimax bounds identify the order of the smallest attainable risk \citep{acharya2020_DifferentiallyPrivate,cai2021_CostPrivacy,asi2024_UniversallyInstanceOptimal}. The leading constant quantifies the risk more precisely and can distinguish procedures with the same rate. We determine the exact local asymptotic minimax risk under differential privacy. The main difficulty is that risk is evaluated within the sampling model, whereas privacy covers every single-record replacement, including those not represented by a change in the model parameter. We establish a lower bound over all private estimators and construct a procedure that attains it asymptotically while satisfying the original privacy guarantee at every sample size.

For example, consider estimating \(\theta\) near a fixed reference point \(\theta_0\) from \(n\) independent \(N(\theta,\sigma^2)\) observations with known \(\sigma>0\). The sample mean is efficient without privacy, but replacing one record can change it by an arbitrarily large amount. In contrast, the statistic
\[
  \varphi_{\mathrm{sign}}(x)
  =\sqrt{2\pi}\,\sigma\bigl(\mathbf{1}\{x\ge\theta_0\}-1/2\bigr)
\]
has expectation zero at \(\theta_0\), with derivative one there. A single replacement changes its empirical average by at most \(\sqrt{2\pi}\,\sigma/n\). Adding that average and calibrated noise to \(\theta_0\) attains the exact asymptotic constant when privacy dominates.
When sampling error and privacy noise are of the same order, the optimal constant must also account for the sampling variance of the statistic.

To compare such procedures, we specify the sampling model, the privacy guarantee, and the local minimax criterion.

\Needspace{12\baselineskip}
\subsection{Problem formulation}
\label{subsec:problem-formulation}

Let \(X_{1:n}=(X_1,\ldots,X_n)\) consist of independent draws from a law \(P_\theta\) on a standard Borel space \(\caX\), with unknown \(\theta\) in an open set \(\Theta\subset\R^p\). Write \(X\sim P_\theta\) for one draw and \(P_\theta^{\otimes n}\) for the sample law. The target is \(\psi(\theta)\), where \(\psi:\Theta\to\R^m\) and both dimensions \(p\) and \(m\) are fixed. For an estimate \(z\in\R^m\), the loss is \(\norm{z-\psi(\theta)}_W^2\), where \(\norm{u}_W^2=u^\top Wu\) for a fixed symmetric positive definite \(m\times m\) matrix \(W\).

Given data \(x_{1:n}=(x_1,\ldots,x_n)\), the curator draws the release from \(M(\cdot\mid x_{1:n})\) on a standard Borel space \(\caZ\). The mechanism \(M:\caX^n\rightsquigarrow\caZ\) is a Markov kernel: it specifies a probability law for each data set, and the probability of each measurable output event is a measurable function of the data. Two data sets are adjacent if they differ in at most one record. Every value in \(\caX\) is an allowed replacement, regardless of its probability under the model.

\Needspace{6\baselineskip}
\begin{definition}[\((\varepsilon,\delta)\)-differential privacy]
\label{def:epsilon-delta-dp}
For \(\varepsilon\ge0\) and \(\delta\in[0,1)\), a release \(M\) is \((\varepsilon,\delta)\)-differentially private if, for every ordered pair of adjacent data sets \(x_{1:n},x'_{1:n}\) and every measurable output event \(A\subseteq\caZ\),
\begin{equation}
\label{eq:epsilon-delta-dp}
  M(A\mid x_{1:n})
  \le
  e^\varepsilon M(A\mid x'_{1:n})+\delta.
\end{equation}
\end{definition}

The parameter \(\varepsilon\) controls the multiplier in the probability comparison, and \(\delta\) is an additive allowance. The guarantee is pure DP when \(\delta=0\); when \(\delta>0\), it is approximate DP. We write \((\varepsilon_n,\delta_n)\) for privacy parameters that may depend on the sample size \(n\).

We write \(\E_\theta\) and \(\Pr_\theta\) for expectation and probability under the sampling law, including the mechanism's randomness when relevant. Risk is expected loss. Post-processing a private release without further access to the data preserves its privacy guarantee, so we may take the estimate \(\widehat\psi_n\) itself as the release. For a nonempty parameter set \(\mathcal T\subseteq\Theta\), the minimax risk over private estimators is
\[
  \inf_{\widehat\psi_n:\,(\varepsilon_n,\delta_n)\text{-DP}}
  \sup_{\theta\in\mathcal T}
  \E_\theta\|\widehat\psi_n-\psi(\theta)\|_W^2.
\]
The infimum is over all private kernels with output in \(\R^m\). Dropping the privacy restriction in this expression gives the nonprivate benchmark for the same model, target, and loss.

To define the local benchmark, fix a reference point \(\theta_0\in\Theta\) at which \(\psi\) is differentiable. The estimator may depend on \(\theta_0\) but not on the unknown \(\theta\). At \(\theta_0\) alone, the constant release \(\psi(\theta_0)\) would give zero risk. We therefore take the supremum over a neighborhood of \(\theta_0\) whose radius tends to zero but grows relative to the error scale. Our global results instead address estimation without a known center, over a fixed parameter set or class of distributions.

\Needspace{7\baselineskip}
\subsection{Main results and our contributions}
\label{subsec:contributions}

The relative sizes of sampling and privacy errors determine the scale of the minimax risk, but not its leading constant. When privacy contributes at leading order, the constant is determined by a limiting experiment. Its \emph{privacy profile} constrains how release laws vary with the input. This constraint governs both the lower bound over all private estimators and the design of procedures that attain it.

Let \(\gamma_n=e^{\varepsilon_n}-1+\delta_n\) and \(\tau_n=n\gamma_n\), with \(\gamma_n\to0\) and \(\tau_n\to\infty\). The sampling scale is \(n^{-1/2}\), and the privacy scale is \(\tau_n^{-1}\). We assume that their squared ratio \(n\gamma_n^2\) has a limit in \([0,\infty]\). A zero limit means privacy dominates, an infinite limit means sampling dominates, and a finite positive limit gives the transition. We also assume that \((e^{\varepsilon_n}-1)/\gamma_n\), the fraction of \(\gamma_n\) contributed by the multiplicative term, converges to \(\kappa\in[0,1]\). Even at the same privacy scale, different values of \(\kappa\) can lead to different constants.

\Needspace{9\baselineskip}
\noindent\textbf{Exact scalar risk and the choice of statistic.}
Suppose \(n\gamma_n^2\to0\), the regularity and identifiability conditions in \cref{sec:privacy-regime} hold, and the scalar target has nonzero derivative at \(\theta_0\). On shrinking neighborhoods whose radii grow sufficiently slowly in units of \(\tau_n^{-1}\), \cref{thm:scalar-target-efficiency} shows that the minimax risk under ordinary squared-error loss is asymptotic to
\[
  \tau_n^{-2}d_{\psi,0}^{\,2}v_\kappa.
\]
Here \(d_{\psi,0}\) is the largest first-order change in the target per unit of total variation distance between sampling laws, and \(v_\kappa\) is the optimal noise variance at unit sensitivity under the profile.

For the lower bound, we restrict the limiting problem to a direction that attains \(d_{\psi,0}\). On that line, averaging over translations gives the sharp location bound without assuming an additive-noise form for the estimator (\cref{thm:line-profile-minimax}). To attain the bound with a noisy average, we match the derivative of the statistic's mean to that of the target in every model direction. Extending the target derivative without increasing its norm yields a statistic with the smallest range width \(d_{\psi,0}\) among those that meet this requirement (\cref{prop:linear-functional-sensitivity}). The estimator adds the average of the centered statistic and calibrated noise to the target value at the reference point.

For the Gaussian mean example, \(d_{\psi,0}=\sqrt{2\pi}\,\sigma\) is the range width of the sign statistic, so the normalized constant is \(2\pi\sigma^2 v_\kappa\) (\cref{prop:gaussian-location-contrast}).
At unit sensitivity the optimal noise variance is \(v_1=2\) in the pure-DP limit and \(v_0=1/12\) in the additive-only limit, which arises, for example, when \(\varepsilon_n=0\).
Under our scaling, \(\delta_n=O(n^{-1})\) gives \(\kappa=1\) and hence the pure-DP leading constant even if \(\delta_n>0\) (\cref{subsec:local-privacy-profile}).

\Needspace{4\baselineskip}
\noindent\textbf{The privacy profile and matching bounds over all estimators.}
The scalar calculation is an explicit solution to a more general minimax problem. We derive its privacy profile by comparing release laws under nearby populations using the finite-sample guarantee. The comparison retains the multiplicative and additive terms separately. It also applies to perturbations outside the model, although risk is evaluated only within it. \Cref{thm:privacy-regime-efficiency} characterizes the privacy-dominated constant for scalar and vector targets by optimizing over rules that are private on this larger space. Calibrated histograms implement these rules under the original finite-sample privacy guarantee.

\Needspace{4\baselineskip}
\noindent\textbf{The sampling--privacy transition.}
Under differentiability in quadratic mean and positive definite Fisher information, \cref{thm:all-regime-efficiency} gives the exact constant on the squared-error scale \(n^{-1}+\tau_n^{-2}\). The key step in the transition is to show that the Gaussian count benchmark gives a lower bound even for estimators that use the full sample. We reconstruct records from cell labels in a way that preserves replacement privacy and controls the change in risk. Calibrated count releases attain the resulting variational constant. At the endpoints, the theorem recovers the privacy-dominated constant and the classical Fisher information bound.

\noindent\textbf{Attainment without a known center.}
Under the compact-set conditions of \cref{thm:compact-regular-main}, a preliminary private estimate from a vanishing fraction of the sample selects a center for the local procedure applied to the remaining records. The worst-case ratio of the resulting normalized risk to the pointwise benchmark tends to one.

The applications in \cref{sec:model-examples} show what exact constants can reveal. For categorical contrasts, the exact sampling term depends on the label probabilities, while the privacy term depends only on the range of the contrast coefficients. For Gaussian location in the transition, we give the exact constant and the optimal clipping threshold within the class of averages of a fixed bounded statistic with independent additive noise. For joint stratified binary rates with known stratum proportions and diagonal loss, the exact constant shows how differently the sampling and privacy terms increase as a stratum becomes smaller.

\subsection{Related work}
\label{subsec:related-work}

Research on private estimation asks how much accuracy privacy permits and how to design procedures that approach those limits. We review the work most relevant to exact efficiency: minimax rates and lower-bound methods, the design of privacy noise, and efficiency under other privacy guarantees. For a broader review of private statistical inference, see \citet{cai2026_PrivacyCommunicationReview}.

\noindent\textbf{Rates and efficiency in central DP.}
\citet{cai2021_CostPrivacy} establish minimax rates for private mean estimation and linear regression. For pairwise comparisons, \citet{cai2026_PrivateRanking} obtain bounds that match up to constants for latent-score estimation in sup norm and for top-\(k\) recovery thresholds under edge-level and individual-level privacy in the regimes studied.

\citet{asi2024_UniversallyInstanceOptimal} use total variation to adapt to the underlying distribution when privacy dominates under pure DP. \citet{asi2025_SingleParameter} use private stability checks to calibrate noise to changes in a data-dependent statistic. Our focus is the leading minimax constant, including when the additive privacy parameter contributes at first order.

At the sampling-dominated endpoint, \citet{smith2011_PrivacyPreserving} shows that privatization can preserve an estimator's first-order distribution under suitable conditions.
For releasing the mean of a bounded data set under pure DP, \citet{kulesza2024_MeanEstimationa} obtain the leading error with additive noise under add--remove and replacement adjacency.
\citet{takakura2025_OptimalVariance} develop B{\'e}zier mechanisms for releasing empirical variances and covariances under add--remove DP.
\citet{takakura2026_InstanceOptimalMoment} derives dataset-dependent local minimax constants for empirical means, variances, and covariances under pure DP with add--remove adjacency.
For bounded empirical means, the worst-case constants of \citet{kulesza2024_MeanEstimationa} and \citet{takakura2026_InstanceOptimalMoment} agree in the small-\(\varepsilon\) limit with the pure-DP, privacy-dominated case of \cref{thm:bounded-mean-global-efficiency} under the same normalization.
Our population-mean result also accounts for sampling error and the additive privacy parameter.

\noindent\textbf{Privacy comparisons for lower bounds.}
\citet{acharya2020_DifferentiallyPrivate} develop private versions of Le Cam's, Fano's, and Assouad's methods. Their two-point argument couples the samples and uses group privacy, obtained by iterating the one-record inequality, to lower-bound testing error.
\citet{cai2023_ScoreAttack} take the inner product of the estimation error and the likelihood score of one record. Replacing that record with an independent draw lets them use privacy to bound the expected inner product. Their score attack gives minimax rate lower bounds for problems including generalized linear models and nonparametric regression.

For the exact constant, we instead retain inequalities between full release distributions under nearby sampling laws. The one-record step in \cref{lem:record-tv-contraction} uses the mixture comparison of \citet{balle2018_PrivacyAmplification}, who study privacy amplification via the hockey-stick divergence \(\sup_A(P(A)-\alpha Q(A))\), where \(P,Q\) are laws, \(\alpha\ge1\), and the supremum is over measurable events \(A\). Passing these inequalities to the limit keeps the two privacy terms separate and gives the constraint that determines the leading constant.

\noindent\textbf{Noise design and the choice of statistic.}
For a fixed statistic, the changes that one replacement can cause guide the choice of noise. This principle underlies \(K\)-norm and generalized staircase mechanisms \citep{hardt2009_GeometryDifferential,awan2021_StructureSensitivity,kulesza2025_GeneralStaircasea}. For a fixed scalar query under approximate DP, \citet[Theorems~6--7]{geng2020_TightAnalysis} obtain asymptotically sharp moment bounds in specified regimes using truncated Laplace noise. Tailored noise also yields private binomial tests and confidence intervals \citep{awan2019_DifferentiallyPrivate}. Work on testing-based privacy develops canonical noise laws and sharp bounds on how concentrated additive noise can be \citep{awan2023_CanonicalNoise,awan2024_OptimizingNoise}.

Our scalar result uses the known truncated Laplace family. Rather than fixing the query in advance, we choose a statistic of minimum replacement sensitivity among those whose means have the same derivative as the target. Its noisy average attains the sharp lower bound over all private estimators when privacy dominates (\cref{thm:scalar-target-efficiency}).

Clipping has precedents in robust location \citep{huber1964_RobustLocation,ruckdeschel2004_OptimalInfluence} and in private estimation of the sample mean \citep{huang2021_InstanceOptimalMean}. In our Gaussian population problem, clipping balances sampling variance against the noise needed for privacy, rather than contamination bias. \Cref{prop:gaussian-transition-bounds} gives the exact constant and the attaining clipping rule among averages of a fixed bounded statistic with independent additive noise.

\noindent\textbf{Efficiency under other privacy guarantees.}
Under \(\rho\)-zero-concentrated differential privacy (zCDP), the order-\(\alpha\) R\'enyi divergence between neighboring output laws is at most \(\rho\alpha\) for every \(\alpha>1\). \citet{cai2026_ExactEfficiencyZCDP} characterize the leading risk under this guarantee by optimizing over information matrices. Those matrices come from bounded statistics with controlled diameter when privacy dominates; the information region changes when sampling variation also matters. Our limiting constraint instead compares output probabilities for pairs of inputs at every distance. If \(\delta_n/\gamma_n\) has a positive limit, the comparison includes a distance-dependent additive term. The optimization is over private rules rather than information matrices.

Under local differential privacy (LDP), the analyst sees only privatized versions of individual records. \citet{rohde2020_GeometrizingRates} use a total variation modulus to determine minimax rates, and \citet{duchi2024_RightComplexity} use a local version of the modulus to characterize instance-specific rates. For sequentially interactive mechanisms at a fixed LDP level, \citet{steinberger2024_EfficiencyLocal} derives local asymptotic minimax bounds. In one dimension, the optimal asymptotic variance is the reciprocal of the supremum of Fisher information over private channels for one observation. In our central model, the privacy comparisons instead apply to the output laws of a mechanism that observes the entire sample.

\Needspace{11\baselineskip}
\subsection{Organization}
\label{subsec:organization}

\Cref{sec:privacy-regime} derives the limiting privacy profile and proves that calibrated histograms attain the benchmark when privacy dominates.
\Cref{sec:privacy-constants} solves the scalar problem by finding the optimal noise law and a statistic of minimum sensitivity.
\Cref{sec:extensions} incorporates sampling variation through Gaussian count experiments and treats attainment without a known center.
\Cref{sec:model-examples} applies the theory to Bernoulli probabilities, bounded means, categorical contrasts, Gaussian location contrasts, and stratified binary rates.
\Cref{sec:discussion} explains what the exact constants reveal about the choice of statistic and where the characterization remains variational.
The supplement begins with a guide to the proofs.
\Needspace{9\baselineskip}
\section{Exact Local Minimax Risk When Privacy Dominates}
\label{sec:privacy-regime}

This section characterizes the exact local asymptotic minimax risk for scalar and vector targets when the privacy constraint, rather than sampling variation, determines the leading error. Studying this regime first isolates the cost of privacy and provides a benchmark for the case in which both sources of error matter. We establish a lower bound over all private estimators and show that a procedure based on calibrated histograms attains the limiting constant.

The main difficulty is that privacy compares releases from neighboring data sets, whereas estimation requires distinguishing nearby populations. We first translate the record-level guarantee into a comparison of release laws under nearby populations. In the resulting limiting minimax problem, privacy constrains perturbations outside the model as well as within it, even though risk is evaluated only within the model.

To make precise when privacy dominates, recall \(\gamma_n\) and \(\tau_n\) from \cref{subsec:contributions}, and write \(\kappa_n\) for the fraction of \(\gamma_n\) contributed by the multiplicative term:
\begin{equation}
\label{eq:privacy-coordinates}
  \gamma_n=e^{\varepsilon_n}-1+\delta_n,
  \qquad
  \tau_n=n\gamma_n,
  \qquad
  \kappa_n=\frac{e^{\varepsilon_n}-1}{\gamma_n},
\end{equation}
with \(\kappa_n\) defined when \(\gamma_n>0\).
In \cref{eq:epsilon-delta-dp}, \(e^{\varepsilon_n}-1\) is the excess of the multiplier over one, and \(\delta_n\) is an additive allowance, not a probability of disclosure. Decreasing either privacy parameter strengthens the guarantee. Applying the inequality in both directions shows that replacing one record changes the probability of any output event by at most \(\gamma_n\): the excess multiplier \(e^{\varepsilon_n}-1\) is applied to a probability no larger than one.

We study local changes of order \(\tau_n^{-1}\), the privacy error scale derived in \cref{subsec:local-privacy-profile}. Throughout this section, assume
\begin{equation}
\label{eq:privacy-dominated-regime}
  \gamma_n \to0,
  \qquad
  \tau_n \to\infty,
  \qquad
  n\gamma_n^2 \to0,
  \qquad
  \kappa_n \to\kappa\in[0,1].
\end{equation}
The condition \(\tau_n\to\infty\) ensures that the privacy scale vanishes. Since \(\tau_n/\sqrt n=\sqrt n\,\gamma_n\to0\), the sampling scale \(n^{-1/2}\) is of smaller order than \(\tau_n^{-1}\). The parameter \(\kappa\) is the limiting share of \(\gamma_n\) due to the multiplicative term.

We measure the difference between two record laws \(P\) and \(Q\) by their total variation distance \(d_{\TV}(P,Q)=\sup_A|P(A)-Q(A)|\), where \(A\) ranges over measurable events. To describe local changes, let \(p_\theta\) be the density of \(P_\theta\) with respect to a common dominating measure \(\mu\). The following expansion at \(\theta_0\) specifies the score \(s_{\theta_0}:\caX\to\R^p\). Here \(L^1(\mu)\) is the space of integrable functions, and \(\|\cdot\|_2\) is the Euclidean norm.

\begin{assumption}[\(L^1\) regularity]
\label{ass:l1-regularity}
The density map \(\theta\mapsto p_\theta\) is Fr\'echet differentiable at \(\theta_0\) as an \(L^1(\mu)\)-valued map, with derivative \(t\mapsto(t^\top s_{\theta_0})p_{\theta_0}\).
Equivalently, as \(t\to0\),
\begin{equation}
\label{eq:local-l1-frechet-expansion}
\int
\left|
  p_{\theta_0+t}
  -p_{\theta_0}
  -(t^\top s_{\theta_0})p_{\theta_0}
\right|
\,d\mu
=o(\norm{t}_2).
\end{equation}
\end{assumption}

We use local identifiability in the first-order sense: distinct parameter directions give distinct first-order changes in the sampling law.

\begin{assumption}[First-order identifiability]
\label{ass:local-identifiability}
If \(h^\top s_{\theta_0}(X)=0\) \(P_{\theta_0}\)-almost surely, then \(h=0\).
\end{assumption}

We distinguish general perturbations of the observation law from changes generated by the model. Let \(E_0=L^1_0(P_{\theta_0})\) be the space of all integrable functions with mean zero under \(P_{\theta_0}\), identified up to \(P_{\theta_0}\)-almost sure equality. Equip it with the norm \(\norm{f}_{E_0}=\tfrac{1}{2}\E_{\theta_0}|f|\). We call \(E_0\) the observation tangent space. Its elements describe first-order density changes relative to \(P_{\theta_0}\): the mean-zero condition preserves total mass, and the norm measures how much mass moves.

Differentiating \(\int p_\theta\,d\mu=1\) using \cref{ass:l1-regularity} gives \(\E_{\theta_0}s_{\theta_0}(X)=0\). A parameter direction \(h\in\R^p\) therefore determines a first-order change \(\mathcal S h\in E_0\) in the observation law. For a target differentiable at \(\theta_0\), the same direction gives the first-order target change \(Jh\). The two maps are
\begin{equation}
\label{eq:score-target-maps}
  \mathcal{S}:\R^p \to E_0,
  \qquad
  h\mapsto \mathcal{S} h=h^\top s_{\theta_0},
  \qquad
  J:\R^p \to\R^m,
  \qquad
  h\mapsto Jh=D\psi(\theta_0)h.
\end{equation}
The first-order changes generated by varying the model parameter form the subspace \(\mathcal S(\R^p)\) of \(E_0\). Privacy comparisons extend to all of \(E_0\), whereas the risk is evaluated on the model subspace. The total variation size of the first-order change in direction \(h\) is
\begin{equation}
\label{eq:local-l1-geometry}
  q_0(h)
  =\norm{\mathcal{S} h}_{E_0}
  =\frac{1}{2}\E_{\theta_0} \left|h^\top s_{\theta_0}(X)\right|,
  \qquad h\in\R^p.
\end{equation}
By the \(L^1\) expansion, \(q_0(h)\) is the limit of \(d_{\TV}(P_{\theta_0+th},P_{\theta_0})/|t|\) as \(t\to0\). Under \cref{ass:local-identifiability}, \(q_0\) is a norm on the parameter directions and defines the shape of the local neighborhoods. To translate the size of a population change into a bound on estimation accuracy, we next compare the corresponding release laws.

\subsection{The limiting privacy profile}
\label{subsec:local-privacy-profile}

For a mechanism \(M\) and a record law \(P\) on \(\caX\), write \(\caL_P^M=M\circ P^{\otimes n}\) for the release law under \(n\) independent draws from \(P\). We compare \(\caL_P^M\) and \(\caL_Q^M\) by replacing the sampling law \(Q\) by \(P\) one coordinate at a time, so that the record-level guarantee applies at each step. Neither law needs to belong to the statistical model.

Suppose \(M\) is \((\varepsilon,\delta)\)-DP. Write \(\E_P\) and \(\E_Q\) for expectation under the respective record laws. For a measurable output event \(A\), fix the records \(x_{-i}\) outside coordinate \(i\) and write \(b_A(u)=M(A\mid x_{-i},u)\) for the event probability when record \(i\) has value \(u\in\caX\). Taking the supremum and infimum over the two possible record values in the privacy inequality gives \(\sup b_A\le e^\varepsilon\inf b_A+\delta\).
Put \(a=e^\varepsilon-1\) and \(t=d_{\TV}(P,Q)\). Changing the law of that record from \(Q\) to \(P\) increases the expectation of \(b_A\) by at most \(t(\sup b_A-\inf b_A)\). The privacy inequality bounds the range width by \(a\inf b_A+\delta\), and \(\inf b_A\le\E_Q b_A\). Hence
\[
  \E_P b_A \le (1+at)\E_Q b_A+\delta t.
\]
The same one-coordinate inequality follows from the common-component mixture identity in \citet[Theorem~2]{balle2018_PrivacyAmplification}.
At each replacement of a coordinate law, integrate over the unchanged joint law of the other coordinates. After \(n\) steps, the multipliers give \((1+at)^n\) and the additive terms give \(\delta t\sum_{j=0}^{n-1}(1+at)^j\). The resulting comparison is as follows.

\begin{lemma}[DP contraction through total variation]
\label{lem:record-tv-contraction}
Let \(M\) be an \(n\)-sample \((\varepsilon,\delta)\)-DP mechanism and let \(P\) and \(Q\) be probability measures on \(\caX\).
Put \(a=e^\varepsilon-1\) and \(t=d_{\TV}(P,Q)\).
Then, for every measurable output event \(A\),
\begin{equation}
\label{eq:tv-contraction}
  \caL_P^M(A)
  \le
  (1+at)^n\caL_Q^M(A)
  +\frac{\delta}{a}\bigl((1+at)^n-1\bigr).
\end{equation}
When \(a=0\), the last term is interpreted as \(n\delta t\).
The same inequality holds with \(P\) and \(Q\) exchanged.
\end{lemma}

The coordinate argument also explains the scale \(\tau_n^{-1}\). For an \((\varepsilon_n,\delta_n)\)-DP mechanism, the event probability changes by at most \(\gamma_n\) under one replacement. Changing one record's law from \(Q\) to \(P\) therefore changes the expected event probability by at most \(\gamma_n d_{\TV}(P,Q)\). Summing over coordinates and taking the supremum over events gives \(d_{\TV}(\caL_P^M,\caL_Q^M)\le\tau_n d_{\TV}(P,Q)\). When the record laws are separated by \(o(\tau_n^{-1})\) in total variation, the distance between the release laws tends to zero. At separations of order \(\tau_n^{-1}\), the sharper comparison in \cref{eq:tv-contraction} retains the separate effects of \(\varepsilon_n\) and \(\delta_n\).

To pass to the limit at this scale, take bounded \(f,g\in E_0\) and set \(dP_{n,f}=(1+f/\tau_n)dP_{\theta_0}\) and \(dP_{n,g}=(1+g/\tau_n)dP_{\theta_0}\). Boundedness makes the densities nonnegative for large \(n\), and the mean-zero condition gives each law total mass one. Their total variation distance is \(d/\tau_n\), where \(d=\norm{f-g}_{E_0}\).
In \cref{eq:tv-contraction}, \(at=\kappa_n d/n\), so the multiplier \((1+\kappa_n d/n)^n\) tends to \(e^{\kappa d}\).
The additive term, \((1-\kappa_n)(d/n)\sum_{j=0}^{n-1}(1+\kappa_n d/n)^j\), tends by Riemann summation to \((1-\kappa)\int_0^d e^{\kappa s}\,ds\).

We call the resulting constraint on release laws the \emph{limiting privacy profile}. The term is adapted from \citet{balle2018_PrivacyAmplification}, who vary the multiplier for a fixed mechanism. Here the input distance sets both the multiplier and the additive allowance.
For \(d\ge0\), let \(\phi_\kappa(d)=\int_0^d e^{\kappa s}\,ds\). Thus \(\phi_\kappa(d)=(e^{\kappa d}-1)/\kappa\) for \(\kappa>0\) and \(\phi_0(d)=d\).
Set
\begin{equation}
\label{eq:limit-defect-profile}
  \Delta_\kappa(d):=(1-\kappa)\phi_\kappa(d).
\end{equation}

For a sequence of \((\varepsilon_n,\delta_n)\)-DP mechanisms, suppose the release laws under \(n\) independent draws from \(P_{n,f}\) and \(P_{n,g}\) converge weakly along a common subsequence to \(K_f\) and \(K_g\), respectively. The comparison then passes to the limit:
\begin{equation}
\label{eq:ambient-profile}
  K_f(A)
  \le
  e^{\kappa\norm{f-g}_{E_0}}K_g(A)
  +\Delta_\kappa(\norm{f-g}_{E_0}),
\end{equation}
for every Borel event \(A\subset\R^m\). Weak convergence alone does not imply convergence of every event probability. Section S1.2 of the supplement passes the inequality to the limit against continuous test functions taking values in \([0,1]\), then recovers it for all Borel events.

The lower-bound proof in Section S2 of the supplement extends the profile comparison from bounded perturbations to all of \(E_0\). We use the same constraint on finite-dimensional count spaces. For a normed space \(E\) with its Borel \(\sigma\)-field, define the class of admissible kernels by
\begin{equation}
\label{eq:privacy-profile-kernel-class}
  \mathcal{K}_\kappa^m(E)
  =
  \left\{
    K:E\rightsquigarrow\R^m
    \ \middle|\
    \begin{array}{l}
      K_f(A)\le e^{\kappa\norm{f-g}_E}K_g(A)+\Delta_\kappa(\norm{f-g}_E) \\
      \text{for all \(f,g\in E\) and Borel events \(A\subset\R^m\)}
    \end{array}
  \right\},
\end{equation}
where \(K_f\) is the release law at input \(f\). At \(\kappa=1\), the additive term vanishes. At \(\kappa=0\), the multiplier is one, and the profile bounds the total variation distance between release laws by the distance between inputs. For \(0<\kappa<1\), the multiplicative factors also act on the accumulated additive allowance. These are different constraints even at the same overall privacy scale.

Since \(1-\kappa_n=\delta_n/\gamma_n=n\delta_n/\tau_n\), the limit is the pure-DP profile whenever \(\delta_n=o(\gamma_n)\). In particular, this holds if \(\delta_n=O(n^{-1})\) and \(\tau_n\to\infty\). A positive limit for \(\delta_n/\gamma_n\) requires \(n\delta_n\to\infty\), but the converse need not hold. The scale thus determines how far apart to place local alternatives, while the profile determines which rules are admissible in the limiting minimax problem.

\subsection{The exact risk constant}
\label{subsec:privacy-regime-efficiency}

The limiting privacy profile determines the leading minimax risk. In the limiting problem, risk is measured on the model tangent space \(\mathcal S(\R^p)\): for each direction \(h\), the rule takes \(\mathcal S h\) as input and estimates \(Jh\), with both maps defined in \cref{eq:score-target-maps}. Privacy, however, must hold on all of \(E_0\). In a categorical model, for example, several probabilities may be constrained to vary together, but replacing a record can move it between any two categories. Checking the profile on the model tangent space alone does not establish that a rule has a private extension. We therefore minimize the worst-case risk over \(\pK\), the class of kernels that satisfy \cref{eq:privacy-profile-kernel-class} throughout \(E_0\).

\begin{definition}[Privacy extension constant]
\label{def:privacy-extension-constant}
For \(K\in\pK\), define the worst-case risk over the model directions by
\begin{equation}
\label{eq:ambient-score-slice-risk}
  \mathfrak{R}_{J,W}(K)
  =
  \sup_{h\in\R^p}
  \int_{\R^m}
    \norm{z-Jh}_W^2\,K_{\mathcal{S} h}(dz).
\end{equation}
The privacy extension constant is
\begin{equation}
\label{eq:privacy-regime-constant}
  \pCt(W)
  =
  \inf_{K\in\pK}
  \mathfrak{R}_{J,W}(K).
\end{equation}
\end{definition}

The constant is finite. Since \(q_0\) is a norm on \(\R^p\), each coordinate of \(Jh\) is bounded in absolute value by a constant times \(q_0(h)=\norm{\mathcal S h}_{E_0}\). The Hahn--Banach theorem therefore extends each coordinate of the map \(\mathcal S h\mapsto Jh\) to a bounded linear functional on \(E_0\). Adding noise calibrated to the profile gives an admissible rule. On every model direction, the error is just the added noise, whose finite second moment gives finite worst-case risk (Section S1.3 of the supplement).

\Cref{fig:categorical-privacy-geometry} shows the two domains for a three-category model: the line of model perturbations for risk and the full plane of observation perturbations for privacy.

\begin{figure}[!hb]
  \centering
  \includegraphics[width=\textwidth]{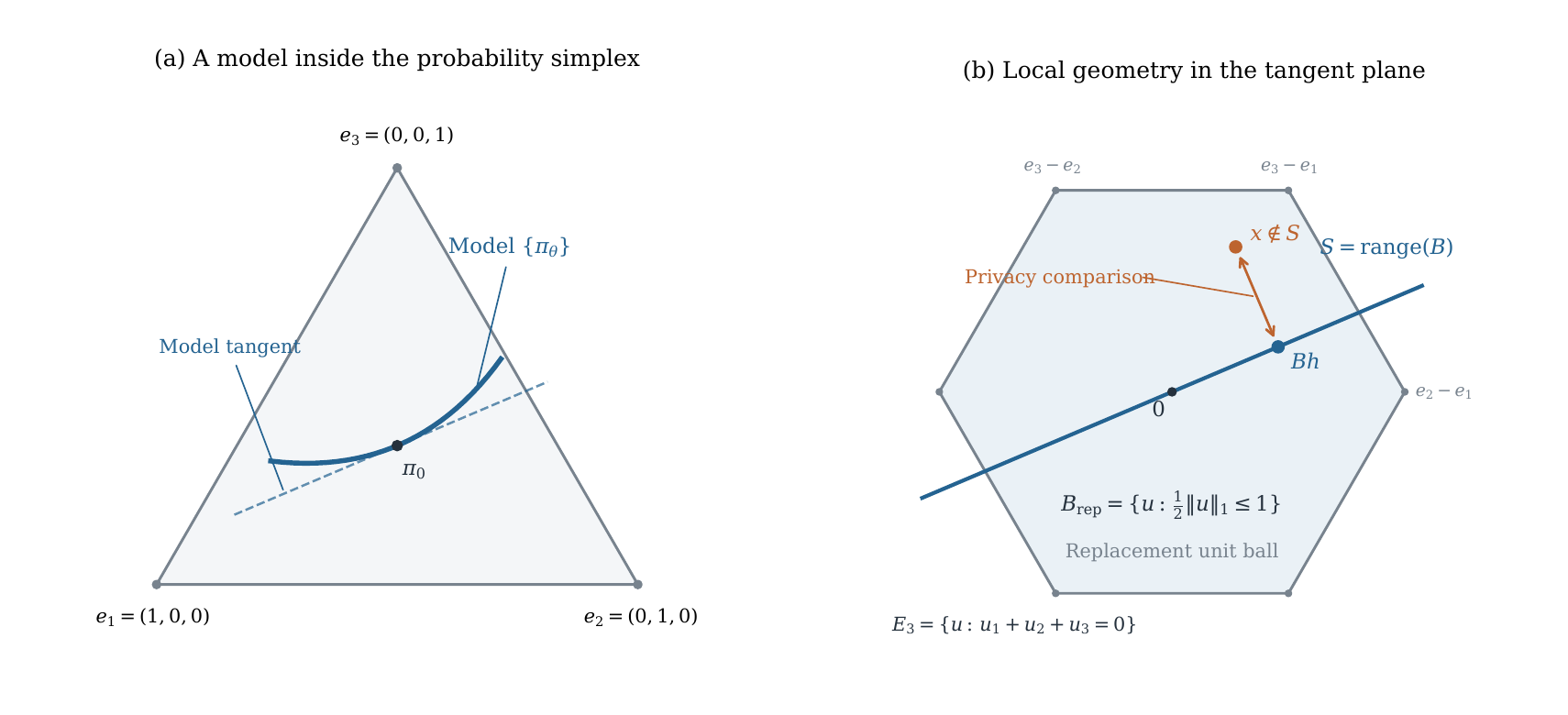}
  \caption{Model and privacy comparisons for three categories.
  (a) A model curve in the probability simplex and its tangent at the reference vector \(\pi_0\).
  (b) In the zero-sum plane, risk is evaluated on the model tangent line \(\operatorname{range}(B)\), where \(B\) is the derivative of the category probability vector. Privacy comparisons can also involve inputs off that line. The hexagon is the unit ball for the replacement norm, half the sum of the absolute coordinate changes.}
  \label{fig:categorical-privacy-geometry}
\end{figure}

To connect this benchmark with the original estimation problem, we use neighborhoods with radius \(R_n\) in local units and radius \(R_n/\tau_n\) in the parameter space, both measured in \(q_0\). Let \(\mathbb{B}_0=\{h:q_0(h)\le 1\}\). For \(R_n \to\infty\) with \(R_n/\tau_n \to0\), define
\begin{equation}
\label{eq:privacy-local-parameter-set}
  \Theta_n
  =
  \left\{
    \theta_0+\frac{u}{\tau_n}:u\in R_n \mathbb{B}_0
  \right\}.
\end{equation}
The following theorem identifies the leading minimax constant on these neighborhoods.
\begin{theorem}[Efficiency when privacy dominates]
\label{thm:privacy-regime-efficiency}
Suppose \Cref{ass:l1-regularity,ass:local-identifiability} hold at \(\theta_0\).
Let \(\psi\) be differentiable at \(\theta_0\), and fix \(W\succ0\).
Under \Cref{eq:privacy-dominated-regime}, one can choose \(R_n \to\infty\) sufficiently slowly that the neighborhoods \(\Theta_n\) in \Cref{eq:privacy-local-parameter-set} satisfy \(R_n/\tau_n \to0\), \(\Theta_n \subset\Theta\), and
\begin{equation}
\label{eq:privacy-regime-efficiency}
  \lim_{n\to\infty}
  \tau_n^2
  \inf_{\widehat{\psi}_n:(\varepsilon_n,\delta_n)\text{-DP}}
  \sup_{\theta\in\Theta_n}
  \E_\theta
  \norm{\widehat{\psi}_n-\psi(\theta)}_W^2
  =
  \pCt(W).
\end{equation}
\end{theorem}

On the \(\tau_n^{-2}\) risk scale, the constant depends only on the observation tangent space \(E_0\), the score map \(\mathcal S\), the target derivative \(J\), the loss weight \(W\), and the limiting privacy share \(\kappa\). If \(J\ne0\), some scalar contrast of the target has nonzero derivative. Its squared error is bounded by a fixed multiple of the quadratic loss since \(W\succ0\), so the scalar lower bound in \cref{sec:privacy-constants} implies positivity. For general vector targets, the exact constant is given by the optimization over kernels, not a closed-form expression.

The same constant is obtained by taking the lower limit of the normalized minimax risk at each fixed local radius \(R\) and then letting \(R\to\infty\). For growing neighborhoods, the lower bound holds for every \(R_n\to\infty\) with \(R_n/\tau_n\to0\) and \(\Theta_n\subset\Theta\). For the matching upper bound, we let \(R_n\) grow slowly enough to control the histogram and target approximation errors uniformly.

The optimization can sometimes be carried out on a smaller space. If a projection onto \(\mathcal S(\R^p)\) does not increase distances in \(E_0\), applying it before a rule on the model space preserves the privacy profile and leaves the model risk unchanged. Conversely, restricting any rule in \(\pK\) to the model space retains its risk and its privacy comparisons there. Thus the two optimizations give the same constant in this case. For scalar targets, it suffices instead to extend a single linear functional (\cref{sec:privacy-constants}). A reduction that does not increase distances also helps evaluate the constant for stratified binary rates (\cref{subsec:stratified-binary}).

The proof of the lower bound starts with nearly minimax private estimators along a subsequence on which the normalized risks approach their lower limit, when it is finite. The risk bound controls the output laws along model directions but gives no such control outside the model. We add a point at infinity to the output space so that we can extract weak limits along a common subsequence for a countable dense set of inputs. The privacy profile controls how the output laws vary with the input, allowing us to extend the rule to all of \(E_0\).

The \(L^1\) expansion then identifies the output law at each model direction, where bounded risk rules out mass at infinity. Sending the added point to a fixed output preserves privacy by post-processing and leaves the model risk unchanged. This produces an admissible kernel with worst-case risk no greater than the lower limit of the normalized risks (Section S2 of the supplement). The next subsection turns to the matching upper bound: implementing a rule from the limiting problem with a finite sample.

\subsection{Attainment by calibrated histograms}
\label{subsec:ambient-histogram-release}

To attain the lower bound, we implement a rule from the limiting problem on the original sample. A histogram centered at the reference law approximates the rule's ideal input, the first-order density perturbation \(\mathcal S h\). We rescale the histogram so that the rule satisfies the finite-sample privacy requirements. The histogram itself is not released. Fix \(\xi>0\) and choose \(K\in\pK\) with worst-case risk at most \(\pCt(W)+\xi\).

Start with a finite measurable partition of \(\caX\). Choose one cell of positive \(P_{\theta_0}\)-probability and merge every cell of zero \(P_{\theta_0}\)-probability into it. Every resulting cell has positive reference probability, and every possible record still belongs to a cell, as required for the privacy check. Denote the resulting partition by \(\mathcal P_n=\{B_{n,1},\ldots,B_{n,d_n}\}\). Cell \(j\) has reference probability \(p_{n,j}=P_{\theta_0}(B_{n,j})>0\) and count \(C_{n,j}\). With \(\mathbf1_B\) denoting the indicator of \(B\), the centered histogram on the local scale is
\begin{equation}
\label{eq:finite-histogram-input}
  H_n
  =
  \gamma_n
  \sum_{j=1}^{d_n}
  \frac{C_{n,j}-np_{n,j}}{p_{n,j}}
  \mathbf{1}_{B_{n,j}}
  \in E_0.
\end{equation}

The replacement sensitivity of a statistic is the supremum of the distance between its values on neighboring data sets, using absolute distance for a scalar and the specified norm otherwise. If a replacement moves a record between cells, one count decreases by one and another increases by one. In the \(E_0\) norm, the reference cell probabilities cancel the factors \(1/p_{n,j}\), so each count change contributes \(\gamma_n/2\). A replacement within a cell leaves all counts unchanged. Thus \(\norm{H_n-H_n'}_{E_0}\le\gamma_n\), where \(H_n'\) is the histogram of a neighboring sample.

The kernel is defined using the limiting share \(\kappa\), but the release must meet the specified multiplier and additive allowance at sample size \(n\). The next lemma gives a calibration factor \(r_n\) that ensures both without changing the limiting input scale.

\begin{lemma}[Calibration to the privacy parameters]
\label{lem:ambient-finite-calibration}
Suppose \(\gamma_n \to0\), \(\gamma_n>0\) eventually, and \(\kappa_n \to\kappa\in[0,1]\), with the coordinates in \Cref{eq:privacy-coordinates} defined whenever \(\gamma_n>0\).
Then there is a nonnegative deterministic sequence \((r_n)\) such that
\begin{equation}
\label{eq:ambient-calibration-properties}
  r_n \longrightarrow1,
  \qquad
  \eta_n:=r_n \gamma_n,
  \qquad
  e^{\kappa\eta_n} \le e^{\varepsilon_n},
  \qquad
  \Delta_\kappa(\eta_n)\le\delta_n.
\end{equation}
\end{lemma}

Given the sample, draw from \(K\) at the rescaled histogram:
\begin{equation}
\label{eq:attaining-private-action}
  Z_n \sim K_{r_n H_n}.
\end{equation}

At the ideal calibrated input \(r_n\mathcal{S} h=\mathcal{S}(r_n h)\), the target is \(r_n Jh\). When \(\eta_n>0\), dividing \(Z_n\) by \(r_n\) puts the output on the scale of \(Jh\). We then project onto a ball containing every \(Jh\) with \(h\in R_n\mathbb B_0\). The projection bounds the squared loss without increasing it at any of these targets.
Set
\[
  \Lambda_J
  =1+\sup_{h\in \mathbb{B}_0} \norm{Jh}_W,
  \qquad
  \mathcal{B}_R
  =\{z\in\R^m:\norm{z}_W \le\Lambda_J R\},
\]
and let \(\Pi_R\) be the metric projection in \(\norm{\cdot}_W\) onto \(\mathcal{B}_R\).
For \(\eta_n>0\), we convert the projected output from the local scale back to the original target scale:
\begin{equation}
\label{eq:privacy-regime-attaining-estimator}
  \widehat{\psi}_n
  =
  \psi(\theta_0)
  +\frac{1}{\tau_n}\Pi_{R_n} \left(\frac{Z_n}{r_n}\right).
\end{equation}
If \(\eta_n=0\), we use the constant estimate \(\psi(\theta_0)\).

The privacy guarantee depends only on how far one replacement can move the calibrated input, not on how well the histogram estimates \(\mathcal S h\).

\begin{proposition}[Privacy of the calibrated histogram procedure]
\label{prop:finite-histogram-profile-release}
Let \(K\in\mathcal K_\kappa^m(E_0)\), and use \(H_n\) and \(r_n\) from \cref{eq:finite-histogram-input,eq:ambient-calibration-properties}. For every \(n\), the release \(Z_n\) in \cref{eq:attaining-private-action} is \((\varepsilon_n,\delta_n)\)-DP.
So is its post-processing \(\widehat\psi_n\) in \cref{eq:privacy-regime-attaining-estimator}.
\end{proposition}

Neighboring samples give calibrated inputs at distance at most \(\eta_n\). Both the multiplier and the additive allowance in the profile comparison are nondecreasing in distance, so the bounds in \cref{eq:ambient-calibration-properties} imply the DP inequality in both orders. The remaining steps from \(Z_n\) to \(\widehat\psi_n\) preserve privacy by post-processing.

The risk bound, by contrast, depends on how closely \(H_n\) approximates \(\mathcal S h\). For fixed \(h\) and a fixed partition \(\mathcal P\), the expected histogram under \(\theta_0+h/\tau_n\) approaches the conditional mean \(\E_{\theta_0}[\mathcal{S} h\mid\mathcal P]\). The count fluctuations about the expected histogram vanish on the local scale because \(\sqrt n\,\gamma_n\to0\). Refining the partition allows the conditional means to approach \(\mathcal S h\). The privacy profile compares event probabilities at the calibrated histogram and at the ideal input \(r_n\mathcal S h\). Because projection bounds the local squared loss, integrating these comparisons over the loss levels transfers the risk bound from the ideal input to the histogram-based rule.

Finer partitions improve the score approximation but can increase histogram fluctuations. Section S3 of the supplement chooses the partitions and window radii jointly to control both errors and the linearization of the target uniformly over \(\Theta_n\). Since \(\xi\) is arbitrary, the construction gives the matching minimax upper bound without needing to solve the optimization over kernels explicitly.

\section{Exact Scalar Constants When Privacy Dominates}
\label{sec:privacy-constants}

The histogram construction attains the minimax constant without evaluating it.
For scalar targets with nonzero derivative, we now derive a closed form and a simpler attaining procedure under the privacy-dominated regime of \cref{eq:privacy-dominated-regime}.

The scalar problem separates the choice of statistic from the choice of noise.
Although arbitrary private releases are allowed, an attaining procedure uses a bounded statistic tailored to the model and an optimal noise law determined by the privacy profile.
The exact constant is the optimal noise variance at unit sensitivity times the square of the minimum range width of a bounded statistic whose mean has the same derivative as the target.
To prove optimality over all private estimators, we recover the same two factors by restricting the limiting problem to the direction of greatest target change per unit of total variation.

\subsection{Optimal noise in the scalar limit}
\label{subsec:scalar-profile-constant}

We isolate the cost of privacy in a scalar location problem without assuming that the private release is given by adding noise.
Choose a model direction \(h\) with \(q_0(h)=1\) and \(Jh\ne0\).
The inputs \(\mathcal S(uh)\) and \(\mathcal S(u'h)\) are at distance \(|u-u'|\), and the target at \(\mathcal S(uh)\) is \(uJh\). Dividing the output by \(Jh\) preserves privacy by post-processing and puts the target on the scale of \(u\). The resulting problem is to estimate \(u\in\R\) under squared loss using a kernel in \(\mathcal K_\kappa=\mathcal K_\kappa^1(\R)\), with absolute distance on \(\R\).

The minimax risk in this location problem is
\begin{equation}
\label{eq:line-profile-minimax}
  v_\kappa
  :=\inf_{K\in\mathcal{K}_\kappa}\sup_{u\in\R}
  \int (z-u)^2 K_u(dz).
\end{equation}
Translating inputs and outputs together preserves the profile and squared-error loss. Averaging translated rules and passing to a limit makes the error distribution independent of \(u\) without increasing the worst-case risk. This gives an additive-noise rule. Mixing the noise law with its reflection makes it symmetric without changing its second moment, which is the risk of the rule.

For \(0<\kappa<1\), the attaining law is a rescaled limit of the truncated Laplace law studied by \citet{geng2020_TightAnalysis}. With \(\ind{A}\) denoting the indicator of a condition \(A\), let \(Z_\kappa\) have density
\begin{equation}
\label{eq:optimal-limit-density}
  f_\kappa(z)=
  \left(1-\frac{\kappa}{2}\right)e^{-\kappa|z|} \ind{|z|\le L_\kappa}.
\end{equation}
Its support radius is
\begin{equation}
\label{eq:kappa-support-radius}
  L_\kappa=\frac{t_\kappa}{\kappa},
  \qquad
  t_\kappa=\log\left(1+\frac{\kappa}{2(1-\kappa)}\right).
\end{equation}
At the endpoints, let \(Z_0\) be uniform on \([-1/2,1/2]\) and \(Z_1\) have a centered Laplace law with scale one. Write \(\mathcal L(Z)\) for the law of a random variable or vector \(Z\). The theorem gives the exact risk over all kernels in \(\mathcal K_\kappa\).

\begin{theorem}[Exact scalar profile risk]
\label{thm:line-profile-minimax}
For every \(\kappa\in[0,1]\), the kernel \(K_u^\star=\mathcal{L}(u+Z_\kappa)\) attains the infimum in \cref{eq:line-profile-minimax}, with minimax risk
\begin{equation}
\label{eq:kappa-risk-constant}
  v_\kappa =
  \begin{cases}
    \dfrac{1}{12}, & \kappa=0,\\[0.8ex]
    \dfrac{2-e^{-t_\kappa}(t_\kappa^2+2t_\kappa+2)}
         {\kappa^2(1-e^{-t_\kappa})}, & 0<\kappa<1,\\[0.8ex]
    2, & \kappa=1.
  \end{cases}.
\end{equation}
\end{theorem}

The lower bound compares the probability that the output exceeds \(x\ge0\) at inputs \(x\) and \(0\). With symmetric additive noise \(Z\), these probabilities are \(\Pr(Z>0)=1/2\) and \(\Pr(Z>x)\), since the profile rules out atoms. Thus \(1/2\le e^{\kappa x}\Pr(Z>x)+\Delta_\kappa(x)\). Solving for \(\Pr(Z>x)\) and taking the positive part gives a tail bound that \(Z_\kappa\) attains at every threshold. Integrating this bound gives the sharp second-moment bound. Section S6.1 of the supplement also verifies that \(Z_\kappa\) satisfies the full profile.

The limiting share matters even when the privacy scale is the same to first order. For \((\varepsilon_n,\delta_n)=(n^{-3/4},0)\) and \((n^{-3/4}/2,n^{-3/4}/2)\), privacy dominates and \(\gamma_n\sim n^{-3/4}\) in both cases, but \(\kappa\) equals \(1\) and \(1/2\), respectively.
Since \(v_{1/2}\approx0.197\) and \(v_1=2\), the leading risk constant for the same scalar target is about one tenth as large in the second case.

\subsection{Minimum sensitivity for a scalar target}
\label{subsec:scalar-targets}

The noise variance from \cref{subsec:scalar-profile-constant} leaves one quantity to determine: the sensitivity needed to estimate the target. The lower bound uses the direction of greatest target change per unit of total variation, whereas the attaining statistic must match the target derivative in every direction. The dual norm of \(q_0\) links the two. For a scalar target \(\psi\) with nonzero gradient \(\dot\psi_0=\nabla\psi(\theta_0)\), define
\begin{equation}
\label{eq:scalar-target-sensitivity}
  d_{\psi,0}=q_0^*(\dot{\psi}_0),
  \qquad
  q_0^*(a)=\sup_{h\in \mathbb{B}_0} a^\top h.
\end{equation}
The unit ball \(\mathbb B_0\) is compact, so the supremum is attained. Since the gradient is nonzero, \(d_{\psi,0}>0\), and a maximizer \(h_*\) must satisfy \(q_0(h_*)=1\) and \(\dot{\psi}_0^\top h_*=d_{\psi,0}\).
Along the line \(\mathcal{S}(uh_*)\), the target is \(ud_{\psi,0}\). Restricting any kernel in \(\pK\) to this line and dividing its output by \(d_{\psi,0}\) gives an admissible rule for the scalar location problem. Returning to the original target scale multiplies squared error by \(d_{\psi,0}^2\). Thus \cref{thm:line-profile-minimax,eq:local-l1-geometry} give the lower bound on the extension constant
\[
  d_{\psi,0}^{\,2}v_\kappa,
  \qquad
  d_{\psi,0}=
  \sup_{h\ne0}
  \frac{|\nabla\psi(\theta_0)^\top h|}
       {\tfrac12\E_{\theta_0}|h^\top s_{\theta_0}(X)|}.
\]

To attain the lower bound with a noisy average, we seek a bounded statistic \(\varphi\) of minimum range width whose mean has gradient \(\dot\psi_0\) at \(\theta_0\). Under \(L^1\) regularity, the gradient of \(\E_\theta\varphi(X)\) at \(\theta_0\) is \(\E_{\theta_0}[s_{\theta_0}(X)\varphi(X)]\). Subtracting the reference mean leaves both the gradient and the range width unchanged. Only the derivative needs to match: the estimate need not be unbiased away from \(\theta_0\). This is why a sign statistic can attain the bound for the Gaussian mean (\cref{subsec:gaussian-location-contrasts}).

For a given derivative \(a\in\R^p\setminus\{0\}\), let \(\mathcal F_a\) be the class of bounded measurable functions \(\varphi:\mathcal X\to\R\) satisfying the moment conditions below. Write \(\operatorname{osc}(\varphi)\) for the range width:
\[
  \operatorname{osc}(\varphi)
  =\sup_{x\in\mathcal{X}} \varphi(x)-\inf_{x\in\mathcal{X}} \varphi(x),
  \qquad
  \mathcal{F}_a
  =\{\varphi:\E_{\theta_0}\varphi(X)=0,
      \E_{\theta_0}[s_{\theta_0}(X)\varphi(X)]=a\}.
\]
The range width is measured over all of \(\mathcal X\): a replacement can introduce any record, including one in a set of reference probability zero. The average of \(\varphi(X_i)\) has replacement sensitivity \(\operatorname{osc}(\varphi)/n\), so minimizing the range width minimizes the required noise scale.

Subtracting the midpoint of the range of \(\varphi\) bounds its absolute value by \(\operatorname{osc}(\varphi)/2\) without changing its expectation against the mean-zero score \(\mathcal S h\). Since \(\E_{\theta_0}|\mathcal S h|=2q_0(h)\), for every \(\varphi\in\mathcal F_a\),
\[
  |a^\top h|
  =\left|\E_{\theta_0}[(\mathcal{S} h)\varphi]\right|
  \le q_0(h)\operatorname{osc}(\varphi).
\]
Taking the supremum over \(q_0(h)\le1\) gives the lower bound \(q_0^*(a)\) on the range width. The following proposition shows that this lower bound is attained on the full sample space.

\begin{proposition}[Minimum sensitivity for a fixed derivative]
\label{prop:linear-functional-sensitivity}
Under \Cref{ass:l1-regularity,ass:local-identifiability}, for every \(a\in\R^p\setminus\{0\}\), the class \(\mathcal{F}_a\) is nonempty and
\begin{equation}
\label{eq:linear-functional-minimum-sensitivity}
  d_a:=q_0^*(a)=\min_{\varphi\in\mathcal{F}_a} \operatorname{osc}(\varphi).
\end{equation}
The minimum is attained by a representative whose range is bounded on all of \(\mathcal{X}\).
\end{proposition}

The Hahn--Banach theorem extends the functional \(\mathcal{S} h\mapsto a^\top h\) to \(E_0\) without increasing its norm.
A bounded statistic whose mean has gradient \(a\) at \(\theta_0\) represents this extension.
Choosing its values on reference-null sets ensures that the range bound holds on all of \(\mathcal X\) (Section S6.2 of the supplement).

\Needspace{10\baselineskip}
The largest target change along a unit direction equals the smallest range width attainable by matching the derivative in every direction. Combining this equality with the unit-sensitivity noise variance gives the exact local asymptotic minimax risk over all private estimators.

\begin{theorem}[Scalar target efficiency]
\label{thm:scalar-target-efficiency}
Suppose \Cref{ass:l1-regularity,ass:local-identifiability} hold at \(\theta_0\), and let the scalar target \(\psi\) be differentiable there with \(\dot{\psi}_0=\nabla\psi(\theta_0)\ne0\).
Under \cref{eq:privacy-dominated-regime}, one can choose \(R_n \to\infty\) sufficiently slowly that \(R_n/\tau_n \to0\), the neighborhoods \(\Theta_n\) in \Cref{eq:privacy-local-parameter-set} satisfy \(\Theta_n \subset\Theta\), and
\begin{equation}
\label{eq:scalar-target-efficiency}
  \lim_{n\to\infty}
  \tau_n^2
  \inf_{\widehat{\psi}_n:(\varepsilon_n,\delta_n)\text{-DP}}
  \sup_{\theta\in\Theta_n}
  \E_\theta[(\widehat{\psi}_n-\psi(\theta))^2]
  =d_{\psi,0}^2 v_\kappa.
\end{equation}
\end{theorem}

To construct the attaining estimator, take a minimum-range statistic \(\varphi_{\dot{\psi}_0}\in\mathcal F_{\dot{\psi}_0}\) from \cref{eq:linear-functional-minimum-sensitivity}. For \(\gamma_n>0\), first calibrate the noise for a query of replacement sensitivity one at sample size \(n\). Let \(N_n\) be independent of the data, with \(\overset{d}{=}\) denoting equality in distribution:
\begin{equation}
\label{eq:finite-budget-scalar-noise}
  N_n\overset{d}{=}\frac{Z_{\kappa_n}}{\beta_n},
  \qquad
  \beta_n=
  \begin{cases}
    \varepsilon_n/\kappa_n, & \varepsilon_n>0,\\
    \delta_n, & \varepsilon_n=0.
  \end{cases}.
\end{equation}
At distance \(\beta_n\), the profile with parameter \(\kappa_n\) has multiplier \(e^{\varepsilon_n}\) and additive allowance \(\delta_n\), including at \(\kappa_n=0\) and \(\kappa_n=1\). Both terms are nondecreasing in distance. Thus for a unit-sensitivity query, scaling the input by \(\beta_n\), adding \(Z_{\kappa_n}\), and dividing by \(\beta_n\) gives the required guarantee.
When both privacy parameters are positive, \(N_n\) is the truncated Laplace noise calibrated by \citet{geng2020_TightAnalysis} for unit sensitivity.

For \(\gamma_n>0\), an attaining estimator is
\begin{equation}
\label{eq:extremal-stat-estimator}
  \widehat{\psi}_n
  =\psi(\theta_0)+\frac{1}{n}\sum_{i=1}^n\varphi_{\dot{\psi}_0}(X_i)
  +\frac{d_{\psi,0}}{n}N_n.
\end{equation}
For a linear target \(\psi(\theta)=a^\top\theta\), this formula uses the statistic \(\varphi_a\).
The statistic's average has replacement sensitivity \(d_{\psi,0}/n\), so the noise calibrated to sensitivity one is multiplied by \(d_{\psi,0}/n\). The resulting estimator is \((\varepsilon_n,\delta_n)\)-DP.
When \(\gamma_n=0\), use the constant estimate \(\psi(\theta_0)\).

Under \cref{eq:privacy-dominated-regime}, \(\beta_n/\gamma_n\to1\) and \(v_{\kappa_n}\to v_\kappa\).
The independent, centered noise contributes \(d_{\psi,0}^2(\gamma_n/\beta_n)^2v_{\kappa_n}\) to the normalized risk, which tends to \(d_{\psi,0}^2v_\kappa\).
The other two terms vanish on this scale. Boundedness controls the sampling variance because \(\tau_n^2/n=n\gamma_n^2\to0\), and first-order matching makes the squared bias negligible uniformly over the slowly expanding neighborhoods of the theorem. Section S6.4 of the supplement gives the risk calculation.

Thus the leading risk comes entirely from noise calibrated to the minimum range width. The next section retains sampling variance in the limiting problem and examines how it changes the optimal risk.

\section{Sampling Variation and Unknown Centers}
\label{sec:extensions}

When sampling and privacy errors are comparable, reducing sensitivity can increase sampling variance. The limiting experiment must therefore account for sampling fluctuations as well as restrictions on the release. This experiment recovers the privacy-dominated and classical Fisher information constants at the two endpoints. Under additional conditions, a private preliminary estimate makes it possible to attain the local constants uniformly over a compact parameter set without knowing the center.

\subsection{Efficiency with sampling variation}
\label{subsec:all-regime-efficiency}

Counts from a finite partition give a tractable limit because their sampling fluctuations are asymptotically Gaussian. A lower bound for counts applies to full-sample estimators only after controlling the information lost by partitioning. We use differentiability in quadratic mean (DQM), an expansion of the square-root densities in the space \(L^2(\mu)\) of square-integrable functions, to control that loss.

\begin{assumption}[DQM regularity]
\label{ass:dqm-regularity}
The model is differentiable in quadratic mean at \(\theta_0\) with square-integrable score \(s_{\theta_0}\); that is, as \(t\to0\),
\[
  \left\|\sqrt{p_{\theta_0+t}}-\sqrt{p_{\theta_0}}
     -\tfrac12(t^\top s_{\theta_0})\sqrt{p_{\theta_0}}\right\|_{L^2(\mu)}
  =o(\|t\|_2).
\]
The Fisher information matrix satisfies
\begin{equation}
\label{eq:fisher-information}
  \mathcal{I}_0=\E_{\theta_0}(s_{\theta_0} s_{\theta_0}^\top)\succ0.
\end{equation}
\end{assumption}

Factoring the density difference and applying Cauchy--Schwarz to the square-root expansion gives \cref{ass:l1-regularity}. Positive definiteness of \(\mathcal I_0\) gives \cref{ass:local-identifiability}. Let \(\lambda_n\) be the squared ratio of the sampling scale \(n^{-1/2}\) to the privacy scale \(\tau_n^{-1}\), and let \(\sigma_n^2\) be the sum of their squares:
\begin{equation}
\label{eq:effective-risk-scale}
  \lambda_n=n\gamma_n^2=\frac{\tau_n^2}{n},
  \qquad
  \sigma_n^2=\frac{1}{n}+\frac{1}{\tau_n^2}
  =\frac{1+\lambda_n}{\tau_n^2}.
\end{equation}
Throughout this section, assume
\begin{equation}
\label{eq:all-regime-limits}
  \gamma_n \to0,
  \qquad
  \tau_n \to\infty,
  \qquad
  \kappa_n \to\kappa\in[0,1],
  \qquad
  \lambda_n \to\lambda\in[0,\infty].
\end{equation}
Privacy dominates at \(\lambda=0\), when \(\gamma_n=o(n^{-1/2})\), and sampling dominates at \(\lambda=\infty\), when \(n^{-1/2}=o(\gamma_n)\). In the transition \(0<\lambda<\infty\), the two scales are comparable. While \(\lambda\) determines the regime, \(\kappa\) determines the privacy profile. For example, \(\varepsilon_n\sim c/\sqrt n\) with \(c>0\) and \(\delta_n=O(n^{-1})\) give a pure-DP profile (\(\kappa=1\)) in the transition (\(\lambda=c^2\)).

Label each record by its cell in a finite measurable partition \(\mathcal P=\{B_1,\ldots,B_k\}\) with positive cell probabilities at \(\theta_0\). Let \(C_{n,\mathcal P}\) be the count vector and \(\pi_{\mathcal P}\) the cell probability vector at \(\theta_0\). The centered and scaled counts \(\gamma_n(C_{n,\mathcal P}-n\pi_{\mathcal P})\) lie in the zero-sum space \(E_k\), the finite-dimensional counterpart of \(E_0\). Let \(\bm 1\) be the all-ones vector, \(\|\cdot\|_1\) the sum of absolute coordinate values, and \(\operatorname{diag}(\pi)\) the diagonal matrix with entries of \(\pi\). The count space, its norm for measuring replacements, and the covariance of a cell-indicator vector with probabilities \(\pi\) are
\begin{equation}
\label{eq:category-mass-geometry}
  E_k=\{x\in\R^k:\bm{1}^\top x=0\},
  \qquad
  \norm{x}_{E_k}=\frac{1}{2}\norm{x}_1,
  \qquad
  \Sigma_{\pi}=\operatorname{diag}(\pi)-\pi\pi^\top.
\end{equation}
A replacement either leaves the counts unchanged or transfers one count between cells, changing the scaled vector by at most \(\gamma_n\) in this norm. The derivative \(B_{\mathcal P}\) of the cell probability vector at \(\theta_0\) determines the first-order mean shift. We obtain it by integrating the score over each cell:
\begin{equation}
\label{eq:partition-score-geometry}
  \pi_{\mathcal{P},j}=P_{\theta_0}(B_j),
  \qquad
  (B_{\mathcal{P}} h)_j
  =\E_{\theta_0}[\mathbf{1}_{B_j} h^\top s_{\theta_0}],
  \qquad
  \Sigma_{\mathcal{P}}=\Sigma_{\pi_{\mathcal{P}}}.
\end{equation}

For \(\lambda<\infty\) and fixed \(h\), the centered and scaled counts under \(\theta=\theta_0+\sigma_n h\) converge in law to the input below. Here \(N_k(\nu,\Sigma)\) denotes the Gaussian law on \(\R^k\) with mean \(\nu\) and possibly singular covariance \(\Sigma\):
\[
  X_{\mathcal P,h}
  =\sqrt{1+\lambda}\,B_{\mathcal P}h+\sqrt{\lambda}\,G_{\mathcal P},
  \qquad
  G_{\mathcal P}\sim N_k(0,\Sigma_{\mathcal P}).
\]
The factors \(n\gamma_n\sigma_n=\sqrt{1+\lambda_n}\) and \(\sqrt n\,\gamma_n=\sqrt{\lambda_n}\) scale the mean shift and sampling fluctuations, respectively. Only the mean shift remains at \(\lambda=0\). The count input is not released: the rule draws its output from \(K_{X_{\mathcal P,h}}\). The risk for estimating \(Jh\) averages over both sources of randomness, while privacy constrains \(K\) on all of \(E_k\).

For a fixed partition and radius \(R>0\), we minimize the worst-case risk over local directions in \(R\mathbb B_0\):
\begin{equation}
\label{eq:partition-risk-constant}
  \mfC_{\mathcal{P}}^{(\kappa,\lambda)}(J;W;R)
  =
  \inf_{K\in\mathcal{K}_\kappa^m(E_k)}
  \sup_{h\in R \mathbb{B}_0}
  \E\int
  \norm{z-Jh}_W^2
  K_{X_{\mathcal{P},h}}(dz).
\end{equation}
For categorical data, the partition can retain the categories themselves. For general observations, a fixed partition may lose information, so we optimize over the class \(\mathfrak P_0\) of finite measurable partitions with positive reference probability in every cell. As in \cref{subsec:ambient-histogram-release}, merging any reference-null cells into a positive-probability cell retains a label for every record. Up to relabeling, changing cells on \(P_{\theta_0}\)-null sets leaves \(\pi_{\mathcal P}\), \(B_{\mathcal P}\), and the limiting risk unchanged. Optimizing over partitions and rules at each fixed radius, then letting the radius grow, gives the \emph{projective constant}:
\begin{equation}
\label{eq:projective-risk-constant}
  \mfC_{\mathrm{proj},\theta_0}^{(\kappa,\lambda)}(J;W)
  =\sup_{0<R<\infty} \inf_{\mathcal{P}\in\mathfrak{P}_0}
    \mfC_{\mathcal{P}}^{(\kappa,\lambda)}(J;W;R).
\end{equation}
Refining a partition cannot increase the optimal risk on a fixed window. Summing over fine cells recovers the coarser Gaussian input without increasing replacement distance, so a private rule for the coarser input also works with the finer one (Section S4.3 of the supplement). The order in \cref{eq:projective-risk-constant} allows the partition and rule to depend on the radius.

At \(\lambda=0\), the count benchmark recovers the privacy extension constant \(\pCt(W)\) in \cref{eq:privacy-regime-constant}. At \(\lambda=\infty\), we define the benchmark to be the classical local asymptotic minimax constant \citep[Theorem~8.11]{vaart1998_AsymptoticStatistics}. Section S4.4 of the supplement shows that the finite-\(\lambda\) constants converge to this value. With \(\operatorname{tr}\) denoting the trace,
\[
  \mfC_{\mathrm{proj},\theta_0}^{(\kappa,\infty)}(J;W) = \lim_{\lambda\to\infty} \mfC_{\mathrm{proj},\theta_0}^{(\kappa,\lambda)}(J;W) =\operatorname{tr}(WJ\mathcal I_0^{-1}J^\top).
\]

To compare the benchmark with the original minimax risk, we use neighborhoods that expand in units of \(\sigma_n\) but shrink to \(\theta_0\) in parameter space. For \(R_n\to\infty\) with \(\sigma_nR_n\to0\), set
\begin{equation}
\label{eq:effective-scale-local-window}
  \widetilde{\Theta}_n
  =
  \{\theta_0+\sigma_n h:h\in R_n \mathbb{B}_0\}.
\end{equation}

\begin{theorem}[Efficiency across privacy regimes]
\label{thm:all-regime-efficiency}
Suppose \Cref{ass:dqm-regularity} holds.
Let \(\psi\) be differentiable at \(\theta_0\), with derivative \(J\), and fix \(W\succ0\).
Under \cref{eq:all-regime-limits}, one can choose \(R_n \to\infty\) sufficiently slowly that \(\sigma_n R_n \to0\), the neighborhoods \(\widetilde{\Theta}_n\) in \Cref{eq:effective-scale-local-window} satisfy \(\widetilde{\Theta}_n \subset\Theta\), and
\begin{equation}
\label{eq:all-regime-minimax-risk}
  \lim_{n\to\infty}
  \sigma_n^{-2}
  \inf_{\widehat{\psi}_n:(\varepsilon_n,\delta_n)\text{-DP}}
  \sup_{\theta\in\widetilde{\Theta}_n}
  \E_\theta
  \norm{\widehat{\psi}_n-\psi(\theta)}_W^2
  =\mfC_{\mathrm{proj},\theta_0}^{(\kappa,\lambda)}(J;W).
\end{equation}
\end{theorem}

Counts from suitably chosen partitions suffice to attain the exact constant, although the lower bound applies to all private estimators using the full sample. In the transition, optimizing the two endpoint problems separately need not give the optimum. The lower bound holds on every window with \(R_n\to\infty\), \(\sigma_nR_n\to0\), and \(\widetilde{\Theta}_n\subset\Theta\). The matching upper bound requires \(R_n\) to grow sufficiently slowly. At \(\lambda=0\), the theorem recovers \cref{thm:privacy-regime-efficiency} under the stronger quadratic-mean assumption.

For \(\lambda<\infty\), finiteness follows by approximating the score in \(L^2(P_{\theta_0})\) by its cell means. Their second-moment matrices \(B_{\mathcal P}^\top\operatorname{diag}(\pi_{\mathcal P})^{-1}B_{\mathcal P}\) converge to \(\mathcal I_0\succ0\), so \(B_{\mathcal P}\) eventually has full column rank. Choose a linear map \(T:E_k\to\R^m\) with \(TB_{\mathcal P}=J\), add independent profile noise to \(T X_{\mathcal P,h}\) (Section S1.3 of the supplement), and divide by \(\sqrt{1+\lambda}\). The error has finite second moment and the same law for every \(h\).

\noindent\emph{From private releases to a Gaussian count experiment.}
For categorical data, averaging over record permutations preserves privacy and the output law under sampling while making the rule depend only on counts. Two count vectors \(a,a'\) can be realized by samples differing in \(\|a-a'\|_1/2\) records. Group privacy thus controls how the output law changes with the counts. Passing to the limit gives a profile kernel on \(E_k\); its risk under the Gaussian count input yields the lower bound. For the upper bound, we apply a nearly optimal limiting rule to calibrated empirical counts.

\noindent\emph{From finite partitions to general observations.}
To transfer the lower bound, we simulate the input to a full-sample rule from cell labels. Redraw each record independently from the reference law conditional on its label, then apply the rule. With the same draws for unchanged labels, one label replacement changes at most one reconstructed record, so the induced rule preserves privacy. On a fixed window in the transition, DQM bounds the upper limit of the total variation distance between the original and reconstructed sample laws by a constant times the \(L^2(P_{\theta_0})\) error of approximating the score by its cell means. Projection bounds the loss, so refining the partition after the sample-size limit makes the risk discrepancy arbitrarily small.
The reconstructed rule therefore transfers the count lower bound to the full sample.

\noindent\emph{The sampling endpoint.}
At \(\lambda=\infty\), the classical local asymptotic minimax theorem gives a lower bound even without privacy. To attain it under privacy, we average a bounded approximation to the efficient influence function \(J\mathcal I_0^{-1}s_{\theta_0}(X)\) and add calibrated noise. We refine the approximation slowly enough that the noise remains negligible on the \(n^{-1/2}\) scale.

An equivalent formulation takes the lower limit in sample size for a fixed window before letting its radius grow (Section S4.5 of the supplement). The constant is
\[
  \lim_{R\to\infty}\liminf_{n\to\infty}
  \inf_{\widehat\psi_n:(\varepsilon_n,\delta_n)\text{-DP}}
  \sup_{h\in R\mathbb{B}_0}
  \sigma_n^{-2}\E_{\theta_0+\sigma_n h}
  \norm{\widehat\psi_n-\psi(\theta_0+\sigma_n h)}_W^2.
\]
The attaining rule in this local formulation may depend on the reference point.

\subsection{Efficiency without a known center}
\label{subsec:compact-regular-main}

We seek a single private procedure whose risk is bounded to first order by the local constant at each parameter, without knowing that parameter in advance. Let \(\mathcal T\subset\Theta\) be nonempty and compact, with \(\mathcal T=\overline{\mathcal T^\circ}\), where \(\mathcal T^\circ\) is its Euclidean interior. With continuity of the local constant, this condition lets interior lower bounds control the worst-case risk even when the constant is largest on the boundary.

A preliminary private estimate, or pilot, uses a vanishing fraction of the records to choose a center. It estimates the mean of a bounded statistic that identifies the parameter. A Lipschitz inverse converts error in the estimated mean into error in the chosen center. Smoothness controls the effect of this error on the second-stage rule.

\Needspace{5\baselineskip}
\begin{assumption}[Regularity on compact parameter sets]
\label{ass:compact-regularity}
On an open neighborhood of \(\mathcal{T}\), the map \(\theta\mapsto\sqrt{p_\theta}\) is twice continuously Fr\'echet differentiable in \(L^2(\mu)\), and \(\psi\) is twice continuously differentiable.
There is a bounded measurable statistic \(b:\caX\to\R^q\), for some fixed \(q\ge1\), whose moment map \(m_b(\theta)=\E_\theta b(X)\) has a Lipschitz inverse on \(m_b(\mathcal{T})\).
\end{assumption}

Write \(s_\theta\) for the score at \(\theta\). The Lipschitz inverse bounds \(\|Dm_b(\theta)h\|_2\) away from zero for unit \(h\): take directional limits in the inverse Lipschitz bound at interior points, then use continuity on \(\mathcal T\). Since \(Dm_b(\theta)h=\E_\theta[b(X)h^\top s_\theta(X)]\), boundedness of \(b\) and Cauchy--Schwarz give a uniform positive lower bound on Fisher information in unit directions (Section S5.3 of the supplement). Let \(C_{\kappa,\lambda}(\theta;W)\) be the constant in \cref{thm:all-regime-efficiency} at reference point \(\theta\). Continuity and strict positivity of this constant on \(\mathcal T\) are separate assumptions.

\Needspace{8\baselineskip}
\begin{theorem}[Efficiency on compact sets]
\label{thm:compact-regular-main}
Suppose \Cref{ass:compact-regularity} holds and fix \(W\succ0\).
Assume that the pointwise constant \(C_{\kappa,\lambda}(\theta;W)\) from \Cref{thm:all-regime-efficiency} is continuous and strictly positive on \(\mathcal{T}\).
Under the scaling in \cref{eq:all-regime-limits},
\begin{equation}
\label{eq:compact-regular-relative-main}
  \lim_{n\to\infty}
  \inf_{\widehat{\psi}_n:(\varepsilon_n,\delta_n)\text{-DP}}
  \sup_{\theta\in \mathcal{T}}
  \frac{\sigma_n^{-2} \E_\theta \norm{\widehat{\psi}_n-\psi(\theta)}_W^2}
       {C_{\kappa,\lambda}(\theta;W)}
  =1.
\end{equation}
\end{theorem}

One sequence of private estimators has normalized risk at most \(C_{\kappa,\lambda}(\theta;W)+o(1)\) uniformly on \(\mathcal T\). The lower bound makes the worst-case ratio sharp. Without dividing by the local constants, the same construction gives an upper bound by their maximum, and interior lower bounds approach that maximum by continuity:
\begin{equation}
\label{eq:compact-minimax-risk}
  \lim_{n\to\infty} \sigma_n^{-2}
  \inf_{\widehat{\psi}_n:(\varepsilon_n,\delta_n)\text{-DP}}
  \sup_{\theta\in \mathcal{T}} \E_\theta \norm{\widehat{\psi}_n-\psi(\theta)}_W^2
  =\max_{\theta\in \mathcal{T}} C_{\kappa,\lambda}(\theta;W).
\end{equation}

The pilot uses the first \(n_1\) records, with \(n_1/n\to0\), \(n_1\to\infty\), and \(n_1\gamma_n\to\infty\). It adds noise to the average of \(b(X_i)\), projects the noisy average onto \(m_b(\mathcal T)\), and applies the inverse moment map. The fourth moment of its error is bounded uniformly by a constant times \(n_1^{-2}+(n_1\gamma_n)^{-4}\). The second stage treats the pilot estimate as the center and uses the remaining records. For finite \(\lambda\), the local risk bound applies when the true parameter lies in the shrinking window about that center. The fourth-moment bound controls the risk outside the window. In the transition, Gaussian noise added to the calibrated counts and a rescaling of the output account for using only the second block.

Each stage can use the full privacy parameters because the blocks are disjoint and fixed in advance. If a record in the first block is replaced, the final release is a post-processing of the private pilot with the second block held fixed. If a record in the second block is replaced, the pilot law is unchanged and the second release is private conditional on the pilot. Section S5 of the supplement proves both risk limits.

For example, consider estimating the mean \(\theta\) in the unit-variance normal model on a compact interval of positive length. The pilot can use \(b(x)=\mathbf 1\{x\le0\}\), whose mean is \(\Phi(-\theta)\), with \(\Phi\) the standard normal distribution function. Its derivative is bounded away from zero in magnitude on the interval, so the moment map has a Lipschitz inverse. The square-root normal density is smooth in \(L^2\). Shifting the data and target by the same amount preserves privacy and squared error, so the local constant is independent of location. It is positive at the privacy endpoint by \cref{thm:line-profile-minimax} and for \(\lambda>0\) by the nonprivate Fisher lower bound on the \(\sigma_n^2\) scale. The compact-set theorem thus applies in all three regimes.

\section{Applications}
\label{sec:model-examples}

These examples show when the exact benchmark has a closed form and which statistics attain it. Noisy averages attain the bound for Bernoulli probabilities, bounded means, and categorical contrasts. In Gaussian location, a sign statistic suffices when privacy dominates. In the transition, clipping is optimal among noisy averages of fixed bounded statistics. For stratified binary rates, the privacy term grows faster than the sampling term as the sampling probability of a stratum decreases.

We compare regimes on the squared-error scale \(\sigma_n^2\), asymptotic to \(\tau_n^{-2}\) when privacy dominates. Section S7 of the supplement gives the proofs.

\subsection{Bernoulli probabilities and bounded means}
\label{subsec:bernoulli-bounded-means}

A noisy sample average attains the exact constant in two related problems. We first estimate a Bernoulli probability \(\vartheta\) near a fixed \(\vartheta_0\in(0,1)\), then the mean \(\mu_P=\E_P X\) for any law \(P\) on a known interval \([\ell,r]\), with \(\ell<r\). Both problems use independent, identically distributed records, squared-error loss, and replacement privacy. The local Bernoulli bound also yields the global bounded-mean lower bound.

Let \(D=r-\ell\) and let \(\Pi_{[\ell,r]}\) denote projection onto \([\ell,r]\). One replacement changes the sample mean by at most \(D/n\), so we scale the independent noise \(N_n\) from \cref{eq:finite-budget-scalar-noise} by \(D/n\). Projection preserves privacy and cannot increase squared error. For \(\gamma_n>0\), the estimator is
\begin{equation}
\label{eq:bounded-mean-estimator}
  \widehat{\mu}_n
  =\Pi_{[\ell,r]}
  \left(
    \frac{1}{n}\sum_{i=1}^n X_i+\frac{D N_n}{n}
  \right).
\end{equation}
If \(\gamma_n=0\), we use a fixed output in \([\ell,r]\).

For Bernoulli data, take \([\ell,r]=[0,1]\). Averaging a rule over record permutations preserves privacy and risk and makes it depend only on the success count. A replacement changes the count by at most one, so privacy on this one-dimensional input space is governed by absolute distance.

\begin{theorem}[Bernoulli probabilities]
\label{thm:bernoulli-local-efficiency}
For independent Bernoulli observations with success probability \(\vartheta\) and squared-error loss, assume \cref{eq:all-regime-limits}. Fix \(\vartheta_0\in(0,1)\) and let \(R_n\to\infty\) satisfy \(\sigma_n R_n\to0\).
Then
\begin{equation}
\label{eq:bernoulli-local-minimax-risk}
  \lim_{n\to\infty}
  \sigma_n^{-2}
  \inf_{\widehat{\vartheta}_n:(\varepsilon_n,\delta_n)\text{-DP}}
  \sup_{|\vartheta-\vartheta_0|\le\sigma_n R_n}
  \E_{\vartheta}(\widehat{\vartheta}_n-\vartheta)^2
  =\frac{\lambda\vartheta_0(1-\vartheta_0)+v_\kappa}{1+\lambda}.
\end{equation}
At \(\lambda=\infty\), the right-hand side is defined by its limit as \(\lambda\to\infty\).
\end{theorem}

The weights \(\lambda/(1+\lambda)\) and \(1/(1+\lambda)\) are the limiting shares of the squared sampling and privacy scales in \(\sigma_n^2\), respectively. In the transition, translation averaging in the Gaussian count limit separates the Bernoulli sampling variance from the optimal privacy noise variance (Section S7.1 of the supplement). The noisy sample proportion attains the resulting constant without using \(\vartheta_0\).

For the global bounded-mean lower bound, restrict \(P\) to laws that put probability \(\vartheta\) at \(r\) and \(1-\vartheta\) at \(\ell\). The mean is \(\ell+D\vartheta\), so the local Bernoulli bound at \(\vartheta_0=1/2\) transfers with a factor of \(D^2\) in squared error. The upper bound for \cref{eq:bounded-mean-estimator} holds over the full class \(\mathfrak P_{[\ell,r]}\) of laws supported on \([\ell,r]\).

\begin{theorem}[Bounded means]
\label{thm:bounded-mean-global-efficiency}
For the mean of independent observations with common law \(P\in\mathfrak P_{[\ell,r]}\), assume \cref{eq:all-regime-limits}. Under squared-error loss,
\begin{equation}
\label{eq:bounded-mean-global-minimax-risk}
  \lim_{n\to\infty}
  \sigma_n^{-2}
  \inf_{\widehat{\mu}_n:(\varepsilon_n,\delta_n)\text{-DP}}
  \sup_{P\in\mathfrak{P}_{[\ell,r]}}
  \E_P[(\widehat{\mu}_n-\mu_P)^2]
  = D^2\frac{\lambda/4+v_\kappa}{1+\lambda}.
\end{equation}
At \(\lambda=\infty\), the right-hand side is defined by its limit as \(\lambda\to\infty\).
\end{theorem}

The variance is at most \(D^2/4\), with equality for the law that puts probability \(1/2\) at each endpoint.
The privacy factor \(D^2v_\kappa\) comes from the full interval width. The endpoint submodel thus captures both costs. The next example uses the full categorical count experiment to retain the sampling variance at a specified reference law.

\subsection{Categorical contrasts across privacy regimes}
\label{subsec:categorical-contrast}

Differences between survey response proportions and mean scores for ordered ratings can both be expressed as categorical contrasts. We ask whether a noisy average of the assigned scores is optimal even when competing private estimators can use the full labels. Observe \(n\) independent labels \(X_i\in\{1,\ldots,k\}\), for fixed \(k\ge2\), with common probability vector \(\pi\) in the simplex \(\mathsf S_{k-1}=\{\pi\in[0,1]^k:\sum_j\pi_j=1\}\). For fixed scores \(c=(c_1,\ldots,c_k)^\top\), the target is \(\psi(\pi)=c^\top\pi\), and the loss is squared error. Let \(D_c=\max_jc_j-\min_jc_j\) be the width of the score range and \(s_c^2(\pi)=\sum_j\pi_j\{c_j-\psi(\pi)\}^2\) the variance of the score \(c_X\) for a single label \(X\). Privacy covers replacements between any two categories.

\begin{theorem}[Categorical contrast efficiency]
\label{thm:categorical-contrast-efficiency}
Assume \cref{eq:all-regime-limits} and fix a reference vector \(\pi_0\) with all entries positive. For any \(R_n\to\infty\) with \(\sigma_nR_n\to0\), define, for all sufficiently large \(n\),
\(\mathcal T_n=\{\pi\in\mathsf S_{k-1}:\|\pi-\pi_0\|_1/2\le\sigma_nR_n\}\).
Then
\begin{equation}
\label{eq:categorical-contrast-efficiency}
  \lim_{n\to\infty}\sigma_n^{-2}
  \inf_{\widehat\psi_n:(\varepsilon_n,\delta_n)\text{-DP}}
  \sup_{\pi\in\mathcal T_n}\E_\pi(\widehat\psi_n-c^\top\pi)^2
  =\frac{\lambda s_c^2(\pi_0)+D_c^2v_\kappa}{1+\lambda},
\end{equation}
with \(s_c^2(\pi_0)\) at \(\lambda=\infty\). The noisy average \(n^{-1}\sum_i c_{X_i}+D_cN_n/n\) attains the bound without using \(\pi_0\), with \(N_n\) from \cref{eq:finite-budget-scalar-noise} independent of the sample and a fixed output if \(\gamma_n=0\).
\end{theorem}

At an interior reference law, local changes in the probabilities span the entire zero-sum count space. For finite \(\lambda\), averaging over translations of this space reduces the limiting problem to an additive-noise rule without assuming that the original estimator uses only the scalar contrast. Moving mass between the categories with the smallest and largest scores gives the largest change in the contrast per unit of replacement distance. This gives the sharp privacy term (Section S7.3 of the supplement).

The sampling term depends on the variance at \(\pi_0\), while the privacy term depends on the assigned scores only through their range. The full count argument shows that an estimator using all category counts cannot improve on the leading risk of the noisy scalar average.

\subsection{Gaussian location contrasts}
\label{subsec:gaussian-location-contrasts}

Mean contrasts can compare conditions in paired measurements. Unlike the categorical score average, however, the Gaussian sample contrast has unbounded replacement sensitivity. Let \(X_1,\ldots,X_n\) be independent \(N_p(\theta,\Sigma)\) observations on \(\R^p\), with fixed \(p\) and known \(\Sigma\succ0\). We estimate \(a^\top\theta\) for fixed \(a\in\R^p\setminus\{0\}\) under squared-error loss near \(\theta_0\). When privacy dominates, a bounded sign statistic attains the exact constant over all private estimators.

\begin{proposition}[Gaussian location contrasts when privacy dominates]
\label{prop:gaussian-location-contrast}
Under \cref{eq:privacy-dominated-regime}, for the neighborhoods \(\Theta_n\) in \cref{eq:privacy-local-parameter-set} with \(R_n\to\infty\) sufficiently slowly,
\begin{equation}
\label{eq:gaussian-location-contrast-risk}
  \lim_{n\to\infty}
  \tau_n^2
  \inf_{\widehat{\psi}_n:(\varepsilon_n,\delta_n)\text{-DP}}
  \sup_{\theta\in\Theta_n}
  \E_\theta[(\widehat{\psi}_n-a^\top\theta)^2]
  =2\pi v_\kappa a^\top\Sigma a.
\end{equation}
\end{proposition}

By \cref{thm:scalar-target-efficiency}, the constant is \(d_a^2v_\kappa\), where \(d_a=q_0^*(a)\) measures the largest first-order change in the contrast per unit of local total variation.
The Gaussian score \(\Sigma^{-1}(X-\theta_0)\) gives \(q_0(h)=\sqrt{h^\top\Sigma^{-1}h}/\sqrt{2\pi}\).
By Cauchy--Schwarz, the maximum of \(a^\top h\) over \(q_0(h)\le1\) is \(d_a=\sqrt{2\pi a^\top\Sigma a}\), attained in the direction \(\Sigma a\).
Thus the constant depends on the contrast only through the variance \(a^\top\Sigma a\) of \(a^\top X\).

For attainment, use \cref{eq:extremal-stat-estimator} with \((d_a/2)\operatorname{sign}\{a^\top(X-\theta_0)\}\), taking \(\operatorname{sign}(0)=0\).
The probability of a positive sign is \(\Phi(a^\top(\theta-\theta_0)/\sqrt{a^\top\Sigma a})\), with derivative \(1/d_a\) in \(a^\top\theta\) at the center. The mean of the sign is twice this probability minus one. Scaling by \(d_a/2\) therefore matches the target derivative with range width \(d_a\).

\subsubsection{Choosing a statistic in the Gaussian transition}
\label{subsubsec:gaussian-transition}

In the transition, retaining magnitudes can reduce sampling variance at the cost of a wider range and more privacy noise. For independent \(N(\theta,1)\) observations, we study noisy averages of a fixed bounded measurable statistic \(f:\R\to\R\), with range width \(D_f=\operatorname{osc}(f)\). For \(G\sim N(0,1)\), the conditions \(\E f(G)=0\) and \(\E[Gf(G)]=1\) center the correction and match the target derivative at \(\theta_0\). The release is
\[
  \theta_0+\frac1n\sum_{i=1}^n f(X_i-\theta_0)+\xi_n.
\]
The noise \(\xi_n\) is independent of the sample, but its law may depend on \(n\). The release must satisfy \((\varepsilon_n,\delta_n)\)-DP; when both privacy parameters are zero, use a constant output. The closed form below gives the constant on the squared-error scale \(\sigma_n^2\) for this class of releases. The unrestricted constant is given by the partition optimization in \cref{thm:all-regime-efficiency}.

\Needspace{22\baselineskip}
\begin{proposition}[Exact Gaussian transition constant for bounded-statistic releases]
\label{prop:gaussian-transition-bounds}
In the unit-variance Gaussian location model with target \(\theta\), assume \cref{eq:all-regime-limits} with \(0<\lambda<\infty\).
Let \(c_*>0\) be the unique solution to the first identity below, and define \(p_*\) by the second:
\begin{equation}
\label{eq:gaussian-optimal-clipping}
  \lambda \E \max(|G|-c_*,0)=4v_\kappa c_*,
  \qquad
  p_*=\Pr(|G|\le c_*).
\end{equation}
The optimal asymptotic constant in this class, on a sufficiently slowly expanding local window, is
\begin{equation}
\label{eq:gaussian-transition-clipping-constant}
  \frac{\lambda}{(1+\lambda)p_*}.
\end{equation}
It is attained by using
\[
  f_*(y)=\frac{\max(-c_*,\min(y,c_*))}{p_*},
  \qquad
  \xi_n=\frac{2c_*}{n p_*}N_n,
\]
with \(N_n\) in \cref{eq:finite-budget-scalar-noise} independent of the data.
\end{proposition}

For fixed \(f\), the smallest leading privacy term is \(v_\kappa D_f^2\) on the \(\tau_n^{-2}\) scale, attained by calibrating the noise to the range width.
On the same scale, the sampling term is \(\lambda\,\E f(G)^2\).
Minimizing their sum under the two moment constraints gives the clipping equation (Section S7.4 of the supplement).
As \(\lambda\) increases at fixed \(v_\kappa\), the optimal threshold rises, so fewer observations are clipped and the sampling variance falls.
As \(v_\kappa\) increases at fixed \(\lambda\), the threshold falls, narrowing the range and reducing sensitivity.

The clipping constant tends to \(2\pi v_\kappa\) as \(\lambda\downarrow0\) and to \(1\) as \(\lambda\to\infty\), the unrestricted endpoint constants. The unrestricted transition constant remains variational. By contrast, the next example gives a closed form over all private estimators in the transition.

\subsection{Joint stratified binary rates}
\label{subsec:stratified-binary}

Pooled event rates can hide differences across groups in surveillance and demographic reporting. We determine the exact risk of releasing all stratum-specific rates while protecting both group membership and outcome. Observe \(n\) independent pairs \((S_i,Y_i)\) with a common law, where \(S_i\in\{1,\ldots,d\}\) for fixed \(d\ge2\) and \(Y_i\in\{0,1\}\). For a single pair \((S,Y)\),
\[
  \Pr_\theta(S=j)=\pi_j>0,
  \qquad
  \Pr_\theta(Y=1\mid S=j)=\theta_j,
  \qquad
  \sum_{j=1}^d\pi_j=1.
\]
The sampling probabilities \(\pi_j\) are known. We estimate \(\theta=(\theta_1,\ldots,\theta_d)\in[0,1]^d\) under quadratic loss with fixed diagonal \(W=\operatorname{diag}(w_1,\ldots,w_d)\succ0\). Knowing the probabilities does not reveal the realized stratum counts. One replacement may change both entries of a pair, so a guarantee that protects outcomes with the stratum labels held fixed does not suffice.

Changing a rate transfers mass between the two outcomes within a stratum. A rate perturbation \(h\) induces the mass shift \(Bh\), with \((Bh)_{j,1}=\pi_jh_j\), \((Bh)_{j,0}=-\pi_jh_j\), and \(\|Bh\|_{E_{2d}}=q_\pi(h):=\sum_j\pi_j|h_j|\). A replacement can also move mass across strata. To handle such moves, we use a count-to-rate map on the full zero-sum space \(E_{2d}\):
\[
  (Tx)_j=\frac{x_{j,1}-x_{j,0}}{2\pi_j},
  \qquad x\in E_{2d}.
\]
The map satisfies \(TBh=h\) and \(q_\pi(Tx)\le\|x\|_1/2\). It recovers model rate changes, and applying it before a private rate rule preserves the guarantee on the full count space.

At the reference point \(\theta_*=(1/2,\ldots,1/2)\), success and failure are equally likely within each stratum. Applying \(T\) to the centered empirical frequencies gives the success count minus the failure count in stratum \(j\), divided by \(2n\pi_j\). Let \(Z_{\kappa,j}\) be independent copies of the scalar noise in \cref{subsec:scalar-profile-constant}, independent of the sample. For \(\eta_n>0\) from \cref{lem:ambient-finite-calibration}, the estimator is
\begin{equation}
\label{eq:stratified-binary-release}
 \widehat{\theta}_j=\Pi_{[0,1]} \left\{
 \frac{1}{2}+\frac{1}{2n\pi_j}\sum_{i=1}^n
       \mathbf{1}\{S_i=j\}(2Y_i-1)
 +\frac{Z_{\kappa,j}}{n\eta_n \pi_j}\right\}.
\end{equation}
When \(\eta_n=0\), we use a fixed output.
The scaled coordinate noises \(Z_{\kappa,j}/\pi_j\) jointly satisfy the profile for \(q_\pi\) (Section S7.5 of the supplement). Since \(T\) does not increase replacement distance, calibration by \(\eta_n\) gives \((\varepsilon_n,\delta_n)\)-DP for replacements of the entire pair \((S,Y)\).

The estimate in stratum \(j\), before adding noise or projecting, is unbiased and has variance \(\{1/(4\pi_j)-(\theta_j-1/2)^2\}/n\). The weighted sampling variance is therefore largest at \(\theta_*\). Combining this maximum with the privacy variance gives
\[
 A_{\pi,W}=\sum_j \frac{w_j}{4\pi_j},\qquad
 B_{\pi,W}=\sum_j \frac{w_j}{\pi_j^2},\qquad
 C_{\pi,W}^{\kappa,\lambda}
 =\frac{\lambda A_{\pi,W}+v_\kappa B_{\pi,W}}{1+\lambda},
\]
with \(C_{\pi,W}^{\kappa,\infty}=A_{\pi,W}\).

\begin{theorem}[Joint stratified binary rates]
\label{thm:stratified-binary-efficiency}
Under \cref{eq:all-regime-limits} with \(d\), \(\pi\), and \(W\) fixed, the global minimax constant satisfies
\begin{equation}
\label{eq:stratified-binary-global}
 \lim_{n\to\infty} \sigma_n^{-2}
 \inf_{\widehat{\theta}:(\varepsilon_n,\delta_n)\text{-DP}}
 \sup_{\theta\in[0,1]^d}
 \E_\theta \norm{\widehat{\theta}-\theta}_W^2
 =C_{\pi,W}^{\kappa,\lambda}.
\end{equation}
The release in \cref{eq:stratified-binary-release} attains this constant.
\end{theorem}

When both terms contribute, the privacy term is larger relative to the sampling term in strata with smaller sampling probabilities. Comparing fixed designs, halving \(\pi_j\) doubles the sampling factor \(1/(4\pi_j)\) but quadruples the privacy factor \(v_\kappa/\pi_j^2\), because the noise is scaled by \(1/\pi_j\) to recover the rate. The factors enter with the same sampling and privacy weights as in \cref{eq:bernoulli-local-minimax-risk}. The global lower bound comes from local windows around \(\theta_*\) (Section S7.5 of the supplement).

At \(\theta_*\), the Gaussian count fluctuation splits into a rate component and an independent residual. Averaging over the residual reduces the lower bound to the rate space even for rules using all the counts. There the weighted \(\ell^1\) norm and diagonal loss allow independent coordinate noises to attain the joint bound. The map \(T\) ensures that the attaining rule is private on the full count space.

\section{Discussion}
\label{sec:discussion}

Privacy constrains the release under every record replacement, whereas risk is evaluated within the sampling model. The limiting profile retains this distinction and shows why the balance between the multiplicative and additive terms can change the leading constant even at a fixed privacy scale. When privacy dominates, the scalar total variation modulus identifies both the hardest direction and the smallest range width compatible with matching the target to first order. The exact constant is the squared modulus times the optimal noise variance at unit sensitivity.

When sampling and privacy errors are comparable, reconstruction from cell labels extends the Gaussian count lower bound to all private estimators, and calibrated count releases attain it.
The constant reduces to the classical Fisher information bound when sampling dominates, and under the compact-set conditions a private preliminary estimate allows uniform attainment of the local benchmarks in all three regimes.

The examples show how the sampling and privacy terms can favor different statistics. For a categorical contrast, the score variance determines the sampling term, and the score range determines the privacy term. A noisy average attains the exact constant even when competing estimators can use all the category counts. For Gaussian location, the clipping threshold changes both the variance and the range of the statistic. Within the class of noisy averages of a fixed bounded statistic, the optimal threshold balances these terms; the unrestricted transition constant remains variational. For stratified binary rates, reducing the count vector to rate coordinates preserves privacy on the full count space. The weighted \(\ell^1\) norm and diagonal loss then allow independent scalar noises to attain the joint optimum.

Exact constants show what rates alone can miss: two procedures with the same rate can differ in precision, and the statistic that attains the best precision can change with the relative sizes of the sampling and privacy errors. Choosing the statistic is therefore part of the efficiency problem, alongside choosing how to privatize it.

\section*{Declarations}
\addcontentsline{toc}{section}{Declarations}
\label{sec:declarations}
\par\medskip\noindent\textbf{Funding.}
  The research of Tony Cai was supported in part by NSF grant DMS-2413106 and NIH grants R01-GM123056 and R01-GM129781.
  \par\medskip\noindent\textbf{Competing interests.}
  The authors declare no competing interests.
  \par\medskip\noindent\textbf{Data availability.}
  No datasets were generated or analysed in this theoretical study.
  \par\medskip\noindent\textbf{AI use declaration.}
The authors used ChatGPT to assist with language editing and some aspects of proof development. They take full responsibility for the correctness of the proofs and the content of the final manuscript.

\begingroup
\small
\renewcommand{\bibsection}{\section*{\refname}\addcontentsline{toc}{section}{\refname}}
\setlength{\bibsep}{0.45em}
\providecommand{\bibcommenthead}{}
\let\burl\url

\endgroup

\clearpage
\appendix
\renewcommand{\thesection}{S\arabic{section}}
\numberwithin{equation}{section}
\section*{Supplementary material}
\label{sec:supplementary-material}
\pdfbookmark[1]{Supplementary material}{supplement}
\noindent\textbf{Guide to the proofs.}
\Cref{sec:profile-geometry} establishes the tools for passing privacy to limits and evaluating the resulting risks.
\Cref{sec:privacy-bounds,sec:profile-kernel-attainment} prove \cref{thm:privacy-regime-efficiency}: the first extracts a limiting rule, and the second implements such a rule on the original sample.
\Cref{sec:count-limits-projective-transfer} proves \cref{thm:all-regime-efficiency} by transferring the categorical lower bound to general observations and constructing an attaining release from calibrated counts.
\Cref{sec:compact-parameter-efficiency} proves the compact-set results in \cref{thm:compact-regular-main} and \cref{eq:compact-minimax-risk}.
\Cref{sec:scalar-target-proofs} proves the exact scalar noise bound in \cref{thm:line-profile-minimax}, establishes minimum sensitivity, and combines the two in \cref{thm:scalar-target-efficiency}. \Cref{sec:example-proofs} gives the model-specific proofs.

\bigskip
\newcommand{\proofentry}[1]{%
  \par\smallskip\noindent
  \hyperref[#1]{\makebox[2.5em][l]{\ref*{#1}}\nameref*{#1}\dotfill\pageref*{#1}}\par}
\proofentry{sec:profile-geometry}
\proofentry{sec:privacy-bounds}
\proofentry{sec:profile-kernel-attainment}
\proofentry{sec:count-limits-projective-transfer}
\proofentry{sec:compact-parameter-efficiency}
\proofentry{sec:scalar-target-proofs}
\proofentry{sec:example-proofs}

\clearpage
\section{Privacy Profile Preliminaries}
\label{sec:profile-geometry}

This section establishes the properties of the privacy profile used in the lower bounds and attaining procedures. We first show that the profile is preserved under weak convergence and that a compatible rule on a dense set extends to the full input space. We then construct admissible rules of finite risk for bounded linear queries and use translation invariance to evaluate the risk in location experiments.

\noindent\textbf{Notation.}
Unless stated otherwise, notation follows the main paper. Write \(P_0=P_{\theta_0}\), \(p_0=p_{\theta_0}\), and \(s_0=s_{\theta_0}\)
for the reference law, density, and score. Write \(\mathcal L(Z)\) for the law of a random variable \(Z\). The arrow \(\Rightarrow\) denotes weak convergence of laws or convergence in distribution of random variables. For a topological space \(\mathcal Z\), write \(\mathcal B(\mathcal Z)\) for its Borel sets and \(C_b(\mathcal Z)\) for its bounded continuous real-valued functions. If \(\mathcal Z\) is compact, write \(C(\mathcal Z)=C_b(\mathcal Z)\). We use \(a_n\lesssim b_n\) to mean \(a_n\le C b_n\), with \(C\) independent of \(n\) and of the parameters over which the bound is uniform.
For \(1\le r<\infty\) and a vector-valued function \(g\), set \(\|g\|_{L^r(P)}=(\E_P\|g(X)\|_2^r)^{1/r}\); for a scalar function, use absolute value in place of the Euclidean norm. Write \(\Var_P\) for variance under \(P\) and \(\Var_\theta\) for variance under \(P_\theta\) (or the corresponding product law when applicable). Omit the subscript when the law is clear.

\subsection{The privacy constraint on a normed space}

We use \(\mathcal K_\kappa^m(E)\) as defined in \cref{eq:privacy-profile-kernel-class}, with \(\Delta_\kappa\) from \cref{eq:limit-defect-profile}. The input space \(E\) may be the observation tangent space, a finite count space, or a normed space for a particular query. We apply the same eventwise inequality to laws on the compactified output space when extracting limits.

\subsection{Continuity and extension of profile kernels}

Weak convergence need not give convergence of every event probability. To preserve privacy, we first derive a bound in total variation for nearby inputs and show that the eventwise inequalities are closed under weak convergence. Together these facts let us construct a rule on the full input space from limits on a dense set.

For \(t\ge0\), write \(\phi_\kappa(t)=\int_0^t e^{\kappa s}\,ds\) and \(\omega_\kappa(t)=\min\{1,\phi_\kappa(t)\}\). Below, \(a\wedge b=\min\{a,b\}\).
Comparing the profile inequality in both orders gives a common total variation modulus for the output laws.

\begin{lemma}[Total variation modulus]
\label{lem:profile-tv-modulus}
Let \(\mathcal Z\) be a standard Borel space, and let \(\{K_x:x\in E\}\) be probability laws on \(\mathcal Z\) satisfying
\[
  K_x(A)
  \le
  e^{\kappa\norm{x-x'}_E}K_{x'}(A)
  +\Delta_\kappa\bigl(\norm{x-x'}_E\bigr)
\]
for every \(x,x'\in E\) and \(A\in\mathcal B(\mathcal Z)\).
Then
\[
  d_{\TV}(K_x,K_{x'})
  \le
  \omega_\kappa\bigl(\norm{x-x'}_E\bigr),
  \qquad x,x'\in E.
\]
\end{lemma}

\begin{proof}
Put \(d=\norm{x-x'}_E\).
The profile inequality gives, for every Borel set \(A\),
\[
  K_x(A)-K_{x'}(A)
  \le
  e^{\kappa d}-1+\Delta_\kappa(d)
  =
  \phi_\kappa(d).
\]
The same bound holds after interchanging \(x\) and \(x'\).
Taking the supremum over \(A\), and using \(d_{\TV}\le1\), proves the claim.
\end{proof}

\begin{lemma}[Weak closure of profile inequalities]
\label{lem:profile-weak-closure}
Let \(\mathcal Z\) be a Polish space, that is, a separable space with a compatible complete metric.
Let \(\mu_n,\nu_n,\mu,\nu\) be probability laws on \(\mathcal Z\). Suppose \(\mu_n\Rightarrow\mu\), \(\nu_n\Rightarrow\nu\), \(c_n\ge1\), \(b_n\ge0\), \(c_n\to c\in[1,\infty)\), and \(b_n\to b\ge0\).
If
\[
  \mu_n(A)\le c_n\nu_n(A)+b_n,
  \qquad A\in\mathcal B(\mathcal Z),
\]
for every \(n\), then
\[
  \mu(A)\le c\nu(A)+b,
  \qquad A\in\mathcal B(\mathcal Z).
\]
\end{lemma}

\begin{proof}
For every \(\varphi\in C_b(\mathcal Z)\) with \(0\le\varphi\le1\), integrate the assumed inequality over the events \(\{\varphi>t\}\) for \(0\le t\le1\) to get
\[
  \int\varphi\,d\mu_n
  \le
  c_n\int\varphi\,d\nu_n+b_n.
\]
Passing to the limit yields the same inequality with \((\mu,\nu,c,b)\) in place of \((\mu_n,\nu_n,c_n,b_n)\).
Finally, regularity of finite Borel measures on a Polish space gives the hockey-stick representation
\[
  \sup_{A\in\mathcal B(\mathcal Z)}
  \bigl\{\mu(A)-c\nu(A)\bigr\}
  =
  \sup_{\substack{\varphi\in C_b(\mathcal Z)\\0\le\varphi\le1}}
  \left\{
    \int\varphi\,d\mu-c\int\varphi\,d\nu
  \right\}.
\]
For the inequality from right to left, integrate the event expression over the level sets of \(\varphi\). For the reverse inequality, fix a Borel set \(A\), and choose a closed subset of \(A\) and an open superset whose difference has arbitrarily small \((\mu+c\nu)\)-measure. A continuous function taking values in \([0,1]\), equal to one on the closed set and zero outside the open set, approximates the event expression to within that measure. The limiting inequality for continuous functions therefore proves the assertion for all Borel events.
\end{proof}

\begin{lemma}[Extension from a dense tangent set]
\label{lem:dense-profile-extension}
Let \(E\) be a separable Banach space, let \(\mathcal D\subset E\) be dense, and let \(\mathcal Z\) be standard Borel.
Suppose that the family \(\{K_f:f\in\mathcal D\}\) of probability laws on \(\mathcal Z\) satisfies
\[
  K_f(A)
  \le
  e^{\kappa\norm{f-g}_E}K_g(A)
  +\Delta_\kappa\bigl(\norm{f-g}_E\bigr)
\]
for every \(f,g\in\mathcal D\) and \(A\in\mathcal B(\mathcal Z)\).
Then it admits a unique total-variation-continuous Borel Markov-kernel extension \(\{K_f:f\in E\}\) satisfying the same profile inequality.
Moreover,
\[
  d_{\TV}(K_f,K_g)
  \le
  \omega_\kappa\bigl(\norm{f-g}_E\bigr),
  \qquad f,g\in E.
\]
\end{lemma}

\begin{proof}
By the argument in \Cref{lem:profile-tv-modulus}, the given family obeys the stated total-variation modulus on \(\mathcal D\).
If \(f_\ell\in\mathcal D\) converges to \(f\in E\), the laws \(K_{f_\ell}\) are therefore Cauchy in total variation.
Completeness of finite signed measures in total variation defines
\[
  K_f=\lim_{\ell\to\infty}K_{f_\ell}
  \qquad\text{in total variation}.
\]
This limit is again a probability law, since total-variation convergence preserves positivity and total mass.
The modulus shows that this definition is independent of the approximating sequence and extends the same modulus to all \(f,g\in E\).

For \(f,g\in E\), choose \(f_\ell,g_\ell\in\mathcal D\) converging to them.
Pass to the limit in total variation in the profile inequality for \((f_\ell,g_\ell)\). The multiplier and additive allowance are continuous in the input distance, so the inequality also holds for \((f,g)\).
For every Borel \(A\),
\[
  |K_f(A)-K_g(A)|\le d_{\TV}(K_f,K_g),
\]
so the total-variation modulus makes \(f\mapsto K_f(A)\) continuous, and hence Borel.
The extension is therefore a Borel Markov kernel.
The total-variation modulus and density of \(\mathcal D\) also prove uniqueness among such extensions.
\end{proof}

Compatible limits on a countable dense set thus suffice for the lower-bound construction. For the upper bound, we first need a feasible rule with finite risk.

\subsection{Profile noise for linear queries}

To show that the extension constant is finite, we construct an admissible rule with finite worst-case risk. For a bounded linear query, we call the added noise \emph{profile noise} if the resulting rule satisfies the privacy profile. At the sampling endpoint, the same construction suffices because the calibrated noise contributes no first-order risk.

\begin{lemma}[Profile noise for linear queries]
\label{lem:finite-dimensional-profile-noise}
For every bounded linear map \(T:E\to\R^m\) on a normed space \(E\), there is a centered random vector \(\zeta_{\kappa,T}\) with finite second moment such that
\[
  x\longmapsto
  \mathcal{L}(Tx+\zeta_{\kappa,T})
\]
belongs to \(\mathcal{K}_\kappa^m(E)\).
\end{lemma}

\begin{proof}
Write the rows of \(T\) as linear functionals with norms \(L_1,\ldots,L_m\) relative to \(\norm{\cdot}_{E}\).
For \(\kappa>0\), add independent centered Laplace variables with respective scales \(mL_j/\kappa\), treating a row with \(L_j=0\) as deterministic.
The total change of the log density under an input shift \(x-x'\) is at most \(\kappa\norm{x-x'}_{E}\), so the resulting channel satisfies the stronger pure profile inequality.
For \(\kappa=0\), use scales \(mL_j/2\).
The likelihood ratio in either direction is then at most \(a=e^{2d}\) for inputs at distance \(d\). For any event with output probabilities \(u\ge v\), the comparisons on the event and its complement give \(u-v\le(a-1)v\) and \(u-v\le(a-1)(1-u)\). Adding gives \(2(u-v)\le(a-1)(1-u+v)\), so the total variation distance is at most \((a-1)/(a+1)=\tanh(d)\le d=\Delta_0(d)\).
In both cases the noise is centered and has moments of every positive order, since its coordinates are Laplace variables or zero.
\end{proof}

The main paper uses this construction to show that the extension constant is finite. In a location experiment, the sharper question is whether additive noise is optimal among all rules.

\subsection{Translation averaging in finite dimensions}

In the location experiments below, the input is a shift plus Gaussian sampling noise and the target is a linear map of the shift. Changing the input by \(s\) and the action by the corresponding target increment preserves loss and privacy. This invariance justifies optimizing additive noise even when the original lower bound allows arbitrary kernels.

For a finite-dimensional normed space \(E\), a linear map \(D:E\to\R^m\), and \(W\succ0\) on \(\R^m\), let
\begin{equation}
\label{eq:additive-noise-risk}
  V_{\kappa,E,D}(W)=\inf_Z \E\norm{Z}_W^2,
\end{equation}
where the infimum is over centered \(\R^m\)-valued noises with finite second moment for which \(x\mapsto\mathcal{L}(Dx+Z)\) belongs to \(\mathcal K_\kappa^m(E)\). For the identity map on \(E\), write \(V_{\kappa,E}(W)=V_{\kappa,E,\mathrm{Id}}(W)\), using linear coordinates on \(E\) for the output. The distinction matters when the full count vector is the input but only one contrast will be released.

\begin{lemma}[Finite-dimensional translation averaging]
\label{lem:vector-translation-averaging}
Let \(E\) be finite-dimensional, \(D:E\to\R^m\) linear, \(W\succ0\), and \(G\) a centered \(E\)-valued Gaussian random vector, possibly degenerate. If the input under parameter \(t\in E\) is \(t+G\) and the target is \(Dt\), then
\begin{equation}
\label{eq:vector-translation-minimax-risk}
  \inf_{L\in\mathcal{K}_\kappa^m(E)}
  \sup_{t\in E}
  \E\int\norm{y-Dt}_W^2\,L_{t+G}(dy)
  =\E\norm{DG}_W^2+V_{\kappa,E,D}(W).
\end{equation}
\end{lemma}

\begin{proof}
An additive rule gives the upper bound. For the converse, we average translations of an arbitrary feasible kernel and show that the resulting limit is additive. When \(E=\{0\}\), the zero rule has zero risk on both sides, so consider \(E\ne\{0\}\).

For a feasible centered \(Z\) independent of \(G\), the error is \(DG+Z\). The cross term has expectation zero, so taking the infimum of the risk over \(Z\) gives the upper bound.
For the converse, suppose a kernel \(L\) has worst-case risk \(C<\infty\).
Fix a bounded convex body \(F\subset E\) with nonempty interior. Put \(F_T=TF\) for \(T>0\), and write \(|F_T|\) for its volume with respect to Lebesgue measure \(ds\) in linear coordinates on \(E\). Define
\begin{equation}
\label{eq:vector-folner-kernel}
  \overline L_x^T(A)
  =\frac1{|F_T|}\int_{F_T}L_{x+s}(A+Ds)\,ds,
\end{equation}
where \(A+Ds=\{y+Ds:y\in A\}\). This is a Borel kernel: one may first draw \(s\) uniformly on \(F_T\), draw from \(L_{x+s}\), and subtract \(Ds\). For each \(s\), the shift \(x\mapsto x+s\) preserves input distances, and the output is translated by the same \(Ds\) at any pair of inputs. Averaging the ordered profile inequalities over \(s\) preserves them.
Moreover, if \(R_L(t)\) denotes the risk of \(L\), then
\begin{equation}
\label{eq:vector-folner-risk}
  R_{\overline L^T}(t)
  =\frac1{|F_T|}\int_{F_T}R_L(t+s)\,ds
  \le C.
\end{equation}
For fixed \(r\in E\), the symmetric difference \(F_T\mathbin\triangle(F_T+r)\) consists of the points in exactly one of the two regions. Its relative volume tends to zero: rescale by \(T\) and use continuity of translations of \(\mathbf1_F\) in \(L^1\) with respect to Lebesgue measure. Thus
\begin{equation}
\label{eq:vector-folner-equivariance}
  \sup_A
  \left|
    \overline L_{x+r}^T(A+Dr)-\overline L_x^T(A)
  \right|
  \le
  \frac{|F_T\mathbin\triangle(F_T+r)|}{|F_T|}
  \longrightarrow0.
\end{equation}

Let \(\mu_T=\overline L_0^T\), and let \(M_T\) be the mixture obtained by drawing \(G\) and then drawing from \(\overline L_G^T\).
Positive definiteness of \(W\) and \cref{eq:vector-folner-risk} make \((M_T)\) tight.
The reverse ordered profile inequality implies, for \(\norm{x}_E\le r\),
\[
  \overline L_x^T(A)
  \ge e^{-\kappa r}
  \{\mu_T(A)-\Delta_\kappa(r)\}.
\]
Write \(p_r=\Pr(\norm{G}_E\le r)>0\) for \(r>0\); a centered Gaussian has positive mass in every neighborhood of zero, including when it is supported on a subspace. Integrating over this ball yields
\begin{equation}
\label{eq:vector-folner-noise-tightness}
  \mu_T(A)
  \le
  \Delta_\kappa(r)+p_r^{-1}e^{\kappa r}M_T(A).
\end{equation}
Given \(\epsilon>0\), first fix \(r>0\) with \(\Delta_\kappa(r)<\epsilon/2\).
Then choose a compact output set \(H\subset\R^m\) with \(\sup_T M_T(H^c)<\epsilon p_r e^{-\kappa r}/2\), and apply \cref{eq:vector-folner-noise-tightness} to \(A=H^c\).
This proves tightness of \((\mu_T)\).

Along a subsequence with \(T\to\infty\), \(\mu_T\Rightarrow\mu\).
By \cref{eq:vector-folner-equivariance}, for every fixed \(x\),
\[
  \overline L_x^T\Rightarrow\mathcal L(Dx+Z),
  \qquad Z\sim\mu.
\]
The eventwise profile inequalities are closed under weak convergence when tested against bounded continuous functions in \([0,1]\), so this additive kernel is feasible.
More explicitly, if \(Z_T\sim\mu_T\) is independent of \(G\), then
\begin{equation}
\label{eq:vector-folner-mixture-tv}
  d_{\TV}\{M_T,\mathcal L(DG+Z_T)\}
  \le
  \E\left[
    1\wedge
    \frac{|F_T\mathbin\triangle(F_T+G)|}{|F_T|}
  \right]
  \longrightarrow0.
\end{equation}
Hence \(M_T\Rightarrow\mathcal L(DG+Z)\), with \(G\) and \(Z\) independent. Lower semicontinuity of squared loss and \cref{eq:vector-folner-risk} give \(C\ge\E\norm{DG+Z}_W^2\).
Since \(DG\) has finite second moment, so does \(Z\) by the triangle inequality in \(L^2\). Therefore
\[
  C\ge\E\norm{DG+Z}_W^2
  =\E\norm{DG}_W^2+\E\norm{Z}_W^2.
\]
The cross term vanishes by independence and \(\E G=0\).
If \(m_Z=\E Z\), translating every output by \(-m_Z\) preserves the profile constraint and reduces the noise risk by \(\norm{m_Z}_W^2\).
Thus \(\E\norm{Z}_W^2\ge V_{\kappa,E,D}(W)\), proving the lower bound.
\end{proof}

\section{Lower Bounds When Privacy Dominates}
\label{sec:privacy-bounds}

To prove the lower bound for arbitrary private estimators, we pass from their release laws to a single limiting rule on \(E_0=L^1_0(P_0)\). Under \cref{eq:privacy-dominated-regime}, the \(L^1\) expansion in \cref{ass:l1-regularity} identifies the model inputs \(h^\top s_0\) without a Gaussian approximation. We first extract limits outside the model in an enlarged output space. We then use bounded risk on model directions to return to \(\R^m\) without changing the risk there.

\subsection*{Proof of the total variation contraction}

The lower bound begins with a comparison of release laws under two product distributions. We change one coordinate law at a time and apply record-level privacy conditionally on the remaining coordinates. This comparison retains both terms of the privacy guarantee separately in the limit.

\begin{proof}[Proof of \Cref{lem:record-tv-contraction}]
Write \(t=d_{\TV}(P,Q)\) and \(a=e^\varepsilon-1\).
Fix an output event \(A\), all records except coordinate \(i\), and put \(g(x)=M(A\mid x,x_{-i})\).
The two ordered inequalities in the privacy definition give
\[
  \sup_x g(x)\le e^\varepsilon\inf_x g(x)+\delta.
\]
Integrating the difference of the level-set probabilities of \(g\) between \(\inf g\) and \(\sup g\) bounds \(\E_Pg-\E_Qg\) by \(t(\sup g-\inf g)\). Therefore
\[
  \E_P g
  \le
  \E_Q g+t(\sup g-\inf g)
  \le
  \bigl(1+(e^\varepsilon-1)t\bigr)\E_Q g+\delta t.
\]

Put \(c=1+at\), and, for \(0\le i\le n\), let \(\mu_i=P^{\otimes i}\otimes Q^{\otimes(n-i)}\).
Applying the preceding inequality conditionally at coordinate \(i\) gives
\[
  (M\circ\mu_i)(A)
  \le
  c(M\circ\mu_{i-1})(A)+\delta t,
  \qquad 1\le i\le n.
\]
Iteration gives
\[
  (M\circ P^{\otimes n})(A)
  \le
  c^n(M\circ Q^{\otimes n})(A)
  +\delta t\sum_{i=0}^{n-1}c^i.
\]
When \(a>0\),
\[
  t\sum_{i=0}^{n-1}c^i=\frac{c^n-1}{a},
\]
including when \(t=0\), which proves \cref{eq:tv-contraction}.
When \(a=0\), direct summation gives the stated term \(n\delta t\).
Interchanging \(P\) and \(Q\) gives the reverse ordered inequality.
\end{proof}

\subsection{Convergence of the privacy profile}
\label{subsec:finite-local-profiles}

For diverging \(\tau_n\), bounded mean-zero density perturbations of size \(\tau_n^{-1}\) give genuine observation laws, not necessarily in the model. We compute the limits of both terms in the finite-sample comparison at this separation before extracting any limiting output laws.

Work under \Cref{eq:privacy-dominated-regime,ass:l1-regularity}.
Because the observation space is standard Borel, \(E_0\) is separable. Its essentially bounded, mean-zero functions, denoted by \(L^\infty_0(P_0)\), are dense in \(E_0\).
Fix a countable set \(\mathcal D\subset L^\infty_0(P_0)\) that is dense in \(E_0\) and contains zero.
For every \(f\in\mathcal D\) and all sufficiently large \(n\), let
\[
  \frac{dP_{n,f}}{dP_0}=1+\frac{f}{\tau_n}.
\]
This is a probability law because \(f\) is centered, and it is nonnegative for all sufficiently large \(n\).
At the finitely many remaining indices for this \(f\), set \(P_{n,f}=P_0\). No cutoff uniform over \(\mathcal D\) is needed.

For indices with \(\gamma_n>0\) and for \(u\ge0\), write
\[
  \alpha_n(u)
  =n\log\left(1+\frac{\kappa_n u}{n}\right),
\]
and
\[
  D_n(u)
  =
  \begin{cases}
    \displaystyle
    \frac{1-\kappa_n}{\kappa_n}
    \left[
      \left(1+\frac{\kappa_n u}{n}\right)^n-1
    \right],&\kappa_n>0,\\[2ex]
    u,&\kappa_n=0.
  \end{cases}.
\]
The contraction inequality expresses the finite-sample comparison through \(\alpha_n\) and \(D_n\).
Their limits give the exponent of the multiplier and the additive allowance in \cref{eq:ambient-profile}.

\begin{lemma}[Convergence of the privacy profile]
\label{lem:finite-local-profile}
Use \cref{eq:privacy-coordinates} and suppose \(\gamma_n>0\) eventually and \(\kappa_n\to\kappa\). Let \(M_n\) be \((\varepsilon_n,\delta_n)\)-DP kernels, let \(P_n,Q_n\) be distributions of an individual observation, and suppose that
\[
  d_n
  =
  \tau_n d_{\TV}(P_n,Q_n)
  \longrightarrow d\in[0,\infty).
\]
Then, for every \(n\) with \(\gamma_n>0\) and every measurable output event \(A\),
\[
  (M_n\circ P_n^{\otimes n})(A)
  \le
  e^{\alpha_n(d_n)}(M_n\circ Q_n^{\otimes n})(A)+D_n(d_n),
\]
and the reverse ordered inequality also holds.
Moreover,
\[
  \alpha_n(d_n)\longrightarrow\kappa d,
  \qquad
  D_n(d_n)\longrightarrow\Delta_\kappa(d).
\]
\end{lemma}

\begin{proof}
Write \(a_n=e^{\varepsilon_n}-1=\kappa_n\gamma_n\).
Since \(\tau_n=n\gamma_n\),
\[
  a_n d_{\TV}(P_n,Q_n)=\frac{\kappa_n d_n}{n}.
\]
Thus \Cref{lem:record-tv-contraction} gives the finite profile inequality.
Its additive term is \(D_n(d_n)\): for \(\kappa_n>0\), this follows from
\[
  \frac{\delta_n}{a_n}
  \left[
    \left(1+\frac{\kappa_n d_n}{n}\right)^n-1
  \right]
  =D_n(d_n),
\]
whereas for \(\kappa_n=0\), the convention in \Cref{lem:record-tv-contraction} gives
\[
  n\delta_n d_{\TV}(P_n,Q_n)=d_n=D_n(d_n).
\]

The sequence \(d_n\) is bounded.
Uniformly for \(u\) in a bounded interval,
\[
  n\log\left(1+\frac{\kappa_n u}{n}\right)
  =\kappa_nu+O(n^{-1}),
\]
which proves \(\alpha_n(d_n)\to\kappa d\).
For the additive allowance, the identity
\[
  D_n(u)
  =(1-\kappa_n)
  \int_0^u\left(1+\frac{\kappa_n s}{n}\right)^{n-1}\,ds
\]
holds also at \(\kappa_n=0\).
The integrand converges uniformly on bounded intervals to \(e^{\kappa s}\); hence \(D_n(d_n)\to(1-\kappa)\phi_\kappa(d)=\Delta_\kappa(d)\).
\end{proof}

The limiting coefficients depend only on input distance. A common subsequence of output laws is needed to obtain a single rule satisfying the resulting comparisons.

\subsection{Limits on the compactified output space}
\label{subsec:compactified-ambient-extension}

Risk bounds on model directions do not ensure tightness elsewhere. Add a point \(\partial\) at infinity to obtain the one-point compactification \(\overline{\R^m}=\R^m\cup\{\partial\}\), where neighborhoods of \(\partial\) contain the complement of a compact subset of \(\R^m\). We first take limits on the countable dense set \(\mathcal D\) and then extend the kernel to \(E_0\).

\begin{lemma}[Profile limits on a dense set]
\label{lem:dense-ambient-profile-limit}
Under \cref{eq:privacy-dominated-regime}, let \(M_n\) be any \((\varepsilon_n,\delta_n)\)-DP kernels with values in \(\R^m\), and use the perturbation laws \(P_{n,f}\) defined above for \(f\in\mathcal D\). Write
\[
  Q_{n,f}=M_n\circ P_{n,f}^{\otimes n},
  \qquad f\in\mathcal D.
\]
There are a subsequence \(n_j\) and probability laws \(\{\overline K_f:f\in\mathcal D\}\) on \(\overline{\R^m}=\R^m\cup\{\partial\}\) such that
\[
  Q_{n_j,f}\Rightarrow\overline K_f,
  \qquad f\in\mathcal D,
\]
and, for every \(f,g\in\mathcal D\) and Borel \(A\subset\overline{\R^m}\),
\[
  \overline K_f(A)
  \le
  e^{\kappa\norm{f-g}_{E_0}}\overline K_g(A)
  +\Delta_\kappa\bigl(\norm{f-g}_{E_0}\bigr).
\]
\end{lemma}

\begin{proof}
For \(f,g\in\mathcal D\), put \(d=\norm{f-g}_{E_0}\).
For all sufficiently large \(n\), the two density perturbations are defined and satisfy
\[
  d_{\TV}(P_{n,f},P_{n,g})=\frac{d}{\tau_n}.
\]
Thus \Cref{lem:finite-local-profile} gives the two ordered finite-sample inequalities with multiplier \(e^{\alpha_n(d)}\) and additive allowance \(D_n(d)\).
View each \(Q_{n,f}\) as a law on the compact metrizable space \(\overline{\R^m}\) by assigning zero mass to \(\partial\).
The same inequalities hold for every Borel subset of the compactification.

Enumerate \(\mathcal D\) and apply a diagonal extraction on \(\overline{\R^m}\).
This yields a subsequence \(n_j\) and the weak convergence simultaneously for all \(f\in\mathcal D\).
Since \(\alpha_n(d)\to\kappa d\) and \(D_n(d)\to\Delta_\kappa(d)\), \Cref{lem:profile-weak-closure} transfers the finite profile inequalities, which hold for all sufficiently large \(n\), to the limits.
This proves the claimed dense family of profile laws.
\end{proof}

\begin{lemma}[Extension to the full tangent space]
\label{lem:compactified-ambient-extension}
In the setting of \cref{lem:dense-ambient-profile-limit}, let \(M_n\) be any \((\varepsilon_n,\delta_n)\)-DP kernels with values in \(\R^m\).
Then there are a subsequence \(n_j\) and a Borel Markov kernel \(\overline K=\{\overline K_f:f\in E_0\}\) from \(E_0\) to \(\overline{\R^m}\) such that
\[
  M_{n_j}\circ P_{n_j,f}^{\otimes n_j}
  \Rightarrow\overline K_f,
  \qquad f\in\mathcal D,
\]
and, for every \(f,g\in E_0\) and Borel \(A\subset\overline{\R^m}\),
\[
  \overline K_f(A)
  \le
  e^{\kappa\norm{f-g}_{E_0}}\overline K_g(A)
  +\Delta_\kappa\bigl(\norm{f-g}_{E_0}\bigr).
\]
\end{lemma}

\begin{proof}
Apply \Cref{lem:dense-ambient-profile-limit} and then \Cref{lem:dense-profile-extension} with \(E=E_0\) and \(\mathcal Z=\overline{\R^m}\).
The latter lemma gives the required total-variation-continuous Borel extension without changing the dense limits and yields
\begin{equation}
\label{eq:ambient-tv-modulus}
  d_{\TV}(\overline K_f,\overline K_g)
  \le
  \omega_\kappa(\norm{f-g}_{E_0}),
  \qquad f,g\in E_0.
\end{equation}
\end{proof}

The auxiliary laws supply a kernel on the full space. Its value at each model input must still be identified with the release limit under the corresponding statistical alternative.

\subsection{Limits on model directions}
\label{subsec:parametric-score-slice}

Extracting the kernel on auxiliary inputs imposes the privacy constraint but does not yet identify its risk. For that we need the limiting release law under the actual alternative \(P_{\theta_0+h/\tau_n}\). The \(L^1\) expansion and the finite-sample comparison identify this limit with the value of the same kernel at \(\mathcal S h\).

\begin{lemma}[Tangent approximation in total variation]
\label{lem:parametric-tangent-approximation}
For every \(h\in\R^p\), \(\mathcal{S} h\) belongs to \(E_0\).
Moreover, for every \(h\in\R^p\) and \(f\in\mathcal D\),
\[
  \tau_n d_{\TV}
  \left(
    P_{\theta_0+h/\tau_n},P_{n,f}
  \right)
  \longrightarrow\norm{\mathcal{S} h-f}_{E_0}.
\]
\end{lemma}

\begin{proof}
Differentiating \(\int p_\theta\,d\mu=1\) at \(\theta_0\) in the \(L^1(\mu)\) sense gives \(\E_{\theta_0}s_0=0\), and hence \(\mathcal{S} h\in E_0\).
The \(L^1\)-Fr\'echet expansion gives
\[
  \tau_n
  \left(
    p_{\theta_0+h/\tau_n}-p_0
  \right)
  \longrightarrow
  \mathcal{S} h\,p_0
  \qquad\text{in }L^1(\mu).
\]
For all sufficiently large \(n\),
\[
  \begin{aligned}
  2\tau_n d_{\TV}
  \left(
    P_{\theta_0+h/\tau_n},P_{n,f}
  \right)
  &=
  \int
  \left|
    \tau_n
    \left(
      p_{\theta_0+h/\tau_n}-p_0
    \right)
    -fp_0
  \right|
  \,d\mu\\
  &\longrightarrow
  \int|\mathcal{S} h-f|\,dP_0
  =2\norm{\mathcal{S} h-f}_{E_0}.
  \end{aligned}.
\]
\end{proof}

\begin{lemma}[Identification of limits on model directions]
\label{lem:parametric-slice-identification}
Let \(M_n\), \(\overline K\), and \(n_j\) be as in \Cref{lem:compactified-ambient-extension}.
For \(h\in\R^p\), define
\[
  \widetilde Q_{n,h}
  =M_n\circ P_{\theta_0+h/\tau_n}^{\otimes n}.
\]
Then
\[
  \widetilde Q_{n_j,h}\Rightarrow\overline K_{\mathcal{S} h}
  \qquad\text{on }\overline{\R^m}.
\]
\end{lemma}

\begin{proof}
Fix \(h\in\R^p\), and let \(n_{j_\ell}\) be a further subsequence along which \(\widetilde Q_{n_{j_\ell},h}\Rightarrow\widetilde K_h\) on \(\overline{\R^m}\).
Such a further subsequence exists by compactness.
For each \(f\in\mathcal D\), the tangent approximation and finite profile in \Cref{lem:parametric-tangent-approximation,lem:finite-local-profile}, followed by \Cref{lem:profile-weak-closure} on the compactified output space, yield the two ordered inequalities
\[
  \widetilde K_h(A)
  \le
  e^{\kappa\norm{\mathcal{S} h-f}_{E_0}}\overline K_f(A)
  +\Delta_\kappa\bigl(\norm{\mathcal{S} h-f}_{E_0}\bigr),
\]
and the reverse inequality, for every Borel \(A\subset\overline{\R^m}\).
Hence
\[
  d_{\TV}(\widetilde K_h,\overline K_f)
  \le
  \omega_\kappa\bigl(\norm{\mathcal{S} h-f}_{E_0}\bigr),
\]
because \(e^{\kappa d}-1+\Delta_\kappa(d)=\phi_\kappa(d)\) for \(d=\norm{\mathcal{S} h-f}_{E_0}\), together with \(d_{\TV}\le1\).

Choose \(f_k\in\mathcal D\) with \(f_k\to \mathcal{S} h\) in \(E_0\).
The total-variation modulus of the ambient extension gives
\[
  \begin{aligned}
  d_{\TV}(\widetilde K_h,\overline K_{\mathcal{S} h})
  &\le
  d_{\TV}(\widetilde K_h,\overline K_{f_k})
  +d_{\TV}(\overline K_{f_k},\overline K_{\mathcal{S} h})\\
  &\le
  \omega_\kappa\bigl(\norm{\mathcal{S} h-f_k}_{E_0}\bigr)
  +\omega_\kappa\bigl(\norm{\mathcal{S} h-f_k}_{E_0}\bigr)
  \longrightarrow0.
  \end{aligned}.
\]
Every weakly convergent further subsequence has limit \(\overline K_{\mathcal{S} h}\). Compactness of \(\overline{\R^m}\) therefore gives the claimed convergence along \((n_j)\).
\end{proof}

Convergence along the score directions suffices to bound model risk. Only on these directions must the limiting law assign zero mass to the point at infinity.

\subsection{Risk bounds and removal of the compactification}
\label{subsec:risk-closure-finite-actions}

The added point \(\partial\) was needed to obtain limits, not to define an estimator. Finite risk excludes mass there on every model direction. Mapping \(\partial\) to zero at all inputs yields an \(\R^m\)-valued rule without changing its model risk.

\begin{lemma}[Risk bounds for limiting output laws]
\label{lem:score-slice-risk-closure}
Suppose that, for every \(h\in\R^p\), probability laws \(\mu_{j,h}\) on \(\R^m\), viewed on \(\overline{\R^m}\), and deterministic vectors \(w_j(h)\in\R^m\) satisfy
\[
  \mu_{j,h}\Rightarrow\overline K_{\mathcal{S} h},
  \qquad
  w_j(h)\longrightarrow Jh,
\]
and
\[
  \limsup_{j\to\infty}
  \int\norm{z-w_j(h)}_W^2\,\mu_{j,h}(dz)
  \le L<\infty.
\]
Then, for every \(h\in\R^p\),
\[
  \overline K_{\mathcal{S} h}\{\partial\}=0,
  \qquad
  \int_{\R^m}\norm{z-Jh}_W^2\,\overline K_{\mathcal{S} h}(dz)\le L.
\]
\end{lemma}

\begin{proof}
Fix \(h\in\R^p\).
Minkowski's inequality gives
\[
  \left(
    \int\norm{z-Jh}_W^2\,\mu_{j,h}(dz)
  \right)^{1/2}
  \le
  \left(
    \int\norm{z-w_j(h)}_W^2\,\mu_{j,h}(dz)
  \right)^{1/2}
  +\norm{w_j(h)-Jh}_W.
\]
Thus the limsup of the squared quantity on the left is at most \(L\).
Define the extended loss on \(\overline{\R^m}\) by
\[
  \overline\ell_h(z)
  =
  \begin{cases}
    \norm{z-Jh}_W^2,&z\in\R^m,\\
    +\infty,&z=\partial.
  \end{cases}.
\]
The positive definiteness of \(W\) makes every finite sublevel set of \(\overline\ell_h\) compact in \(\R^m\), so \(\overline\ell_h\) is lower semicontinuous on the one-point compactification.
Portmanteau therefore gives
\[
  \int\overline\ell_h(z)\,\overline K_{\mathcal{S} h}(dz)
  \le
  \liminf_{j\to\infty}
  \int\norm{z-Jh}_W^2\,\mu_{j,h}(dz)
  \le L.
\]
The finite bound excludes mass at \(\partial\) and yields the asserted risk bound.
\end{proof}

\begin{lemma}[Removal of the point at infinity]
\label{lem:profile-decompactification}
Let \(E\) be a normed space, and let \(\overline K=\{\overline K_f:f\in E\}\) be a \(\overline{\R^m}\)-valued Borel kernel satisfying the profile inequality with \(\norm{f-g}_E\).
Define the Borel map
\[
  T(z)=z\quad(z\in\R^m),
  \qquad
  T(\partial)=0,
\]
and set \(K_f=T_\#\overline K_f\), where \(T_\#\nu\) is the law of \(T(Z)\) for \(Z\sim\nu\).
Then \(K\in\mathcal{K}_\kappa^m(E)\).

Moreover, if \(\mu_j\) are probability laws supported on \(\R^m\) and \(\mu_j\Rightarrow\mu\) on \(\overline{\R^m}\), with \(\mu\{\partial\}=0\), then
\[
  \mu_j\Rightarrow T_\#\mu
  \qquad\text{on }\R^m.
\]
\end{lemma}

\begin{proof}
For every Borel \(A\subset\R^m\),
\[
  K_f(A)
  =\overline K_f(T^{-1}A)
  \le
  e^{\kappa\norm{f-g}_E}\overline K_g(T^{-1}A)
  +\Delta_\kappa\bigl(\norm{f-g}_E\bigr),
\]
which proves the profile assertion.
The map \(T\) is continuous away from \(\partial\).
The final assertion is therefore the extended continuous mapping theorem; since \(\mu_j\) is supported on \(\R^m\), \(T_\#\mu_j=\mu_j\) as laws on \(\R^m\).
\end{proof}

The preceding lemmas give one rule on the full input space whose outputs agree with the limits along every fixed model direction.

\begin{proposition}[Extension of local output limits]
\label{prop:ambient-local-limit-restriction}
Suppose \Cref{ass:l1-regularity,ass:local-identifiability} hold.
Let \(\psi\) be differentiable at \(\theta_0\), fix \(W\succ0\), and let \(\widehat{\psi}_n\) be \((\varepsilon_n,\delta_n)\)-DP estimators.
Assume \Cref{eq:privacy-dominated-regime}. Let \(\Theta_n\) be the local parameter set in \cref{eq:privacy-local-parameter-set}, with \(R_n\to\infty\), \(R_n/\tau_n\to0\), and \(\Theta_n\subset\Theta\).
Suppose that
\[
  L
  =
  \liminf_{n\to\infty}
  \tau_n^2
  \sup_{\theta\in\Theta_n}
  \E_\theta
  \norm{\widehat{\psi}_n-\psi(\theta)}_W^2
  <\infty.
\]
Then there are a subsequence \(n_j\) and a kernel \(K\in\pK\) such that, for every \(h\in\R^p\),
\[
  \tau_{n_j}
  \left\{
    \widehat{\psi}_{n_j}-\psi(\theta_0)
  \right\}
  \Rightarrow K_{\mathcal{S} h}
  \quad\text{under }P_{\theta_0+h/\tau_{n_j}}^{\otimes n_j},
\]
and
\[
  \sup_{h\in\R^p}
  \int
  \norm{z-D\psi(\theta_0)h}_W^2
  \,K_{\mathcal{S} h}(dz)
  \le L.
\]
\end{proposition}

\begin{proof}[Proof of \Cref{prop:ambient-local-limit-restriction}]
Pass to a subsequence realizing its finite lower limit \(L\).
The normalized output \(U_n=\tau_n\{\widehat\psi_n-\psi(\theta_0)\}\) is private by post-processing. Put \(w_n(h)=\tau_n\{\psi(\theta_0+h/\tau_n)-\psi(\theta_0)\}\) for its target on the normalized scale. For every fixed \(h\), differentiability gives \(w_n(h)\to Jh\).
Apply \Cref{lem:compactified-ambient-extension} to this normalized mechanism along the chosen subsequence, and denote the resulting further subsequence by \((n_j)\).
\Cref{lem:parametric-slice-identification} identifies the limit along \((n_j)\) at every fixed \(h\) as \(\overline K_{\mathcal{S} h}\).
Since \(h\in R_{n_j}\mathbb{B}_0\) eventually and the normalized worst-case risks along \((n_j)\) converge to \(L\), we have
\[
  \limsup_{j\to\infty}
  \E_{\theta_0+h/\tau_{n_j}}\norm{U_{n_j}-w_{n_j}(h)}_W^2
  \le L.
\]
\Cref{lem:score-slice-risk-closure} consequently excludes mass at infinity for input \(\mathcal{S} h\) and bounds the risk for estimating \(Jh\) by \(L\).
\Cref{lem:profile-decompactification} now gives one \(\R^m\)-valued ambient kernel satisfying the profile and preserving weak convergence and risk on each score direction.
Its risk is at most the same \(L\) for every \(h\), so taking the supremum proves the proposition.
\end{proof}

A sequence of private estimators with finite normalized lower-limit risk therefore yields a feasible kernel along a subsequence. This gives the lower bound without specifying a statistic.

\begin{theorem}[Lower bound when privacy dominates]
\label{thm:privacy-regime-lower-bound}
Suppose \Cref{ass:l1-regularity,ass:local-identifiability} hold.
Let \(\psi\) be differentiable at \(\theta_0\), and fix \(W\succ0\).
Under \Cref{eq:privacy-dominated-regime}, take any \(R_n\to\infty\) with \(R_n/\tau_n\to0\) and \(\Theta_n\subset\Theta\), where \(\Theta_n\) is defined by \cref{eq:privacy-local-parameter-set}. Then
\[
  \liminf_{n\to\infty}
  \tau_n^2
  \inf_{\widehat\psi_n:(\varepsilon_n,\delta_n)\text{-DP}}
  \sup_{\theta\in\Theta_n}
  \E_\theta
  \norm{\widehat\psi_n-\psi(\theta)}_W^2
  \ge
  \pCt(W).
\]
\end{theorem}

\begin{proof}
Let \(L\) be the lower limit on the left side of the asserted inequality.
If \(L=\infty\), the conclusion is immediate.
Otherwise choose a subsequence \(n_j\) realizing this lower limit and, for each \(j\), an estimator whose normalized worst-case risk is within \(1/n_j\) of the infimum.
These risks converge to \(L\). The proposition and its proof apply along this subsequence.
Applying \Cref{prop:ambient-local-limit-restriction} to this sequence gives an admissible ambient kernel \(K\) satisfying
\[
  \mathfrak R_{J,W}(K)\le L.
\]
The definition of \(\pCt(W)\) then gives \(\pCt(W)\le L\).
\end{proof}

The same argument gives the fixed-window characterization stated after \cref{thm:privacy-regime-efficiency}.
If the supremum of the fixed-window lower limits were below \(\pCt(W)\), choose a number strictly between them.
At each integer radius \(j\), choose an increasing sample size \(n_j\) with normalized minimax risk below that number, \(j/\tau_{n_j}\le 1/j\), and \(\theta_0+(j/\tau_{n_j})\mathbb B_0\subset\Theta\).
Choose private estimators with normalized risks also below that number.
Along \((n_j)\), the radii \(j\) diverge and the parameter windows shrink, so the preceding lower-bound argument applies directly to this subsequence and gives a contradiction.
The reverse inequality follows from the estimators in \cref{sec:profile-kernel-attainment}, whose growing neighborhoods eventually contain every fixed window.

\section{Attainment by Calibrated Histograms}
\label{sec:profile-kernel-attainment}

To implement a limiting rule, we use a histogram centered at the reference law \(P_0\) in place of the unobserved density perturbation. Its deterministic change under a replacement determines the privacy calibration. Its statistical error under \(\theta_0+h/\tau_n\) determines how accurately the finite-sample rule reproduces the limiting risk on the local window.

\subsection{Calibration to the privacy parameters}
\label{subsec:ambient-finite-calibration}

The limiting rule is defined for a fixed \(\kappa\), whereas the finite-sample release must satisfy the specified \(\varepsilon_n\) and \(\delta_n\). A rescaling tending to one enforces both terms of the guarantee, including at \(\kappa=0\) and \(\kappa=1\).

\begin{proof}[Proof of \Cref{lem:ambient-finite-calibration}]
Set
\[
  \eta_n
  =
  \begin{cases}
    \delta_n,&\kappa=0,\\[0.8ex]
    \displaystyle
    \min\left\{
      \frac{\varepsilon_n}{\kappa},
      \frac{1}{\kappa}\log\left(1+\frac{\kappa\delta_n}{1-\kappa}\right)
    \right\},&0<\kappa<1,\\[2.2ex]
    \varepsilon_n,&\kappa=1.
  \end{cases}.
\]
Set \(r_n=\eta_n/\gamma_n\) when \(\gamma_n>0\), and set \(r_n=1\) otherwise.
Thus \(\eta_n=r_n\gamma_n\) in either case.
The definition gives both privacy inequalities at every index, including those with zero budget.
Consider first \(0<\kappa<1\).
Since
\[
  \frac{e^{\varepsilon_n}-1}{\gamma_n}\longrightarrow\kappa,
  \qquad
  \frac{\delta_n}{\gamma_n}\longrightarrow1-\kappa,
  \qquad
  \frac{\varepsilon_n}{e^{\varepsilon_n}-1}\longrightarrow1,
\]
both arguments of the minimum defining \(\eta_n\), divided by \(\gamma_n\), converge to one.
Hence \(r_n\to1\).
This choice gives
\[
  \kappa\eta_n \le\varepsilon_n,
  \qquad
  e^{\kappa\eta_n}-1
  \le
  \frac{\kappa\delta_n}{1-\kappa},
\]
which are the remaining two claims.
If \(\kappa=1\), then
\[
  r_n
  =
  \frac{\varepsilon_n}{e^{\varepsilon_n}-1}
  \frac{e^{\varepsilon_n}-1}{\gamma_n}
  \longrightarrow1,
\]
and \(\Delta_1=0\).
If \(\kappa=0\), then \(r_n=\delta_n/\gamma_n \to1\) and \(\Delta_0(\eta_n)=\delta_n\).
\end{proof}

For calibrated releases involving division by \(\eta_n\), use a fixed data-independent output when \(\eta_n=0\) and before the first specified block of sample sizes.
Since \(r_n\to1\) and \(\gamma_n>0\) eventually, this convention affects only finitely many sample sizes. The calibration reduces the privacy check to showing that adjacent samples give inputs no farther apart than \(\eta_n\).

\subsection{Privacy of the histogram release}
\label{subsec:finite-histogram-profile-release}

Privacy of the histogram-based procedure must hold even for samples far from their expected counts. We verify it using only the deterministic change in the calibrated input under one replacement. Sampling accuracy enters the risk bound separately.

\begin{proof}[Proof of \Cref{prop:finite-histogram-profile-release}]
Let \(H\) and \(H'\) be the histograms in \Cref{eq:finite-histogram-input} for neighboring data sets.
The probabilities in the denominators of the histogram cancel upon integration against \(P_0\). Thus the distance is \(\gamma_n/2\) times the sum of the absolute count changes, which is either zero or two. In particular,
\[
  \norm{H-H'}_{E_0}\le\gamma_n.
\]
Thus the kernel inputs \(r_nH\) and \(r_nH'\) are separated by at most \(r_n\gamma_n=\eta_n\).
For every output event \(A\), the ambient profile inequality and \Cref{lem:ambient-finite-calibration} give
\[
  K_{r_nH}(A)
  \le
  e^{\kappa\eta_n}K_{r_nH'}(A)+\Delta_\kappa(\eta_n)
  \le
  e^{\varepsilon_n}K_{r_nH'}(A)+\delta_n.
\]
Exchanging the data sets gives the other ordered inequality.
Post-processing preserves these bounds.
\end{proof}

\subsection{Risk bounds for approximate inputs}
\label{subsec:fixed-kernel-profile-transfer}

The privacy profile controls event probabilities, not expectations of an unbounded loss. We therefore project the output onto a ball containing all linearized targets on the window. Projection does not increase squared error relative to those targets, and, as post-processing, it leaves privacy unchanged. The bounded loss can then be compared at the approximate and ideal inputs.

Let \(\Lambda_J=1+\sup_{h\in \mathbb{B}_0}\norm{Jh}_W\), let \(\mathcal B_R\) be the closed \(W\)-ball of radius \(\Lambda_JR\), and let \(\Pi_R\) be its metric projection.
The ball contains every target \(Jh\) with \(q_0(h)\le R\).
The profile inequality bounds the effect of replacing an ideal input by a random approximation through their distance in \(E_0\).

\begin{proposition}[Risk bound for an approximate input]
\label{prop:fixed-kernel-profile-transfer}
Let \(K\in\pK\) satisfy \(\mathfrak{R}_{J,W}(K)<\infty\), and let \(r>0\).
Fix \(R>0\) and \(h\) with \(q_0(h)\le R\).
Let \(H\) be an \(E_0\)-valued random input and, conditionally on \(H\), draw \(Z\sim K_H\).
With
\[
  D_h=\norm{H-r\mathcal{S} h}_{E_0},
\]
we have
\begin{align}
\label{eq:fixed-kernel-profile-transfer}
  \E\norm{\Pi_R(Z/r)-Jh}_W^2
  &\le
  r^{-2}\mathfrak{R}_{J,W}(K)\E e^{\kappa D_h}
  \\
  &\quad
  +4\Lambda_J^2R^2\E\Delta_\kappa(D_h).
\end{align}
\end{proposition}

\begin{proof}
Since \(Jh\in\mathcal B_R\), metric projection gives
\begin{equation}
\label{eq:fixed-kernel-projection-bound}
  \norm{\Pi_R(z)-Jh}_W
  \le
  \norm{z-Jh}_W,
  \qquad
  \norm{\Pi_R(z)-Jh}_W^2
  \le4\Lambda_J^2R^2.
\end{equation}
By linearity, \(r\mathcal{S} h=\mathcal{S}(rh)\) and \(rJh=J(rh)\). The first bound in \cref{eq:fixed-kernel-projection-bound} and the definition of \(\mathfrak{R}_{J,W}(K)\) therefore give
\[
  \int
  \norm{\Pi_R(z/r)-Jh}_W^2\,K_{r\mathcal{S} h}(dz)
  \le
  r^{-2}\mathfrak{R}_{J,W}(K).
\]
Conditionally on \(H\), apply the profile comparison to the events \(\{z:\|\Pi_R(z/r)-Jh\|_W^2>t\}\) for \(0\le t\le4\Lambda_J^2R^2\). Integrating over \(t\) compares the conditional risks; averaging over \(H\) proves the bound.
\end{proof}

It now suffices to control the histogram discrepancy uniformly on each window, including both its bias and its sampling fluctuations.

\subsection{Implementing a profile kernel}
\label{subsec:profile-kernel-implementation}

The histogram approximates the score by its conditional mean within each cell and estimates the cell probability shifts using counts. Refining the partition reduces the first error; increasing the sample size controls the count fluctuations. Choosing a slowly expanding window also controls the remainders in the linear approximations to the model and target.

\begin{lemma}[Implementation by calibrated histograms]
\label{lem:ambient-kernel-implementation}
Suppose \Cref{ass:l1-regularity,ass:local-identifiability} hold, let \(\psi\) be differentiable at \(\theta_0\), fix \(W\succ0\), and let \(K\in\pK\) satisfy \(\mathfrak{R}_{J,W}(K)<\infty\).
Under \Cref{eq:privacy-dominated-regime}, there are finite-histogram inputs \(H_n\) and radii \(R_n\to\infty\), with \(R_n/\tau_n\to0\) and \(\Theta_n\subset\Theta\), such that the estimator in \Cref{eq:privacy-regime-attaining-estimator}, with \(Z_n\sim K_{r_nH_n}\), is exactly \((\varepsilon_n,\delta_n)\)-DP and
\[
  \limsup_{n\to\infty}
  \tau_n^2
  \sup_{\theta\in\Theta_n}
  \E_\theta
  \norm{\widehat\psi_n-\psi(\theta)}_W^2
  \le
  \mathfrak{R}_{J,W}(K).
\]
The inputs \(H_n\) and radii \(R_n\) may be selected independently of \(K\).
\end{lemma}

\begin{proof}
We bound the score approximation and the count fluctuations separately. We then choose the partition size and window radius jointly so that both errors are negligible in the risk bound.

\textit{Histogram approximation and concentration.}
Take finite sigma-fields \(\mathcal F_\ell\) generated by the first \(\ell\) sets of a countable generator of the sample space. Their conditional scores converge in \(L^1(P_0)\) by martingale convergence. For each \(\ell\), merge the union of atoms of zero \(P_0\)-mass into one positive-mass atom. The resulting partition \(B_{\ell,1},\ldots,B_{\ell,d_\ell}\) covers the whole sample space and has the same conditional score \(P_0\)-almost surely. Only the original sigma-fields need to be nested.
Write
\[
  p_{\ell,j}=P_0(B_{\ell,j}),
  \qquad
  a_\ell
  =
  \E_{\theta_0}
  \norm{
    \E_{\theta_0}(s_0 \mid\mathcal{F}_\ell)-s_0
  }_2,
\]
so \(a_\ell \to0\).
Let \(r_n\) and \(\eta_n=r_n\gamma_n\) be the calibration from \Cref{lem:ambient-finite-calibration}.
For a sample \(X_{1:n}\), let \(C_{n,\ell,j}\) count the records in cell \(B_{\ell,j}\) and define
\begin{equation}
\label{eq:ambient-histogram-input}
  H_{n,\ell}
  =
  \gamma_n
  \sum_{j=1}^{d_\ell}
  \frac{C_{n,\ell,j}-np_{\ell,j}}{p_{\ell,j}}
  \mathbf{1}_{B_{\ell,j}}.
\end{equation}
By \Cref{prop:finite-histogram-profile-release}, sampling \(Z_{n,\ell} \sim K_{r_nH_{n,\ell}}\), followed by arbitrary post-processing, is exactly \((\varepsilon_n,\delta_n)\)-DP.

Let
\[
  C_0=\sup_{q_0(h)\le1} \norm{h}_2<\infty,
\]
and let \(\omega(t)\) be a nondecreasing upper bound on the remainder in \cref{eq:local-l1-frechet-expansion} divided by the Euclidean norm of the increment, for nonzero increments of norm at most \(t\) near zero. Differentiability gives \(\omega(t)\to0\) as \(t\downarrow0\).
For \(\theta=\theta_0+h/\tau_n\), the mean histogram has coefficient
\(\tau_n\{P_\theta(B_{\ell,j})-P_0(B_{\ell,j})\}/p_{\ell,j}\) on cell \(j\).
Subtracting \(\E_{\theta_0}(\mathcal S h\mid\mathcal F_\ell)\) and taking the \(E_0\)-norm gives one half of the sum of the absolute integrals, over the cells, of
\(\tau_n(p_\theta-p_0)-(\mathcal S h)p_0\) against the dominating measure.
This is at most \(\|h\|_2\omega(\|h\|_2/\tau_n)/2\), including when a merged null atom has positive probability under \(P_\theta\).
The conditional-score approximation contributes at most \(\|h\|_2 a_\ell/2\).
Using \(\|h\|_2\le C_0R\), we obtain
\begin{equation}
\label{eq:ambient-histogram-bias}
  \norm{
    \E_{\theta_0+h/\tau_n} H_{n,\ell}-\mathcal{S} h
  }_{E_0}
  \le
  b_{n,\ell,R},
  \qquad
  b_{n,\ell,R}
  =
  \frac{C_0 R}{2}
  \left[
    a_\ell+\omega\left(\frac{C_0 R}{\tau_n}\right)
  \right].
\end{equation}
Moreover, with \(p_{\theta,j}=P_{\theta_0+h/\tau_n}(B_{\ell,j})\),
\[
  F_{n,\ell}
  =
  \norm{
    H_{n,\ell}-\E_{\theta_0+h/\tau_n} H_{n,\ell}
  }_{E_0}
  =
  \frac{\gamma_n}{2}
  \sum_{j=1}^{d_\ell}
  |C_{n,\ell,j}-np_{\theta,j}|
\]
satisfies
\begin{equation}
\label{eq:ambient-histogram-mgf}
  \E F_{n,\ell}
  \le
  \frac{\gamma_n}{2}\sqrt{d_\ell n},
  \qquad
  \log\E e^{t(F_{n,\ell}-\E F_{n,\ell})}
  \le
  \frac{t^2 n \gamma_n^2}{8},
  \quad t\ge0.
\end{equation}

These expectations are under \(P_\theta^{\otimes n}\). By Cauchy--Schwarz, the expected sum of absolute deviations is at most \(\sqrt{d_\ell\sum_j\Var_\theta(C_{n,\ell,j})}\), and the sum of variances is \(n(1-\sum_jp_{\theta,j}^2)\le n\). For the second bound, one replacement changes at most two counts by one, so it changes \(F_{n,\ell}\) by at most \(\gamma_n\). The successive differences of the martingale obtained by revealing the independent records have conditional range width at most \(\gamma_n\): averaging over records not yet revealed preserves the replacement bound. Applying Hoeffding's lemma to each difference conditional on the preceding records and iterating gives the stated exponential-moment bound.

\textit{Risk at the approximate histogram input.}
Define the normalized private action
\[
  \overline{U}_{n,\ell,R}
  =
  \Pi_R \left(\frac{Z_{n,\ell}}{r_n}\right).
\]

For \(q_0(h)\le R\), write
\[
  D_{n,\ell,h}=r_n\norm{H_{n,\ell}-\mathcal{S} h}_{E_0}
  \le r_n\bigl(b_{n,\ell,R}+F_{n,\ell}\bigr).
\]
Applying \Cref{prop:fixed-kernel-profile-transfer} with \(H=r_nH_{n,\ell}\) and \(r=r_n\) gives
\begin{align}
\label{eq:ambient-profile-risk-transfer}
  \E\norm{\overline{U}_{n,\ell,R}-Jh}_W^2
  &\le
  r_n^{-2}\mathfrak{R}_{J,W}(K)
  \E e^{\kappa D_{n,\ell,h}}
  \\
  &\quad
  +4\Lambda_J^2 R^2\E\Delta_\kappa(D_{n,\ell,h}).
\end{align}

\textit{Profile error control.}
Suppose first that \(0<\kappa\le1\), and set
\[
  x_{n,\ell,R}
  =
  \kappa r_n b_{n,\ell,R}
  +\frac{\kappa r_n\gamma_n}{2}\sqrt{d_\ell n}
  +\frac{\kappa^2 n r_n^2\gamma_n^2}{8}.
\]
By \cref{eq:ambient-histogram-mgf},
\[
  \E e^{\kappa D_{n,\ell,h}}
  \le e^{x_{n,\ell,R}}.
\]
For \(0<\kappa<1\),
\[
  \E\Delta_\kappa(D_{n,\ell,h})
  =
  \frac{1-\kappa}{\kappa}
  \left(
    \E e^{\kappa D_{n,\ell,h}}-1
  \right)
  \le
  \frac{1-\kappa}{\kappa}
  \bigl(e^{x_{n,\ell,R}}-1\bigr).
\]
When \(\kappa=1\), this term is zero.
If \(\kappa=0\), then
\begin{equation}
\label{eq:ambient-zero-profile-error}
  \E\Delta_0(D_{n,\ell,h})
  =\E D_{n,\ell,h}
  \le
  r_n b_{n,\ell,R}+\frac{r_n\gamma_n}{2}\sqrt{d_\ell n}.
\end{equation}

\textit{Choosing the partition and neighborhood.}
Choose \(\ell=\ell_n\to\infty\) and \(R=R_n\to\infty\) so that
\begin{align}
\label{eq:ambient-slow-diagonal}
  \frac{R_n}{\tau_n}&\longrightarrow0,
  &R_n^3 a_{\ell_n}&\longrightarrow0,
  &R_n^3 \omega(C_0 R_n/\tau_n)&\longrightarrow0,
  \\
  R_n^2 \sqrt{d_{\ell_n} n\gamma_n^2}&\longrightarrow0,
  &R_n^2 n\gamma_n^2&\longrightarrow0,
\end{align}
and
\begin{equation}
\label{eq:ambient-uniform-target-expansion}
  \sup_{u\in R_n \mathbb{B}_0}
  \norm{
    \tau_n \bigl(\psi(\theta_0+u/\tau_n)-\psi(\theta_0)\bigr)-Ju
  }_W
  \longrightarrow0.
\end{equation}
For each integer \(j\), set \(R=j\) and choose an increasing sequence \(\ell_j\) with \(j^3a_{\ell_j}\le j^{-1}\). With \(j,\ell_j\) fixed, choose increasing thresholds \(N_j\) so that for \(n\ge N_j\) the other terms in \cref{eq:ambient-slow-diagonal} and the target-expansion error are at most \(j^{-1}\), and the window is contained in \(\Theta\). Use \(R_n=j\) and \(\ell_n=\ell_j\) for \(N_j\le n<N_{j+1}\). These choices do not involve \(K\).

Under \cref{eq:ambient-slow-diagonal},
\[
  x_{n,\ell_n,R_n} \to0,
  \qquad
  R_n^2 \bigl(e^{x_{n,\ell_n,R_n}}-1\bigr)\to0,
\]
and the right side of \cref{eq:ambient-zero-profile-error}, multiplied by \(R_n^2\), also converges to zero.
Combining \Cref{eq:ambient-profile-risk-transfer} with these bounds gives
\[
  \limsup_n
  \sup_{u\in R_n \mathbb{B}_0}
  \E_{\theta_0+u/\tau_n}
  \norm{\overline{U}_{n,\ell_n,R_n}-Ju}_W^2
  \le
  \mathfrak{R}_{J,W}(K).
\]

Finally, set
\[
  \widehat{\psi}_n
  =
  \psi(\theta_0)+\frac{\overline{U}_{n,\ell_n,R_n}}{\tau_n}.
\]
This estimator is exactly \((\varepsilon_n,\delta_n)\)-DP.
Minkowski's inequality and \cref{eq:ambient-uniform-target-expansion} replace \(Ju\) by the true normalized target uniformly over the window.
This proves the lemma.
\end{proof}

\begin{proof}[Completion of \Cref{thm:privacy-regime-efficiency}]
The histogram inputs and window in \Cref{lem:ambient-kernel-implementation} do not depend on the choice of \(K\).
For each \(\xi>0\), choose \(K\in\pK\) with \(\mathfrak R_{J,W}(K)\le\pCt(W)+\xi\), which is possible since the constant is finite.
Apply the implementation lemma to this kernel.
The corresponding estimator belongs to the infimum in the local minimax expression, so
\[
  \limsup_{n\to\infty}
  \tau_n^2
  \inf_{\widehat\psi_n:(\varepsilon_n,\delta_n)\text{-DP}}
  \sup_{\theta\in\Theta_n}
  \E_\theta
  \norm{\widehat\psi_n-\psi(\theta)}_W^2
  \le
  \pCt(W)+\xi.
\]
Letting \(\xi\downarrow0\) and combining this with \Cref{thm:privacy-regime-lower-bound} proves \Cref{eq:privacy-regime-efficiency}.
\end{proof}

\section{Local Minimax Efficiency with Sampling Variation}
\label{sec:count-limits-projective-transfer}

Under \cref{eq:all-regime-limits}, we first establish the categorical converse. This step requires two limits: one for the count distribution and another for the private rule conditional on the count. We then use reconstruction from cell labels to transfer the converse to general observations. Calibrated count rules give attainment, and the endpoint calculations identify the privacy and Fisher constants.

\subsection{Finite-alphabet experiments}
\label{subsec:finite-alphabet-experiments}

For independent observations with a common categorical law, record order carries no information about the probabilities. Averaging over all permutations preserves both the output law and privacy. We can therefore work with count rules even in the lower bound and measure distance by the number of records moved between cells.

\begin{lemma}[Permutation symmetrization on a finite alphabet]
\label{lem:categorical-symmetrization}
Let \(\mathcal{X}\) be finite and let \(M_n\) be a randomized mechanism on \(\mathcal{X}^n\).
Define
\[
  \overline{M}_n(\,\cdot\mid x_{1:n})
  =
  \frac{1}{n!}
  \sum_{\varsigma}
  M_n(\,\cdot\mid x_{\varsigma(1)},\ldots,x_{\varsigma(n)}),
\]
where the sum is over permutations \(\varsigma\) of \(\{1,\ldots,n\}\).
If \(M_n\) is \((\varepsilon_n,\delta_n)\)-DP, then so is \(\overline{M}_n\).
Moreover, symmetrization preserves the output law under every product law with identical marginals on \(\mathcal{X}\), and \(\overline{M}_n\) depends on the data only through their category counts.
\end{lemma}

\begin{proof}
Applying a common permutation to a pair of adjacent data sets leaves them adjacent.
Averaging the DP inequalities over the permutations gives the same \((\varepsilon_n,\delta_n)\) inequality for \(\overline{M}_n\).
Each such product law is permutation invariant, so averaging over permutations does not change the output law.
Finally, two finite-alphabet sequences have the same count vector if and only if one is a permutation of the other.
\end{proof}

Let the observations take values in \(\{1,\ldots,k\}\), and let \(\pi_\theta\) be their probability vector. Write \(\bm1\) for the vector of \(k\) ones and \(\mathsf S_{k-1}=\{\pi\in[0,1]^k:\bm1^\top\pi=1\}\) for the probability simplex. Assume that \(\pi_\theta\) and \(\psi\) are Fr\'echet differentiable at \(\theta_0\) and that \(\pi_0=\pi_{\theta_0}\) lies in the relative interior of the simplex. By continuity at \(\theta_0\), all cell probabilities remain positive near the center. Fix \(W\succ0\).
We use the mass space \(E_k\) and multinomial covariance \(\Sigma_\pi\) from \cref{eq:category-mass-geometry}.
The map \(f\mapsto(\pi_{0,j}f(j))_{j=1}^k\) is an isometric isomorphism from \(E_0=L^1_0(P_0)\) onto \(E_k\), expressing the ambient tangent space in category mass coordinates.
Write
\[
  B=D\pi_{\theta_0}:\R^p \to E_k,
  \qquad
  J=D\psi(\theta_0):\R^p \to\R^m.
\]
The identity \(q_0(h)=\norm{Bh}_{E_k}\) holds whether or not \(B\) has full column rank. When it has full column rank, this is a norm with unit ball \(\mathbb{B}_0=\{h:\norm{Bh}_{E_k}\le1\}\). The fixed-window comparison below does not require full rank.
Let \(C_n\) be the vector of category counts and write \(Q_a\) for the output law of the symmetrized rule at count vector \(a\).
Write \(e_i\) for the \(i\)th coordinate vector. Replacing a record in category \(j\) by one in category \(i\) changes the counts by \(e_i-e_j\), whose \(E_k\)-norm is one when \(i\ne j\).

For finite \(\lambda\), set \(T_n=\gamma_n(C_n-n\pi_0)\). Under the local alternative \(\theta=\theta_0+\sigma_n h\) for a fixed \(h\), differentiability of \(\pi_\theta\) determines the local mean, while the multinomial central limit theorem describes the sampling fluctuation:
\begin{equation}
\label{eq:gaussian-count-limit}
  T_n\Rightarrow X_h
  :=\sqrt{1+\lambda}\,Bh+\sqrt{\lambda}G_{\pi_0},
  \qquad G_{\pi_0}\sim N_k(0,\Sigma_{\pi_0}).
\end{equation}
To estimate \(Jh\), a limiting rule draws its output from \(K_{X_h}\).
Risk averages over count inputs generated by the model. The kernel, however, must satisfy the privacy profile on all of \(E_k\), not only for changes in the model's probability directions.
For finite \(\lambda\), the resulting conditional minimax value is
\begin{equation}
\label{eq:conditional-count-risk}
  \upC(\pi_0,B,J;W)
  =
  \inf_{K\in\mathcal{K}_\kappa^m(E_k)}
  \sup_{h\in\R^p}
  \E\int
  \norm{z-Jh}_W^2
  K_{X_h}(dz).
\end{equation}
The expectation averages over the Gaussian count input, and the integral averages over the conditional output.
The optimization therefore accounts jointly for sampling and privacy.

The count limit alone does not control the conditional output laws of a sequence of private rules. The lower bound requires a separate limit for those laws.

\subsection{Lower bounds for finite-alphabet models}
\label{subsec:finite-alphabet-efficiency}

\subsubsection{Fixed local windows}
\label{subsubsec:conditional-count-limits}

On a fixed window, group privacy controls the conditional output laws. We use that control to extract a limiting kernel and pass to the risk under the Gaussian count input.

For a compact set \(H\subset\R^p\) and \(\lambda<\infty\), define
\begin{equation}
\label{eq:finite-window-count-risk}
  \upC(\pi_0,B,J;W;H)
  =
  \inf_{K\in\mathcal{K}_\kappa^m(E_k)}
  \sup_{h\in H}
  \E\int
  \norm{z-Jh}_W^2
  K_{\sqrt{1+\lambda} Bh+\sqrt{\lambda}G_{\pi_0}}(dz).
\end{equation}

\begin{lemma}[Risk lower bound on fixed local windows]
\label{lem:finite-window-count-transfer}
Use the finite-alphabet model, target, and loss of \cref{subsec:finite-alphabet-experiments} and assume \cref{eq:all-regime-limits} with \(\lambda<\infty\). Let \(H\subset\R^p\) be nonempty and compact. No rank assumption on \(B\) is needed.
Then
\begin{align}
\label{eq:finite-window-risk-lower-bound}
  &\liminf_{n\to\infty}
  \sigma_n^{-2}
  \inf_{\widehat{\psi}_n:(\varepsilon_n,\delta_n)\text{-DP}}
  \sup_{h\in H}
  \E_{\theta_0+\sigma_n h}
  \norm{
    \widehat{\psi}_n-\psi(\theta_0+\sigma_n h)
  }_W^2
  \\
  &\hspace{35mm}
  \ge
  \upC(\pi_0,B,J;W;H).
\end{align}
\end{lemma}

\begin{proof}
\smallskip
\noindent\emph{Lower bound: count reduction and lattice privacy.}
If the lower limit on the left of \cref{eq:finite-window-risk-lower-bound} is infinite, the lower bound is immediate.
Pass to a subsequence attaining the lower limit and choose private estimators whose normalized maximal risks converge to that limit.
Regard the estimate as the release and normalize it by setting
\[
  U_n
  =\sigma_n^{-1} \bigl(\widehat{\psi}_n-\psi(\theta_0)\bigr),
  \qquad
  w_n(h)
  =\sigma_n^{-1}
  \bigl(\psi(\theta_0+\sigma_n h)-\psi(\theta_0)\bigr).
\]
Differentiability gives \(w_n(h)\to Jh\), uniformly on \(H\).

By \Cref{lem:categorical-symmetrization}, symmetrization preserves DP and the output law under each categorical product model, and yields a count kernel
\[
  a\longmapsto Q_{n,a},
  \qquad
  a\in\mathcal{A}_n
  =\{a\in\mathbb{Z}_{\ge0}^k:\bm{1}^\top a=n\}.
\]
Set
\[
  x_{n,a}=\gamma_n(a-n\pi_0)\in E_k.
\]
The minimum number of replacements between two count vectors is
\[
  r(a,a')=\frac{1}{2}\norm{a-a'}_1,
\]
and hence
\begin{equation}
\label{eq:count-replacement-distance}
  \norm{x_{n,a}-x_{n,a'}}_{E_k}=r(a,a')\gamma_n.
\end{equation}
Group privacy gives the two ordered inequalities
\begin{equation}
\label{eq:multinomial-group-privacy}
  Q_{n,a}(A)
  \le
  e^{r\varepsilon_n} Q_{n,a'}(A)+D_n^{\mathrm{grp}}(r),
  \qquad
  D_n^{\mathrm{grp}}(r)
  =
  \delta_n \sum_{j=0}^{r-1} e^{j\varepsilon_n},
\end{equation}
with the usual value \(D_n^{\mathrm{grp}}(r)=r\delta_n\) when \(\varepsilon_n=0\).
If the two lattice points converge to \(x,x'\), then \cref{eq:count-replacement-distance} and the privacy coordinates imply
\[
  e^{r\varepsilon_n} \longrightarrow
  e^{\kappa\norm{x-x'}_{E_k}},
  \qquad
  D_n^{\mathrm{grp}}(r)\longrightarrow
  \Delta_\kappa(\norm{x-x'}_{E_k}).
\]
Indeed, \(\varepsilon_n/\gamma_n\to\kappa\) and \(r\gamma_n\to\norm{x-x'}_{E_k}\), so \(r\varepsilon_n\to\kappa\norm{x-x'}_{E_k}\). The additive term is
\[
  (1-\kappa_n)\gamma_n\sum_{j=0}^{r-1}
  \exp\{(j\gamma_n)(\varepsilon_n/\gamma_n)\}.
\]
This Riemann sum converges to \((1-\kappa)\int_0^{\|x-x'\|_{E_k}}e^{\kappa s}\,ds\), including when \(\kappa=0\) or the limiting distance is zero.
For all sufficiently large \(n\), \(\varepsilon_n/\gamma_n \le2\) and \(\delta_n/\gamma_n \le1\).
Writing \(d=r\gamma_n\), we therefore have
\[
  e^{r\varepsilon_n}-1\le e^{2d}-1,
  \qquad
  D_n^{\mathrm{grp}}(r)
  \le
  \delta_n r e^{r\varepsilon_n}
  \le
  d e^{2d}.
\]
The two ordered privacy inequalities consequently imply
\begin{equation}
\label{eq:multinomial-channel-modulus}
  d_{\TV}(Q_{n,a},Q_{n,a'})
  \le
  \Omega(\norm{x_{n,a}-x_{n,a'}}_{E_k}),
  \qquad
  \Omega(d)=1\wedge\bigl(e^{2d}-1+de^{2d} \bigr).
\end{equation}

Because \(\pi_0\) is in the simplex interior, \(\gamma_n \to0\), and \(n\gamma_n \to\infty\), the count lattices are asymptotically dense in \(E_k\), uniformly on compact sets.
Indeed, round the first \(k-1\) coordinates of \(n\pi_0+x/\gamma_n\) and use the last coordinate to restore the total count.
The required perturbation is \(O(1)\), and all counts remain positive on each fixed compact set for large \(n\).

\smallskip
\noindent\emph{Lower bound: profile-kernel compactness.}
Regard the laws \(Q_{n,a}\) as probability measures on the one-point compactification \(\overline{\R^m}\).
A diagonal extraction on a countable dense subset of \(E_k\), followed by \cref{eq:multinomial-group-privacy}, gives a compactified kernel \(K=\{K_x:x\in E_k\}\) satisfying the ambient profile.
Weak closure follows from \Cref{lem:profile-weak-closure} on the compactified action space.
The common modulus in \cref{eq:multinomial-channel-modulus} gives a unique extension to all of \(E_k\) by \Cref{lem:dense-profile-extension}.
For completeness, fix a compact \(\mathcal C\subset E_k\) and a finite \(\eta\)-net for \(\mathcal C\) with centers in the dense set used in the diagonal extraction.
Choose lattice approximations to the finitely many net points.
Convergence holds at those approximations, while \cref{eq:multinomial-channel-modulus} controls the change from an arbitrary lattice point in \(\mathcal{C}\) to its nearest net point, both before and after passage to the limit.
First let \(n\to\infty\) and then \(\eta\downarrow0\).
This proves, for every \(\varphi\in C(\overline{\R^m})\) and compact \(\mathcal{C} \subset E_k\),
\begin{equation}
\label{eq:count-kernel-local-convergence}
  \sup_{x_{n,a} \in \mathcal{C}}
  \left|
    \int\varphi\,dQ_{n,a}
    -\int\varphi\,dK_{x_{n,a}}
  \right|
  \longrightarrow0.
\end{equation}

\smallskip
\noindent\emph{Lower bound: passing the risk bound to the Gaussian limit.}
Let \(C_n\) be the multinomial count vector.
Under \(\theta_0+\sigma_n h\), differentiability of \(\pi_\theta\) and the multinomial triangular-array central limit theorem (CLT) give, uniformly for \(h\in H\),
\begin{equation}
\label{eq:multinomial-state-limit}
  \gamma_n(C_n-n\pi_0)
  \Rightarrow
  \sqrt{1+\lambda} Bh+\sqrt{\lambda}G_{\pi_0}.
\end{equation}
Here the mean is \(\tau_n \bigl(\pi_{\theta_0+\sigma_n h}-\pi_0 \bigr)\to\sqrt{1+\lambda} Bh\), the covariance is \(\lambda_n \Sigma_{\pi_{\theta_0+\sigma_n h}}\to \lambda \Sigma_{\pi_0}\), and the largest summand is \(O(\gamma_n)\to0\).
More explicitly,
\[
  \sup_{h\in H}
  \norm{
    \tau_n \bigl(\pi_{\theta_0+\sigma_n h}-\pi_0 \bigr)-\sqrt{1+\lambda} Bh
  }_2
  \longrightarrow0,
  \qquad
  n\gamma_n^3=\lambda_n \gamma_n \longrightarrow0,
\]
so the fixed-dimensional characteristic-function proof of the multinomial CLT is uniform on \(H\).
Tightness of the states, local convergence of the kernels in \cref{eq:count-kernel-local-convergence}, and the state limit in \cref{eq:multinomial-state-limit} give the following output law along the chosen subsequence. For each bounded continuous test function, convergence is uniform over \(h\in H\):
\begin{equation}
\label{eq:gaussian-kernel-output-mixture}
  \int_{E_k} K_x\,
  N_k
  \left(
    \sqrt{1+\lambda} Bh,
    \lambda \Sigma_{\pi_0}
  \right)(dx).
\end{equation}

On \(\overline{\R^m}\), extend the squared loss \(\norm{z-Jh}_W^2\) by assigning loss \(+\infty\) at the added point \(\partial\). This gives a lower semicontinuous loss.
For each fixed \(h\in H\), Minkowski's inequality and the convergence of \(w_n(h)\) let us replace the finite-sample normalized target by \(Jh\). The Portmanteau theorem then bounds the risk of the mixture in \cref{eq:gaussian-kernel-output-mixture} by the lower limit of the finite-sample maximal risks. This bound holds for every \(h\in H\).
Apply the same Borel map at every input: leave finite outputs fixed and send \(\partial\) to zero. This preserves the privacy profile. The mixture laws under the model put no mass at \(\partial\), so their risks are unchanged.
The resulting \(\R^m\)-valued kernel therefore proves the lower bound in \cref{eq:finite-window-risk-lower-bound}.

\end{proof}

\subsubsection{Expanding local windows}

The fixed-window lower bound is enough for reconstruction. For the categorical applications, we also need the risk over the whole parameter tangent space. The next lemma justifies this passage without interchanging the window limit with the infimum over private kernels.

\begin{lemma}[Risk as the local window expands]
\label{lem:expanding-window-count-risk}
Use the finite-alphabet model, target, and loss of \cref{subsec:finite-alphabet-experiments}, with \(B\) of full column rank. Then
\begin{equation}
\label{eq:expanding-window-risk-limit}
  \sup_{R<\infty}
  \upC(\pi_0,B,J;W;R \mathbb{B}_0)
  =
  \upC(\pi_0,B,J;W)
\end{equation}
for every \(\lambda<\infty\).
\end{lemma}

\begin{proof}
The left side is at most the right side, so equality follows if the left side is infinite.
Otherwise, denote the left side by \(V\), take \(R_j\uparrow\infty\), and choose a kernel \(K^{(j)}\) whose risk on \(R_j\mathbb{B}_0\) is at most \(V+1/j\).
Compactify the action space.
A diagonal subsequence on a countable dense set of inputs, closure of the profile inequalities, and the common total variation bound yield a limiting kernel \(K\) on the compactified output space. Convergence of the conditional laws is uniform on compact input sets in the weak topology.
For every fixed \(h\), the Gaussian input law is tight and \(h\in R_j \mathbb{B}_0\) eventually.
The locally uniform kernel convergence therefore gives weak convergence of the corresponding output mixtures.
The Portmanteau theorem bounds the limiting mixture risk by \(V\), using quadratic loss extended by \(+\infty\) at \(\partial\). No mixture can therefore put mass at \(\partial\).
Sending \(\partial\) to zero gives an \(\R^m\)-valued kernel with risk at most \(V\) for every \(h\in\R^p\).
Taking the supremum over \(h\) gives the claim.
\end{proof}

\Needspace{8\baselineskip}
\begin{proposition}[Local minimax lower bound for categorical data]
\label{prop:finite-alphabet-lower-bound}
Suppose the finite-alphabet model in \cref{subsec:finite-alphabet-experiments} has full-column-rank derivative \(B\). Under \cref{eq:all-regime-limits} with \(\lambda<\infty\), take any \(R_n\to\infty\) with \(\sigma_nR_n\to0\) and \(\theta_0+\sigma_n R_n\mathbb B_0\subset\Theta\). Then
\[
  \liminf_{n\to\infty}\sigma_n^{-2}
  \inf_{\widehat\psi_n:(\varepsilon_n,\delta_n)\text{-DP}}
  \sup_{h\in R_n\mathbb B_0}
  \E_{\theta_0+\sigma_n h}
    \|\widehat\psi_n-\psi(\theta_0+\sigma_n h)\|_W^2
  \ge \upC(\pi_0,B,J;W).
\]
\end{proposition}

\begin{proof}
For each fixed \(R<\infty\), the window \(R\mathbb B_0\) lies in \(R_n\mathbb B_0\) for all large \(n\). The fixed-window inequality in \cref{lem:finite-window-count-transfer} therefore bounds the lower limit by \(\upC(\pi_0,B,J;W;R\mathbb B_0)\) from below. Taking the supremum over \(R\) and applying \cref{lem:expanding-window-count-risk} gives the claim.
\end{proof}

\subsection{Transfer to general models}
\label{subsec:general-model-transfer}

The categorical lower bound applies to rules that see cell labels. To extend it to arbitrary private estimators, we compare the original experiment with one reconstructed from those labels. Under \cref{ass:dqm-regularity}, the resulting error on a fixed local window is governed by how well the labels approximate the score.

\subsubsection{Approximation by frozen models}
\label{subsubsec:frozen-model-transfer}

To compare the full observations with their labels, we build an experiment that keeps the cell probabilities at the unknown parameter but uses the reference conditional law within each cell. This is the frozen model. It can be simulated from the labels without knowing the parameter. On a fixed local window, its discrepancy from the original experiment is controlled by the part of the score lost when only the labels are observed.

For \(\mathcal P\in\mathfrak P_0\), fix measurable representatives \(B_1,\ldots,B_k\) that partition \(\caX\), with \(P_{\theta_0}(B_j)>0\) for every \(j\). The finite-sample mechanism must assign a cell to every possible record, while the limiting partition risk is unchanged by modifications on \(P_0\)-null sets.
Define the frozen model for this representative by
\begin{equation}
\label{eq:frozen-conditional-model}
  \overline{P}_{\theta,\mathcal{P}}
  =
  \sum_{j=1}^k
  P_\theta(B_j)P_{\theta_0}(\,\cdot\mid B_j),
\end{equation}
and put
\[
  s_{\mathcal{P}}=\E_{\theta_0}(s_0 \mid\mathcal{P}).
\]

\begin{lemma}[Comparison with the frozen model]
\label{lem:frozen-product-transfer}
Suppose \cref{ass:dqm-regularity,eq:all-regime-limits} hold.
For \(0<\lambda<\infty\) and every fixed \(R<\infty\),
\begin{equation}
\label{eq:frozen-product-tv-bound}
  \limsup_{n\to\infty}
  \sup_{h\in R \mathbb{B}_0}
  d_{\TV}
  \left(
    P_{\theta_0+\sigma_n h}^{\otimes n},
    \overline{P}_{\theta_0+\sigma_n h,\mathcal{P}}^{\otimes n}
  \right)
  \le
  C_{\lambda,R}
  \norm{s_0-s_{\mathcal{P}}}_{L^2(P_0)}
\end{equation}
for a finite constant \(C_{\lambda,R}\) independent of \(\mathcal{P}\).
The frozen model is DQM with score \(s_{\mathcal{P}}\), and its categorical probability derivative is \(B_{\mathcal{P}}\) in \cref{eq:partition-score-geometry}.
\end{lemma}

\begin{proof}
\smallskip
\noindent\emph{DQM after freezing.}
Write \(\pi_j=P_{\theta_0}(B_j)>0\) and \(q_j(t)=P_{\theta_0+t}(B_j)\). The \(L^1\) expansion gives \(q_j(t)=\pi_j+\pi_j t^\top s_{\mathcal P,j}+o(\|t\|_2)\), where \(s_{\mathcal P,j}=\E_{\theta_0}(s_0\mid X\in B_j)\). On \(B_j\) the square-root density of the frozen model is \(\sqrt{q_j(t)/\pi_j}\sqrt{p_0}\). Taylor expanding the scalar factor gives \(1+\tfrac12t^\top s_{\mathcal P,j}+o(\|t\|_2)\). Since the partition is finite, the combined remainder is \(o(\|t\|_2)\) in \(L^2(\mu)\). This proves DQM of the frozen model with score \(s_{\mathcal P}=\E_{\theta_0}(s_0\mid\mathcal P)\), as well as its claimed cell-probability derivative.
Write \(p_{\theta_0+t}\) and \(\bar p_{t,\mathcal P}\) for the densities of the original and frozen laws at \(\theta_0+t\), relative to the common dominating measure \(\mu\).
DQM gives
\begin{align*}
  \sqrt{p_{\theta_0+t}}
  &=\sqrt{p_0}
    +\tfrac{1}{2}t^\top s_0 \sqrt{p_0}+r_t,
  &\norm{r_t}_{L^2}&=o(\norm{t}_2),
  \\
  \sqrt{\bar p_{t,\mathcal{P}}}
  &=\sqrt{p_0}
    +\tfrac{1}{2}t^\top s_{\mathcal{P}} \sqrt{p_0}
    +\overline{r}_{t,\mathcal{P}},
  &\norm{\overline{r}_{t,\mathcal{P}}}_{L^2}
  &=o_{\mathcal{P}}(\norm{t}_2).
\end{align*}
For each fixed partition, DQM remainders are uniform when the direction \(h\) ranges over the fixed compact set \(R \mathbb{B}_0\). We use the Hellinger distance \(H(P,Q)=\|\sqrt{dP/d\mu}-\sqrt{dQ/d\mu}\|_{L^2(\mu)}\).
Subtracting the two expansions therefore gives
\[
  H\left(
    P_{\theta_0+t},
    \overline{P}_{\theta_0+t,\mathcal{P}}
  \right)
  \le
  \frac{1}{2}
  \norm{t^\top(s_0-s_{\mathcal{P}})}_{L^2(P_0)}
  +o(\norm{t}_2).
\]
For each fixed partition, take the limit in \(n\) before refining the partition.

\smallskip
\noindent\emph{Product-experiment comparison.}
Since Hellinger affinity is \(1-H(P,Q)^2/2\) and multiplies under products, \(H(P^{\otimes n},Q^{\otimes n})^2\le n H(P,Q)^2\). Factoring the density difference into the difference and the sum of square roots and applying Cauchy--Schwarz gives \(d_{\TV}(P,Q)\le H(P,Q)\). Together with
\[
  \sqrt n\,\sigma_n
  =\sqrt{(1+\lambda_n)/\lambda_n}
  \longrightarrow\sqrt{(1+\lambda)/\lambda},
\]
the bound on \(\|h\|_2\) for \(h\in R\mathbb{B}_0\) gives a constant that depends on \(\lambda\), \(R\), and the model at the reference point, but not on the partition. This proves \cref{eq:frozen-product-tv-bound}.
\end{proof}

\begin{lemma}[Monotonicity under partition refinement]
\label{lem:partition-refinement-monotonicity}
If \(\mathcal{P}'\) refines \(\mathcal{P}\), then
\begin{equation}
\label{eq:partition-risk-monotonicity}
  \mfC_{\mathcal{P}'}^{(\kappa,\lambda)}(J;W;R)
  \le
  \mfC_{\mathcal{P}}^{(\kappa,\lambda)}(J;W;R).
\end{equation}
\end{lemma}

\begin{proof}
The coarsening map \(T:E_{|\mathcal{P}'|} \to E_{|\mathcal{P}|}\) satisfies \(\norm{Tx}_{E_{|\mathcal{P}|}}\le\norm{x}_{E_{|\mathcal{P}'|}}\) and
\[
  TB_{\mathcal{P}'}=B_{\mathcal{P}},
  \qquad
  T\Sigma_{\mathcal{P}'} T^\top=\Sigma_{\mathcal{P}}.
\]
Pulling a coarse profile kernel back by \(T\) gives the same risk in the fine Gaussian state and proves \cref{eq:partition-risk-monotonicity}.
\end{proof}

\begin{lemma}[Private categorical reconstruction]
\label{lem:private-sample-reconstruction}
Let \(M_n\) be an \((\varepsilon_n,\delta_n)\)-DP mechanism.
For a category sequence \(j_{1:n}\), independently draw \(X_i \sim P_{\theta_0}(\,\cdot\mid B_{j_i})\) and apply \(M_n\) to the reconstructed data.
The resulting categorical mechanism is \((\varepsilon_n,\delta_n)\)-DP, and under category probabilities \(P_\theta(B_j)\) its output law equals that of \(M_n\) under \(\overline{P}_{\theta,\mathcal{P}}^{\otimes n}\).
\end{lemma}

\begin{proof}
For a Borel output event \(A\), the reconstructed kernel is
\[
  \overline{M}_n(A\mid j_{1:n})
  =
  \int M_n(A\mid x_{1:n})
  \prod_{i=1}^n
  P_{\theta_0}(dx_i \mid B_{j_i}).
\]
Couple the reconstructions of two category sequences that differ in one coordinate by using the same conditional draw at every unchanged coordinate and separate conditional draws at the changed coordinate.
The two reconstructed data sets are then adjacent almost surely.
Apply the eventwise DP inequality conditionally on this coupling and integrate; the multiplicative and additive constants remain unchanged.
Mixing the categories with probabilities \(P_\theta(B_j)\) gives precisely the frozen product law in \cref{eq:frozen-conditional-model}.
\end{proof}

\begin{lemma}[Finite partitions approximating the score]
\label{lem:score-approximating-partitions}
Under \cref{ass:dqm-regularity}, there is a sequence \((\mathcal{P}_j)_{j\ge1}\subset\mathfrak{P}_0\) in which each partition refines the preceding one up to \(P_0\)-null sets, such that
\[
  s_{\mathcal{P}_j} \longrightarrow s_0
  \quad\text{in }L^2(P_0),
\]
and the information matrices increase to \(\mathcal I_0\) in the positive semidefinite order (each successive difference is positive semidefinite):
\begin{equation}
\label{eq:partition-information-convergence}
  \mathcal{I}_{\mathcal{P}_j}
  :=
  B_{\mathcal{P}_j}^\top
  \operatorname{diag}(\pi_{\mathcal{P}_j})^{-1}
  B_{\mathcal{P}_j}
  =
  \E_{\theta_0}(s_{\mathcal{P}_j} s_{\mathcal{P}_j}^\top)
  \uparrow
  \mathcal{I}_0.
\end{equation}
In particular, \(\mathcal{I}_{\mathcal{P}_j}\) is positive definite for all sufficiently large \(j\).
\end{lemma}

\begin{proof}
A standard Borel sigma-field has a countable generator.
Let \(\mathcal{G}_j\) be the finite sigma-field generated by its first \(j\) sets, discard null atoms, and absorb their null union into one positive-mass atom.
The resulting partitions are refining modulo \(P_0\)-null sets and belong to \(\mathfrak{P}_0\).
Martingale convergence gives \(\E_{\theta_0}(s_0 \mid\mathcal{G}_j)\to s_0\) in \(L^2(P_0)\).

For any \(a\in\R^p\), conditional expectations onto nested sigma-fields are nested orthogonal projections, so
\[
  a^\top \mathcal{I}_{\mathcal{P}_j} a
  =
  \norm{\E_{\theta_0}(a^\top s_0 \mid\mathcal{G}_j)}_{L^2(P_0)}^2
\]
increases to \(\norm{a^\top s_0}_{L^2(P_0)}^2=a^\top \mathcal{I}_0 a\).
The first identity in \cref{eq:partition-information-convergence} follows by summing the cellwise conditional-score second moments.
Finite dimensionality upgrades quadratic-form convergence to matrix convergence, and \(\mathcal{I}_0 \succ0\) gives eventual nonsingularity.
\end{proof}

Refinement makes the score error arbitrarily small on each fixed window. The remaining step is to convert closeness of the experiments into closeness of the risks of private rules.

\subsubsection{Risk transfer on a fixed window}

The comparison between product laws becomes a comparison of risks once the loss is bounded. On a fixed window we can project the output of any private rule without increasing its risk. Applying the projected rule to the reconstructed records gives a private rule based on labels, so the categorical lower bound applies without restricting how the original estimator uses the sample.

\begin{lemma}[Risk comparison for a fixed partition]
\label{lem:fixed-partition-risk-transfer}
Suppose the assumptions of \Cref{thm:all-regime-efficiency} hold and \(0<\lambda<\infty\).
Let \(R_n\to\infty\) with \(\sigma_nR_n\to0\) and \(\widetilde\Theta_n\subset\Theta\), where \(\widetilde\Theta_n\) is defined by \cref{eq:effective-scale-local-window}. Let \(\widehat{\psi}_n\) be \((\varepsilon_n,\delta_n)\)-DP and put
\[
  L
  =
  \liminf_{n\to\infty}
  \sigma_n^{-2}
  \sup_{h\in R_n \mathbb{B}_0}
  \E_{\theta_0+\sigma_n h}
  \norm{
    \widehat{\psi}_n-\psi(\theta_0+\sigma_n h)
  }_W^2.
\]
For every fixed \(R<\infty\) and \(\mathcal{P}\in\mathfrak{P}_0\),
\begin{equation}
\label{eq:fixed-partition-risk-transfer}
  L
  \ge
  \mfC_{\mathcal{P}}^{(\kappa,\lambda)}(J;W;R)
  -A_R
   \norm{s_0-s_{\mathcal{P}}}_{L^2(P_0)},
\end{equation}
where \(A_R<\infty\) may depend on the fixed model, center, and limiting parameters, but not on \(\mathcal P\).
\end{lemma}

\begin{proof}
The claim is immediate if \(L=+\infty\), so pass to a subsequence attaining a finite lower limit.
Write
\[
  U_n=\sigma_n^{-1} \bigl(\widehat{\psi}_n-\psi(\theta_0)\bigr),
  \qquad
  w_n(h)=\sigma_n^{-1}
  \bigl(\psi(\theta_0+\sigma_n h)-\psi(\theta_0)\bigr).
\]
Fix a closed \(W\)-ball whose interior contains \(\{Jh:h\in R \mathbb{B}_0\}\), and project \(U_n\) onto that ball.
Differentiability at \(\theta_0\) gives \(w_n(h)\to Jh\) uniformly over \(R\mathbb{B}_0\), so projection does not increase the loss for all large \(n\). For the fixed model and center, the projected loss is bounded by a constant independent of \(\mathcal P\).

Let \(\mathcal R_n\) and \(\overline{\mathcal R}_n\) be the worst-case risks of the projected action for estimating \(w_n(h)\) over \(h\in R\mathbb B_0\) under the original and frozen product laws, respectively.
By \Cref{lem:private-sample-reconstruction}, the projected action under the frozen law has the same distribution as the output of a private categorical mechanism with probabilities \(P_\theta(B_j)\).
The finite-window lower bound in \Cref{lem:finite-window-count-transfer} therefore applies to \(\overline{\mathcal R}_n\).
Since \(R_n\ge R\) eventually, projection and the comparison of bounded losses using \Cref{lem:frozen-product-transfer} give, along the chosen subsequence,
\[
  \begin{aligned}
  L &\ge \liminf_n\mathcal R_n\\
    &\ge \liminf_n\overline{\mathcal R}_n-A_R\norm{s_0-s_{\mathcal P}}_{L^2(P_0)}\\
    &\ge \mfC_{\mathcal P}^{(\kappa,\lambda)}(J;W;R)-A_R\norm{s_0-s_{\mathcal P}}_{L^2(P_0)}.
  \end{aligned}
\]
This proves \cref{eq:fixed-partition-risk-transfer}.
\end{proof}

Refinement makes the transfer error arbitrarily small on a fixed window. For the matching upper bound, we use the labels directly rather than reconstructing records.

\subsubsection{Attainment for finite positive \texorpdfstring{\(\lambda\)}{lambda}}
\label{subsubsec:projective-attainment}

For each fixed window, choose a partition and a nearly optimal kernel before increasing \(n\). Applying the calibrated kernel to the observed labels respects the order of optimization in the projective constant.

\begin{lemma}[Attainment of the projective risk bound]
\label{lem:projective-risk-attainment}
Suppose the assumptions of \Cref{thm:all-regime-efficiency} hold and \(0<\lambda<\infty\).
There are \((\varepsilon_n,\delta_n)\)-DP estimators and \(R_n \to\infty\) with \(\sigma_n R_n \to0\) and \(\theta_0+\sigma_n R_n \mathbb{B}_0 \subset\Theta\) such that
\begin{equation}
\label{eq:projective-risk-upper-bound}
  \limsup_{n\to\infty}
  \sigma_n^{-2}
  \sup_{h\in R_n \mathbb{B}_0}
  \E_{\theta_0+\sigma_n h}
  \norm{
    \widehat{\psi}_n-\psi(\theta_0+\sigma_n h)
  }_W^2
  \le
  \mfC_{\mathrm{proj},\theta_0}^{(\kappa,\lambda)}(J;W).
\end{equation}
\end{lemma}

\begin{proof}
If the right side is infinite, choose any private constant estimator and any sufficiently slow admissible radius sequence.
Otherwise, take \(R_j \uparrow\infty\).
For each \(j\), choose a partition whose value at radius \(R_j\) is within \(1/(2j)\) of the infimum over partitions.
Replace it by its common refinement with the preceding partitions, merging null cells as needed. This is a refinement modulo \(P_0\)-null sets, which is sufficient for the coarsening identities for the limiting means and covariances.
\Cref{lem:partition-refinement-monotonicity} preserves the bound.
Choose a profile kernel \(K_j\) within another \(1/(2j)\) of that value and project its output onto a ball whose interior contains \(\{Jh:h\in R_j \mathbb{B}_0\}\).

Let \(C_{n,j}\) be the vector of \(\mathcal{P}_j\)-cell counts and put
\[
  H_{n,j}=\eta_n(C_{n,j}-n\pi_{\mathcal{P}_j}).
\]
Conditionally on \(H_{n,j}\), draw \(Z_{n,j} \sim(K_j)_{H_{n,j}}\) and return to the original target scale by \(\widehat{\psi}_n=\psi(\theta_0)+\sigma_n Z_{n,j}\).
One replacement changes \(H_{n,j}\) by \(\eta_n(e_a-e_b)\), whose \(E_{|\mathcal{P}_j|}\)-norm is at most \(\eta_n\), so \Cref{lem:ambient-finite-calibration} gives \((\varepsilon_n,\delta_n)\)-privacy.
For each fixed triple \((R_j,\mathcal{P}_j,K_j)\), the calibrated count state has the same Gaussian limit as in \cref{eq:multinomial-state-limit} since \(\eta_n/\gamma_n\to1\). To see uniformity of the risk bound, take any sequence of directions in \(R_j\mathbb B_0\) and pass to a subsequence converging to some \(h\) in that compact set. The calibrated states converge in law to the input at \(h\). Boundedness of the projected outputs and the total variation modulus in \cref{lem:profile-tv-modulus} make the conditional squared risk for \(Jh\) a bounded continuous function of the state. Differentiability lets us replace the normalized true targets by \(Jh\), with an \(o(1)\) change in loss on the bounded output set. The limiting risk along the subsequence is therefore no greater than the chosen kernel's worst-case risk on the window. This proves the upper bound uniformly.
Choose increasing thresholds \(N_j\) so that this risk error is at most \(1/j\) for \(n\ge N_j\), and also so that
\[
  \sigma_n R_j \le1/j,
  \qquad
  \theta_0+\sigma_n R_j \mathbb{B}_0 \subset\Theta.
\]
On the block \(N_j \le n<N_{j+1}\), use the \(j\)-th construction and put \(R_n=R_j\).
For the finitely many earlier indices, use a constant release and any radius whose window is contained in \(\Theta\).
This proves \cref{eq:projective-risk-upper-bound}.
\end{proof}

This gives attainment in the transition. At the sampling endpoint, approximating the efficient score gives a simpler release and an explicit risk.

\subsubsection{Attainment at the sampling endpoint}
\label{subsubsec:general-sampling-attainment}

At the sampling endpoint the upper bound requires a bounded approximation to the efficient influence function. Conditional expectations of the score on finite partitions are bounded and converge to the score in \(L^2(P_0)\) along a suitable refining sequence. The corresponding information matrices converge to \(\mathcal I_0\). Refining the partition sufficiently slowly retains this convergence while keeping privacy noise of smaller order than the sampling error.

\begin{lemma}[Attainment of the Fisher bound for general observations]
\label{lem:influence-estimator-attainment}
Suppose the assumptions of \Cref{thm:all-regime-efficiency} hold with \(\lambda=\infty\).
There are \((\varepsilon_n,\delta_n)\)-DP estimators and \(R_n \to\infty\) with \(\sigma_n R_n \to0\) and \(\theta_0+\sigma_n R_n \mathbb{B}_0 \subset\Theta\) such that
\begin{equation}
\label{eq:influence-estimator-risk-limit}
  \limsup_{n\to\infty}
  \sigma_n^{-2}
  \sup_{h\in R_n \mathbb{B}_0}
  \E_{\theta_0+\sigma_n h}
  \norm{
    \widehat{\psi}_n-\psi(\theta_0+\sigma_n h)
  }_W^2
  \le
  \operatorname{tr}(WJ\mathcal{I}_0^{-1} J^\top).
\end{equation}
\end{lemma}

\begin{proof}
Take the nested partitions in \Cref{lem:score-approximating-partitions} and omit finitely many until every \(\mathcal{I}_{\mathcal{P}_j}\) is nonsingular.
For a fixed partition define
\[
  T_{\mathcal{P}}
  =J\mathcal{I}_{\mathcal{P}}^{-1}
   B_{\mathcal{P}}^\top
   \operatorname{diag}(\pi_{\mathcal{P}})^{-1}.
\]
Then
\[
  T_{\mathcal{P}} B_{\mathcal{P}}=J,
  \qquad
  T_{\mathcal{P}} \Sigma_{\mathcal{P}} T_{\mathcal{P}}^\top
  =J\mathcal{I}_{\mathcal{P}}^{-1} J^\top.
\]
For a fixed partition, write
\[
  \pi_{\theta,\mathcal{P}}
  =\{P_\theta(B_1),\ldots,P_\theta(B_k)\}^\top,
  \qquad
  \Sigma_{\theta,\mathcal{P}}
  =\operatorname{diag}(\pi_{\theta,\mathcal{P}})
   -\pi_{\theta,\mathcal{P}} \pi_{\theta,\mathcal{P}}^\top,
\]
and let \(C_{n,\mathcal{P}}\) be the cell-count vector.
Take \(\zeta_{\kappa,\mathcal{P}}\) from \Cref{lem:finite-dimensional-profile-noise} for \(T_{\mathcal{P}}\), independently of the data, and define
\[
  Y_{n,\mathcal{P}}
  =
  T_{\mathcal{P}}
  \frac{C_{n,\mathcal{P}}-n\pi_{\mathcal{P}}}{n\sigma_n}
  +
  \frac{\zeta_{\kappa,\mathcal{P}}}{n\eta_n \sigma_n}.
\]
Equivalently, apply the profile kernel to \(\eta_n(C_{n,\mathcal{P}}-n\pi_{\mathcal{P}})\) and divide the output by \(n\eta_n \sigma_n\).
One replacement changes the profile input by at most \(\eta_n\) in the \(E_{|\mathcal{P}|}\)-norm; a replacement within a cell leaves it unchanged. Thus the release is \((\varepsilon_n,\delta_n)\)-DP by \Cref{lem:ambient-finite-calibration}.
Write
\[
  w_n(h)
  =\sigma_n^{-1}
  \bigl(\psi(\theta_0+\sigma_n h)-\psi(\theta_0)\bigr),
\]
where \(w_n(h)\) is the normalized target at \(\theta=\theta_0+\sigma_n h\). The covariance of \(C_{n,\mathcal P}\) is \(n\Sigma_{\theta,\mathcal P}\). Independence and centering separate the sampling variance, privacy variance, and squared bias. Since \(1/(n\sigma_n^2)=\lambda_n/(1+\lambda_n)\), the risk is
\begin{align*}
  \E_\theta
  \norm{Y_{n,\mathcal{P}}-w_n(h)}_W^2
  ={}&
  \frac{\lambda_n}{1+\lambda_n} \operatorname{tr}
  (WT_{\mathcal{P}} \Sigma_{\theta,\mathcal{P}} T_{\mathcal{P}}^\top)
  \\
  &+
  \frac{
    \operatorname{tr}
    (W\operatorname{Cov}(\zeta_{\kappa,\mathcal{P}}))
  }{
    (n\eta_n \sigma_n)^2
  }
  \\
  &+
  \norm{
    T_{\mathcal{P}}
    \bigl(\pi_{\theta,\mathcal{P}}-\pi_{\mathcal{P}}\bigr)/\sigma_n
    -w_n(h)
  }_W^2.
\end{align*}
For each fixed partition and radius, the last term vanishes uniformly, the privacy-noise term vanishes because \(n\eta_n \sigma_n \to\infty\), and the sampling covariance converges to \(J\mathcal{I}_{\mathcal{P}}^{-1} J^\top\).
Return to the original scale with
\[
  \widehat{\psi}_{n,\mathcal{P}}
  =\psi(\theta_0)+\sigma_n Y_{n,\mathcal{P}}.
\]

Write \(s_j=\E_{\theta_0}[s_0\mid\mathcal P_j]\), \(\mathcal I_j=\mathcal I_{\mathcal P_j}\), and \(\varphi_j=J\mathcal I_j^{-1}s_j\).
The count statistic satisfies \(T_{\mathcal P_j}(C_{n,\mathcal P_j}-n\pi_{\mathcal P_j}) =\sum_{i=1}^n \varphi_j(X_i)\).
Write \(\zeta_{\kappa,j}=\zeta_{\kappa,\mathcal P_j}\).
For a sequence of partitions indexed by \(j_n\), the estimator has the influence function representation
\begin{equation}
\label{eq:sampling-influence-estimator}
  \widehat\psi_n
  =\psi(\theta_0)
   +\frac1n\sum_{i=1}^n\varphi_{j_n}(X_i)
   +\frac{\zeta_{\kappa,j_n}}{n\eta_n}.
\end{equation}

By \cref{eq:partition-information-convergence}, pass to and relabel a subsequence of partitions so that, for every \(j\),
\[
  \operatorname{tr}
  (WJ\mathcal{I}_{\mathcal{P}_j}^{-1} J^\top)
  \le
  \operatorname{tr}
  (WJ\mathcal{I}_0^{-1} J^\top)+1/j.
\]
Choose block thresholds so that, on \(j\mathbb{B}_0\), the target and cell-probability remainders, the sampling covariance error, and the fixed partition's profile noise term are together at most \(1/j\).
Increase the sample-size thresholds so that \(\sigma_n j \le1/j\) and \(\theta_0+\sigma_n j \mathbb{B}_0 \subset\Theta\) on the \(j\)th block, and set \(R_n=j\) there.
This proves \cref{eq:influence-estimator-risk-limit}.
\end{proof}

Bounded score approximations thus attain the Fisher risk while keeping finite replacement sensitivity at every sample size.

\subsection{Endpoint constants}
\label{subsec:profile-endpoints}

The projective benchmark agrees with the privacy extension constant at \(\lambda=0\) and approaches the Fisher risk as \(\lambda\to\infty\).

\begin{lemma}[Endpoint values of the projective constant]
\label{lem:projective-risk-endpoints}
Suppose the model and loss assumptions of \Cref{thm:all-regime-efficiency} hold.
At \(\lambda=0\), the Gaussian term in \cref{eq:partition-risk-constant} vanishes, and
\begin{equation}
\label{eq:projective-privacy-endpoint}
  \mfC_{\mathrm{proj},\theta_0}^{(\kappa,0)}(J;W)
  =\pCt(W).
\end{equation}
Moreover,
\begin{equation}
\label{eq:projective-sampling-endpoint}
  \lim_{\lambda\to\infty}
  \mfC_{\mathrm{proj},\theta_0}^{(\kappa,\lambda)}(J;W)
  =\operatorname{tr}(WJ\mathcal{I}_0^{-1}J^\top).
\end{equation}
\end{lemma}

\begin{proof}
Write
\[
  V_0
  =\mfC_{\mathrm{proj},\theta_0}^{(\kappa,0)}(J;W).
\]
We first prove \(\pCt(W)\le V_0\).
If \(V_0=+\infty\), there is nothing to show.
Otherwise, take \(R_j\uparrow\infty\).
For every \(j\), choose a partition \(\mathcal{P}_j\) and a kernel \(K^{(j)}\in\mathcal{K}_\kappa^m(E_{|\mathcal{P}_j|})\) such that
\begin{equation}
\label{eq:near-optimal-partition-kernels}
  \sup_{h\in R_j\mathbb{B}_0}
  \int\norm{z-Jh}_W^2\,
  K^{(j)}_{B_{\mathcal{P}_j}h}(dz)
  \le V_0+\frac{1}{j}.
\end{equation}
For \(f\in E_0\), define the mass map
\[
  (T_{\mathcal{P}_j}f)_a
  =\int_{B_{j,a}} f\,dP_0,
\]
where \(\mathcal{P}_j=\{B_{j,1},\ldots,B_{j,k_j}\}\), and put
\[
  \widetilde K^{(j)}_f
  =K^{(j)}_{T_{\mathcal{P}_j}f}.
\]
The map \(T_{\mathcal{P}_j}:E_0\to E_{k_j}\) is a contraction because
\[
  \norm{T_{\mathcal{P}_j}f}_{E_{k_j}}
  =\frac12\sum_{a=1}^{k_j}
    \left|\int_{B_{j,a}}f\,dP_0\right|
  \le\norm{f}_{E_0},
\]
and it satisfies \(T_{\mathcal{P}_j}\mathcal{S} h=B_{\mathcal{P}_j}h\).
Hence every \(\widetilde K^{(j)}\) is an ambient profile kernel on \(E_0\).

View these kernels on the one-point compactification of \(\R^m\).
Diagonal weak compactness on a countable dense subset of the separable space \(E_0\), weak closure of the profile inequalities, and \Cref{lem:dense-profile-extension} give, after passing to a subsequence, a compactified ambient profile kernel \(\overline K\).
The common profile-TV modulus implies
\[
  \widetilde K^{(j)}_{\mathcal{S} h}
  \Rightarrow\overline K_{\mathcal{S} h}
  \qquad\text{for every }h\in\R^p.
\]
Indeed, approximate \(\mathcal{S} h\) by points in the dense set before and after the diagonal limit and use the profile-TV modulus on both terms.
For fixed \(h\), \(h\in R_j\mathbb{B}_0\) eventually.
Thus \cref{eq:near-optimal-partition-kernels} and \Cref{lem:score-slice-risk-closure}, with the deterministic target equal to \(Jh\), show that
\[
  \overline K_{\mathcal{S} h}\{\partial\}=0,
  \qquad
  \int\norm{z-Jh}_W^2\,\overline K_{\mathcal{S} h}(dz)
  \le V_0,
  \qquad h\in\R^p.
\]
Applying \Cref{lem:profile-decompactification} gives an \(\R^m\)-valued kernel in \(\pK\) with the same risks on the model directions.
This proves \(\pCt(W)\le V_0\).

For the reverse inequality, fix \(\xi>0\) and take \(K\in\pK\) with
\[
  \mathfrak{R}_{J,W}(K)\le\pCt(W)+\xi.
\]
Fix \(R<\infty\), choose a closed \(W\)-ball whose interior contains \(\{Jh:h\in R\mathbb{B}_0\}\), and let \(\Pi_R\) be its metric projection.
The post-processed kernel \(\Pi_R\circ K\) remains in \(\pK\), does not increase the loss on this local target set, and has a uniformly bounded loss there.
For a positive partition \(\mathcal{P}=\{B_1,\ldots,B_k\}\), define the isometric embedding
\[
  I_{\mathcal{P}}x
  =\sum_{a=1}^k\frac{x_a}{\pi_{\mathcal{P},a}}\bm{1}_{B_a},
  \qquad x\in E_k.
\]
Then
\[
  \norm{I_{\mathcal{P}}x}_{E_0}=\norm{x}_{E_k},
  \qquad
  I_{\mathcal{P}}B_{\mathcal{P}}h
  =\E_{\theta_0}(h^\top s_0\mid\mathcal{P}).
\]
Consequently,
\[
  L^{\mathcal{P}}_x
  =(\Pi_R\circ K)_{I_{\mathcal{P}}x}
\]
defines a feasible kernel in \(\mathcal{K}_\kappa^m(E_k)\).
The profile-TV modulus, bounded-loss transfer, and compactness of \(\mathbb{B}_0\) give constants \(c_R,C_R<\infty\), independent of \(\mathcal{P}\), such that
\begin{equation}
\label{eq:ambient-partition-risk-bound}
\begin{aligned}
  \mfC_{\mathcal{P}}^{(\kappa,0)}(J;W;R)
  \le{}&
  \pCt(W)+\xi
  \\
  &{}+C_R\omega_\kappa\!\left(
    c_R\norm{s_0-s_{\mathcal{P}}}_{L^2(P_0)}
  \right).
\end{aligned}
\end{equation}
Here the argument of \(\omega_\kappa\) follows from
\[
  \sup_{h\in R\mathbb{B}_0}
  \norm{\mathcal{S} h-I_{\mathcal{P}}B_{\mathcal{P}}h}_{E_0}
  \le
  c_R\norm{s_0-s_{\mathcal{P}}}_{L^2(P_0)}.
\]
Use the score-approximating partitions from \Cref{lem:score-approximating-partitions} in \cref{eq:ambient-partition-risk-bound}.
For every fixed \(R\), the infimum over partitions is at most \(\pCt(W)+\xi\).
Taking the supremum over \(R\), and then letting \(\xi\downarrow0\), gives \(V_0\le\pCt(W)\) and proves \cref{eq:projective-privacy-endpoint}.

It remains to prove \cref{eq:projective-sampling-endpoint}.
Put
\[
  F_0=\operatorname{tr}(WJ\mathcal{I}_0^{-1}J^\top).
\]
For \(0<\lambda<\infty\), divide the Gaussian partition input in \cref{eq:partition-risk-constant} by \(\sqrt{1+\lambda}\) and drop the profile restriction.
This leaves the Gaussian experiment
\[
  B_{\mathcal{P}}h+\sqrt{\frac{\lambda}{1+\lambda}}\,G_{\mathcal{P}}.
\]
It is no more informative than
\[
  Y_\lambda=h+\sqrt{\frac{\lambda}{1+\lambda}}\,\mathcal{I}_0^{-1/2}Z,
  \qquad Z\sim N(0,I_p).
\]
To see this directly, let \(U_{\mathcal{P}}\) be centered Gaussian with covariance
\[
  \Sigma_{\mathcal{P}}
  -B_{\mathcal{P}}\mathcal{I}_0^{-1}B_{\mathcal{P}}^\top
  \succeq0.
\]
Indeed, if \(U\) is the centered vector of partition indicators, then \(\Cov(U)=\Sigma_{\mathcal P}\), \(\E[Us_0^\top]=B_{\mathcal P}\), and the displayed matrix is the covariance of \(U-B_{\mathcal P}\mathcal I_0^{-1}s_0\).
Independently adding \(\sqrt{\frac{\lambda}{1+\lambda}}U_{\mathcal{P}}\) to \(B_{\mathcal{P}}Y_\lambda\) produces the finite Gaussian experiment.
If \(V_{\lambda,R}\) denotes the unrestricted minimax risk in the full Fisher Gaussian experiment over \(R\mathbb{B}_0\), then
\[
  \mfC_{\mathcal{P}}^{(\kappa,\lambda)}(J;W;R)
  \ge V_{\lambda,R}.
\]
Put \(a_\lambda=\lambda/(1+\lambda)\). The rule \(JY_\lambda\) has risk \(a_\lambda F_0\) on every window. For the reverse inequality as the window expands, use the prior \(N(0,s^2\mathcal I_0^{-1})\) on \(h\), with \(s>0\) fixed. Completing the square gives posterior covariance \((a_\lambda^{-1}+s^{-2})^{-1}\mathcal I_0^{-1}\), so the posterior mean of \(Jh\) has Bayes risk \((a_\lambda^{-1}+s^{-2})^{-1}F_0\). Project any rule onto a \(W\)-ball of radius \(R\sup_{q_0(h)\le1}\|Jh\|_W\) without increasing its risk on \(R\mathbb B_0\). Its contribution to the Bayes risk outside the window is bounded by a constant times the prior expectation of \((R^2+\|h\|_2^2)\mathbf1\{q_0(h)>R\}\). This expectation tends to zero, since norm equivalence bounds \(R^2\) by a constant times \(\|h\|_2^2\) on the tail event. Thus \(\liminf_{R\to\infty}V_{\lambda,R}\) is at least the Bayes risk. Letting \(s\to\infty\) proves \(\sup_R V_{\lambda,R}=a_\lambda F_0\), and hence
\begin{equation}
\label{eq:projective-fisher-lower-bound}
  \mfC_{\mathrm{proj},\theta_0}^{(\kappa,\lambda)}(J;W)
  \ge\frac{\lambda}{1+\lambda} F_0.
\end{equation}

For the reverse bound, fix a sufficiently fine partition with \(\mathcal{I}_{\mathcal{P}}\succ0\) and let
\[
  T=J\mathcal I_{\mathcal P}^{-1}B_{\mathcal P}^\top
       \operatorname{diag}(\pi_{\mathcal P})^{-1}.
\]
Then \(TB_{\mathcal P}=J\), and \(T\Sigma_{\mathcal P}T^\top=J\mathcal I_{\mathcal P}^{-1}J^\top\) since \(B_{\mathcal P}^\top\bm 1=0\). The kernel \(x\mapsto \mathcal L((Tx+\zeta_{\kappa,T})/\sqrt{1+\lambda})\), with independent noise from \Cref{lem:finite-dimensional-profile-noise}, is feasible. Its error law is independent of \(h\), so its risk bounds the infimum over partitions and rules on every window. Thus
\[
  \mfC_{\mathrm{proj},\theta_0}^{(\kappa,\lambda)}(J;W)
  \le
  \frac{\lambda}{1+\lambda}\operatorname{tr}
  (WJ\mathcal{I}_{\mathcal{P}}^{-1}J^\top)
  +\frac{1}{1+\lambda}c_{\mathcal{P},\kappa},
\]
where \(c_{\mathcal{P},\kappa}=\E\|\zeta_{\kappa,T}\|_W^2<\infty\).
Let \(\lambda\to\infty\), and then use \(\mathcal{I}_{\mathcal{P}}\uparrow\mathcal{I}_0\) along the partitions from \Cref{lem:score-approximating-partitions}.
Together with \cref{eq:projective-fisher-lower-bound}, this proves \cref{eq:projective-sampling-endpoint}.
\end{proof}

\subsection{Local minimax efficiency}
\label{subsec:projective-efficiency}

The preceding comparisons give the local theorem on expanding windows. For the lower bound, it suffices to apply fixed-window comparisons inside each admissible diverging window. For attainment, we choose radii that grow slowly enough for the finite-sample approximation errors to vanish.

\begin{proof}[Proof of \Cref{thm:all-regime-efficiency}]
\textit{Privacy-dominated regime: \(\lambda=0\).}
DQM implies the \(L^1\)-Fr\'echet expansion in \cref{eq:local-l1-frechet-expansion}.
Indeed, multiply the square-root DQM expansion by the sum of the square-root densities and apply Cauchy--Schwarz; the resulting quadratic remainder is \(o(\norm{t}_2)\) in \(L^1\).
Moreover, \(\mathcal{I}_0 \succ0\) makes \(q_0\) a norm and \(\tau_n \sigma_n \to1\).

Apply \Cref{thm:privacy-regime-efficiency} on its sufficiently slow \(\tau_n^{-1}\)-scale window and write its local coordinate as \(u=(\tau_n \sigma_n)h\).
If \(S_n\) is its radius, put \(R_n=S_n/(\tau_n \sigma_n)\).
Then \(R_n \to\infty\), \(\sigma_n R_n=S_n/\tau_n \to0\), and the parameter inclusion is inherited from the ambient theorem.
The two parameter sets coincide and
\[
  \sigma_n^{-2} \operatorname{risk}
  =(\tau_n \sigma_n)^{-2}\bigl(\tau_n^2 \operatorname{risk}\bigr).
\]
The lower bound in \Cref{thm:privacy-regime-lower-bound} applies to every admissible diverging window after this change of coordinates.
By \Cref{lem:projective-risk-endpoints}, this ambient constant is the \(\lambda=0\) projective value in \cref{eq:projective-risk-constant}.

\textit{Transition regime: \(0<\lambda<\infty\).}
Let \(L\) be the lower limit of the normalized minimax risks for a diverging window sequence, which is arbitrary at this stage.
If \(L<\infty\), pass to a subsequence attaining it and choose private estimators within \(o(1)\) of the corresponding minimax values.
For each fixed \(R<\infty\), apply \Cref{lem:fixed-partition-risk-transfer} to the partitions from \Cref{lem:score-approximating-partitions}.
Each partition value is at least the infimum over partitions, so
\[
  L
  \ge
  \inf_{\mathcal{P}\in\mathfrak{P}_0}
  \mfC_{\mathcal{P}}^{(\kappa,\lambda)}(J;W;R)
  -A_R
   \norm{s_0-s_{\mathcal{P}_j}}_{L^2(P_0)}.
\]
For each fixed \(R\), let \(j\to\infty\) to remove the score approximation error.
Taking the supremum over \(R\) gives the projective lower bound in \cref{eq:projective-risk-constant}.
If \(L=\infty\), the lower bound is immediate.
\Cref{lem:projective-risk-attainment} gives the matching upper bound.
Use the radius sequence from that lemma in \cref{eq:all-regime-minimax-risk}.

\textit{Sampling endpoint: \(\lambda=\infty\).}
The DQM model has Fisher information \(\mathcal I_0\), and \(\sqrt n\,\sigma_n\to1\).
The classical local asymptotic minimax theorem \citep[Theorem~8.11]{vaart1998_AsymptoticStatistics} gives the Gaussian-shift lower bound: apply it to the quadratic loss truncated at a finite level, then let the truncation level and the local radius tend to infinity. Every fixed root-\(n\) window is eventually contained in any admissible diverging \(\sigma_n\)-window, and \(n\sigma_n^2\to1\). The resulting lower bound on the normalized risk is \(\operatorname{tr}(WJ\mathcal I_0^{-1}J^\top)\). It holds for all estimators and hence for the private class.
The reverse inequality and a common admissible radius sequence follow from \Cref{lem:influence-estimator-attainment}.
This completes the proof of \cref{eq:all-regime-minimax-risk} for all \(\lambda\in[0,\infty]\).
\end{proof}

\subsubsection{Fixed-window characterization}
\label{subsubsec:fixed-window-risk}

The growth of an attaining window depends on approximation errors of a particular construction. For lower-bound comparisons it is more convenient to fix the window, take the sample-size limit, and only then let its radius grow. We show that this defines the same benchmark without interchanging an infimum over mechanisms with a limit.

\begin{proposition}[Fixed-window characterization]
\label{prop:fixed-window-minimax-risk}
Under the assumptions of \cref{thm:all-regime-efficiency}, the constant satisfies
\begin{equation}
\label{eq:fixed-window-minimax-characterization}
\begin{aligned}
  &\sup_{R<\infty}\liminf_{n\to\infty}
  \inf_{\widehat\psi_n:(\varepsilon_n,\delta_n)\text{-DP}}
  \sup_{h\in R\mathbb{B}_0}
  \sigma_n^{-2}\E_{\theta_0+\sigma_n h}
  \norm{\widehat\psi_n-\psi(\theta_0+\sigma_n h)}_W^2\\
  &\hspace{25mm}=
  \mfC_{\mathrm{proj},\theta_0}^{(\kappa,\lambda)}(J;W).
\end{aligned}
\end{equation}
\end{proposition}

\begin{proof}
Let \(A_n(R)\) denote the normalized minimax risk on the fixed window \(R\mathbb{B}_0\), as in \cref{eq:fixed-window-minimax-characterization}, and write \(C\) for the asserted constant.
The estimators attaining the bound on a diverging window give \(\sup_R\liminf_n A_n(R)\le C\), by eventual inclusion of every fixed window.
For the reverse inequality, suppose this supremum were less than \(C\), and choose a finite \(b<C\) larger than the supremum.
For each integer \(j\), one can choose an increasing index \(n_j\) with \(A_{n_j}(j)<b\), while also ensuring \(\sigma_{n_j}j\to0\) and parameter inclusion.
Choose private estimators within \(1/j\) of these minimax values.
Set \(R_{n_j}=j\). At the other indices, choose any admissible diverging radius sequence and use a constant release.
The resulting full sequence of radii is admissible, and the risks along \(n_j\) give a lower limit at most \(b\), contradicting the lower bound for every admissible diverging window.
This proves \cref{eq:fixed-window-minimax-characterization} without interchanging the infimum and the limit in sample size.
\end{proof}

\section{Efficiency on Compact Parameter Sets}
\label{sec:compact-parameter-efficiency}

A locally optimal procedure may depend on the reference point. For uniform attainment, we use a private preliminary estimator, called a pilot, to select a local rule without changing the leading risk. The pilot uses a vanishing fraction of the sample, and the selected rule uses the remaining records. The upper bound controls the risk both when the selected window contains the true parameter and when it does not.

Throughout, \(\mathcal{T}\subset\Theta\) is nonempty and compact, and \(\mathcal{T}=\overline{\mathcal{T}^\circ}\), where the interior and closure are in the Euclidean parameter space.
Fix \(W\succ0\).
Assume \cref{eq:all-regime-limits}.
For a reference point \(t\), let \(s_t\) be the score there. Write \(q_t(h)=\E_t|h^\top s_t(X)|/2\) and \(\mathbb{B}_t=\{h:q_t(h)\le1\}\). Write \(\mathcal I_t=\E_t[s_t(X)s_t(X)^\top]\) for the corresponding Fisher information.
Fix \(t_*\in \mathcal{T}\).
Use \(t_*\) for the pilot and \(\psi(t_*)\) for the final estimator at the exceptional indices covered by the constant-output convention in \cref{subsec:ambient-finite-calibration}.
At each \(\theta\in \mathcal{T}\), define the pointwise constant across all regimes by replacing \(\theta_0\) with \(\theta\) in the definitions in the main text:
\begin{equation}
\label{eq:compact-pointwise-constant}
  C_{\kappa,\lambda}(\theta;W)
  =
  \begin{cases}
    \pC_{\theta}(W),&\lambda=0,\\[0.8ex]
    \mfC_{\mathrm{proj},\theta}^{(\kappa,\lambda)}
      (D\psi(\theta);W),&0<\lambda<\infty,\\[0.8ex]
    \operatorname{tr}\!\left\{
      WD\psi(\theta)\mathcal I_{\theta}^{-1}
      D\psi(\theta)^\top
    \right\},&\lambda=\infty.
  \end{cases}.
\end{equation}
The first line uses the ambient space \(L^1_0(P_\theta)\), and the second uses the finite-partition projective problem centered at \(P_\theta\). We assess one release in two ways: relative to the local constant at each parameter and by its largest normalized risk on \(\mathcal T\).

\subsection{Lower bound on compact parameter sets}

Every sufficiently small window about an interior point is contained in the parameter set, so the local minimax theorem gives a lower bound for the compact-set problem. Continuity extends these lower bounds to the boundary.

\begin{lemma}[Lower bound on compact parameter sets]
\label{lem:compact-lower-transfer}
Suppose the local minimax lower bound of \cref{thm:all-regime-efficiency}, with the corresponding pointwise constant, holds at each \(\theta\in\mathcal{T}^\circ\). Assume that \(C_{\kappa,\lambda}(\cdot;W)\) is continuous and strictly positive on \(\mathcal{T}\).
Then
\begin{equation}
\label{eq:compact-relative-lower}
  \liminf_{n\to\infty}
  \inf_{\widehat\psi_n:(\varepsilon_n,\delta_n)\text{-DP}}
  \sup_{\theta\in \mathcal{T}}
  \frac{
    \sigma_n^{-2}
    \E_\theta\norm{\widehat\psi_n-\psi(\theta)}_W^2
  }{C_{\kappa,\lambda}(\theta;W)}
  \ge1,
\end{equation}
and
\begin{equation}
\label{eq:compact-unnormalized-lower}
  \liminf_{n\to\infty}
  \sigma_n^{-2}
  \inf_{\widehat\psi_n:(\varepsilon_n,\delta_n)\text{-DP}}
  \sup_{\theta\in \mathcal{T}}
  \E_\theta\norm{\widehat\psi_n-\psi(\theta)}_W^2
  \ge
  \max_{\theta\in \mathcal{T}}C_{\kappa,\lambda}(\theta;W).
\end{equation}
\end{lemma}

\begin{proof}
Fix \(\theta_0\in \mathcal{T}^\circ\).
Choose a sufficiently slowly expanding local window allowed by the relevant local theorem and slow it further, if necessary, so that
\[
  \mathcal{T}_{n,0}
  =\{\theta_0+\sigma_n h:h\in R_n\mathbb{B}_{\theta_0}\}
  \subset \mathcal{T},
  \qquad
  R_n\to\infty,
  \qquad
  \sigma_nR_n\to0.
\]
Continuity gives
\[
  \sup_{\theta\in \mathcal{T}_{n,0}}
  C_{\kappa,\lambda}(\theta;W)
  =C_{\kappa,\lambda}(\theta_0;W)+o(1).
\]
Restricting the compact supremum to \(\mathcal{T}_{n,0}\) and applying the local lower bound proves \cref{eq:compact-relative-lower}.

For \cref{eq:compact-unnormalized-lower}, let \(\theta_*\in \mathcal{T}\) maximize the continuous local constant.
If \(\theta_*\) is not interior, choose \(\theta_j\in \mathcal{T}^\circ\) with \(\theta_j\to\theta_*\).
The local lower bound at each fixed \(\theta_j\), followed by \(j\to\infty\), gives the claimed maximum.
\end{proof}

\subsection{Uniform count approximation}

The preliminary estimate is random. We therefore need a count approximation uniform over the center and over each fixed local window.
For laws \(Q_1,Q_2\) on \(\R^k\), let \(d_{\mathrm{BL}}(Q_1,Q_2)\) be the bounded-Lipschitz distance: the supremum of \(|\int f\,d(Q_1-Q_2)|\) over functions bounded by one in absolute value with Lipschitz constant at most one in the Euclidean norm. This distance measures weak convergence.
For a block of \(m_n\) records with \(m_n/n\to a\in(0,1]\), define
\[
  \sigma_{m,n}^2
  =\frac1{m_n}+\frac1{m_n^2\gamma_n^2}.
\]

\begin{lemma}[Uniform Gaussian limit for the counts]
\label{lem:compact-uniform-count-state}
Assume \cref{eq:all-regime-limits} with \(\lambda<\infty\). Suppose \(\pi_t\) is a \(C^2\) map from an open neighborhood \(U\) of the compact set of centers into the \(k\)-category simplex, and write \(B_t=D\pi_t\). Let \(H\subset\R^p\) be nonempty and compact. Use the block size and scale specified above and the calibration \(\eta_n\) from \cref{eq:ambient-calibration-properties}.
Let
\[
  C_{m,n}\sim
  \operatorname{Multinomial}\{m_n,\pi_{t+\sigma_{m,n}h}\},
  \qquad
  S_{n,t,h}=\eta_n(C_{m,n}-m_n\pi_t).
\]
Uniformly over \(t\in \mathcal{T}\) and \(h\in H\) for which \(t+\sigma_{m,n}h\in U\),
\begin{equation}
\label{eq:compact-uniform-count-state}
  d_{\mathrm{BL}}\!\left[
    \mathcal L(S_{n,t,h}),
    N_k\left(
      \sqrt{1+a\lambda} B_th,
      a\lambda\Sigma_{\pi_t}
    \right)
  \right]
  \longrightarrow0.
\end{equation}
\end{lemma}

\begin{proof}
Write \(U_i=e_j\) when record \(i\) is in category \(j\). The vector \(U_i\) is the vector of category indicators for that record.
Then
\[
  S_{n,t,h}
  =\eta_n\sum_{i=1}^{m_n}
    \{U_i-\pi_{t+\sigma_{m,n}h}\}
   +m_n\eta_n
    \{\pi_{t+\sigma_{m,n}h}-\pi_t\}.
\]
Uniform \(C^2\) expansion on the compact parameter set and \(m_n\eta_n\sigma_{m,n}\to\sqrt{1+a\lambda}\) make the second term \(\sqrt{1+a\lambda} B_th+o(1)\), uniformly in \((t,h)\).
The covariance of the first term converges uniformly to \(a\lambda\Sigma_{\pi_t}\).
For each fixed \(u\in\R^k\), boundedness of \(U_i\) gives the characteristic-function expansion
\[
  m_n\log\E\exp\left[
    i\eta_nu^\top
    \{U_1-\pi_{t+\sigma_{m,n}h}\}
  \right]
  =-\frac{m_n\eta_n^2}{2}
    u^\top\Sigma_{\pi_{t+\sigma_{m,n}h}}u
   +O(m_n\eta_n^3\norm{u}_2^3),
\]
uniformly on the compact index set.
Here \(m_n\eta_n^3=(m_n\eta_n^2)\eta_n\to0\).
If uniform bounded-Lipschitz convergence failed, compactness would give a subsequence \((t_n,h_n)\to(t,h)\); the characteristic-function expansion and tightness would then contradict L\'evy's continuity theorem.
When \(\lambda=0\), the centered term instead converges uniformly to zero in \(L^2\), giving the same conclusion.
\end{proof}

The conclusion applies to a fixed finite family of partition probability maps, by taking the maximum of the finitely many approximation errors.

Using a fraction \(a\) of the records changes both the mean shift and the Gaussian covariance on the count scale. We match the full-sample limiting experiment by supplementing that covariance and expressing the parameter in new local units. Put \(b_a=\sqrt{(1+\lambda)/(1+a\lambda)}\) and add an independent \(V_t\sim N_k(0,(1-a)\lambda\Sigma_{\pi_t})\) to the count state.
By \Cref{lem:compact-uniform-count-state}, uniformly on the same fixed windows,
\begin{equation}
\label{eq:compact-gaussian-completion}
  S_{n,t,h}+V_t\Rightarrow
  \sqrt{1+a\lambda}\,B_th+\sqrt\lambda G_{\pi_t}
  =\sqrt{1+\lambda}\,B_t(h/b_a)+\sqrt\lambda G_{\pi_t}.
\end{equation}
Adding this covariance gives the limiting input for the local procedure at \(h/b_a\).
Multiplying its output by \(b_a\) restores the target \(D\psi(t)h\) and multiplies the risk by \(b_a^2\), which tends to one as \(a\to1\).
At \(\lambda=0\), no Gaussian addition or rescaling is needed.

\subsection{Private localization and local procedures}

For general observations, a statistic that identifies the parameter need not retain the information needed to estimate the target efficiently. We therefore use the bounded moment only to locate the parameter. The proof then controls the risk of the second release uniformly over the local procedures selected by this pilot.

Throughout this subsection, suppose \cref{ass:compact-regularity} holds on an open neighborhood \(U\supset \mathcal{T}\), and fix \(W\succ0\).
Write \(m_b(\theta)=\E_\theta b(X)\) for the identifying moment.
For this construction, assume that \(C_{\kappa,\lambda}(\cdot;W)\) in \cref{eq:compact-pointwise-constant} is continuous and strictly positive on \(\mathcal{T}\).

Smooth square-root densities give the probability derivatives, and the Lipschitz inverse of the identifying moment bounds the information away from zero.
Write \(r_\theta=\sqrt{p_\theta}\).
Multiplication is a continuous bilinear map from \(L^2(\mu)\times L^2(\mu)\) to \(L^1(\mu)\), so \(p_\theta=r_\theta^2\) is \(C^2\) in \(L^1(\mu)\) on \(U\).
Integration against bounded \(b\) is continuous on \(L^1(\mu)\), so \(m_b\) is \(C^2\) on \(U\) as well.

For each direction \(h\), \(Dr_\theta[h]\) vanishes on \(\{r_\theta=0\}\) \(\mu\)-almost everywhere.
On this set, the difference quotients of the nonnegative \(r_{\theta+th}\) are nonnegative for \(t>0\) and nonpositive for \(t<0\), and both converge to the same derivative in \(L^2(\mu)\).
Consequently the DQM score satisfies \(h^\top s_\theta\,r_\theta=2Dr_\theta[h]\), and the Fisher quadratic form is
\[
  h^\top\mathcal I_\theta h=4\|Dr_\theta[h]\|_{L^2(\mu)}^2.
\]
The continuity of \(Dr_\theta\) gives continuity of \(\mathcal I_\theta\).

Let \(L_b\) be a Lipschitz constant for the inverse of \(m_b\) on \(m_b(\mathcal{T})\).
For \(\theta\in \mathcal{T}^\circ\), applying the inverse bound to \(\theta\) and \(\theta+th\) and taking \(t\to0\) gives \(\|Dm_b(\theta)h\|_2\ge L_b^{-1}\|h\|_2\).
By continuity of \(Dm_b\) and \(\mathcal{T}=\overline{\mathcal{T}^\circ}\), this holds on all of \(\mathcal{T}\).
Differentiating \(m_b\) and applying Cauchy--Schwarz gives
\[
  \|Dm_b(\theta)h\|_2
  =\|\E_\theta[b(X)h^\top s_\theta(X)]\|_2
  \le \sup_{x\in\mathcal X}\|b(x)\|_2\,\sqrt{h^\top\mathcal I_\theta h}.
\]
Combining the bounds gives \(h^\top\mathcal I_\theta h\ge (L_b\sup_x\|b(x)\|_2)^{-2}\|h\|_2^2\) uniformly over \(\theta\in \mathcal{T}\).

The identifying moment supplies the pilot; the main release can use a different partition chosen for its local risk.

\begin{lemma}[Private localization from a bounded moment]
\label{lem:compact-general-pilot}
Under \cref{ass:compact-regularity,eq:all-regime-limits}, let \(n_1\) be an integer with \(1\le n_1\le n\), \(n_1\to\infty\), and \(n_1\gamma_n\to\infty\). There is a \(\mathcal{T}\)-valued \((\varepsilon_n,\delta_n)\)-DP pilot based on the first \(n_1\) records that satisfies
\begin{equation}
\label{eq:compact-general-pilot-moment}
  \sup_{\theta\in \mathcal{T}}
  \E_\theta\norm{\widetilde\theta_n-\theta}_2^4
  \lesssim n_1^{-2}+(n_1\gamma_n)^{-4}.
\end{equation}
\end{lemma}

\begin{proof}
Fix \(b_{\mathrm{ref}}=b(x_{\mathrm{ref}})\) for some \(x_{\mathrm{ref}}\in\mathcal X\), and let \(E_b\) be the span of the differences \(b(x)-b(x')\).
Equip \(E_b\) with a finite-dimensional norm for which these differences have norm at most one.
The coordinatewise Laplace argument used in \Cref{lem:finite-dimensional-profile-noise} gives a centered profile noise on \(E_b\) with finite fourth moment.
Apply the resulting profile channel to
\[
  \eta_n\sum_{i=1}^{n_1}\{b(X_i)-b_{\mathrm{ref}}\}.
\]
Divide its output by \(n_1\eta_n\) and add \(b_{\mathrm{ref}}\).
This releases the empirical moment plus noise and is \((\varepsilon_n,\delta_n)\)-DP by \Cref{lem:ambient-finite-calibration}.
Let \(y\) denote the noisy moment and \(y^\star\) its projection onto \(m_b(\mathcal T)\), using a measurable nearest-point selection. Since \(m_b(\theta)\in m_b(\mathcal T)\),
\[
  \|y^\star-m_b(\theta)\|_2
  \le \|y^\star-y\|_2+\|y-m_b(\theta)\|_2
  \le 2\|y-m_b(\theta)\|_2.
\]
This bound does not require \(m_b(\mathcal T)\) to be convex. Applying the Lipschitz inverse gives \(\|\widetilde\theta_n-\theta\|_2\le 2L_b\|y-m_b(\theta)\|_2\).
The empirical fluctuation of the bounded statistic has fourth moment \(O(n_1^{-2})\) uniformly in \(\theta\), and the scaled profile noise has fourth moment \(O\{(n_1\gamma_n)^{-4}\}\) since \(\eta_n/\gamma_n\to1\). The inequality \((a+b)^4\le8(a^4+b^4)\) for \(a,b\ge0\) gives the asserted bound.
\end{proof}

At each center, a finite partition approximates the pointwise risk on a fixed local window.
Continuity extends the same kernel to a neighborhood of centers, and compactness reduces these neighborhoods to a finite cover.
For a finite partition \(\mathcal P=\{B_1,\ldots,B_k\}\), write
\[
  \pi_{\mathcal P,t}
  =\{P_t(B_1),\ldots,P_t(B_k)\}^\top,
  \qquad
  B_{\mathcal P,t}=D\pi_{\mathcal P,t}.
\]
Also let \(G_{\mathcal P,t}\sim N_k(0,\Sigma_{\pi_{\mathcal P,t}})\).

\begin{lemma}[Local procedures for general observations]
\label{lem:compact-general-charts}
Suppose \cref{ass:compact-regularity,eq:all-regime-limits} hold and \(C_{\kappa,\lambda}(\cdot;W)\) is continuous and strictly positive on \(\mathcal T\). Fix \(W\succ0\), \(0<R<\infty\), and \(\xi>0\).

If \(\lambda<\infty\), there are a finite open cover \(V_1,\ldots,V_{J_{\mathrm{c}}}\) of \(\mathcal{T}\), finite partitions \(\mathcal P_1,\ldots,\mathcal P_{J_{\mathrm{c}}}\), and profile kernels \(L^{j,R}\) on their respective count spaces, each with bounded outputs. The limiting risk for every \(t\in V_j\cap \mathcal{T}\) satisfies
\begin{equation}
\label{eq:compact-general-chart-risk}
  \sup_{h\in R\mathbb{B}_t}
  \E\int
  \norm{z-D\psi(t)h}_W^2
  L^{j,R}_{
    \sqrt{1+\lambda} B_{\mathcal P_j,t}h
    +\sqrt{\lambda}G_{\mathcal P_j,t}
  }(dz)
  \le C_{\kappa,\lambda}(t;W)+\xi.
\end{equation}
The calibrated count releases on the full sample satisfy the same bound up to \(o(1)\), uniformly over each fixed family of local procedures.

If \(\lambda=\infty\), the cover and partitions can instead be chosen so that \(B_{\mathcal P_j,t}\) has full column rank on \(V_j\cap \mathcal{T}\) and
\begin{equation}
\label{eq:compact-general-sampling-chart-risk}
  \operatorname{tr}\!\left(
    WD\psi(t)\mathcal I_{\mathcal P_j,t}^{-1}
    D\psi(t)^\top
  \right)
  \le C_{\kappa,\infty}(t;W)+\xi,
\end{equation}
where
\[
  \mathcal I_{\mathcal P,t}
  =B_{\mathcal P,t}^\top
   \operatorname{diag}(\pi_{\mathcal P,t})^{-1}
   B_{\mathcal P,t}.
\]
\end{lemma}

\begin{proof}
The norms \(q_t\) are uniformly equivalent to the Euclidean norm on \(\mathcal{T}\): the \(L^1\) derivative is continuous, and positive definite Fisher information makes each \(q_t\) a norm.
Compactness then bounds \(q_t(h)\) above and away from zero uniformly for \(t\in \mathcal{T}\) and \(\norm h_2=1\).
Boundedness of \(D\psi\) consequently gives a common projection ball of radius \(c(1+R)\), with \(c\) independent of the anchor, partition, and radius.
Fix an anchor \(t_0\in \mathcal{T}\).
Every fixed cell-probability map is \(C^2\) near \(t_0\) because \(t\mapsto p_t\) is \(C^2\) in \(L^1(\mu)\).
Merge the cells of zero probability at \(t_0\) into one cell of positive probability.
For each selected partition, take the neighborhood small enough that the probabilities of all retained cells are bounded away from zero on its closure intersected with \(\mathcal T\).

Suppose first that \(0<\lambda<\infty\).
Fix \(R\) as in \cref{eq:projective-risk-constant}.
Choose a partition whose value is within \(\xi/4\) of the infimum over partitions for this window.
Then choose a kernel whose worst-case risk is within \(\xi/4\) of the optimal value for that partition.
The infimum over partitions at radius \(R\) is no larger than \(C_{\kappa,\lambda}(t_0;W)\).
Project the output onto a common \(W\)-ball containing the target window.
Continuity of the finite-partition derivatives, covariance matrices, and target derivative, together with the profile total-variation modulus, makes the bounded projected risk continuous on a neighborhood of \(t_0\).
Any sequence \(t_i\to t_0\), \(h_i\in R\mathbb{B}_{t_i}\), has a subsequence with \(h_i\to h_0\in R\mathbb{B}_{t_0}\): the directions lie in a common compact set, and \(q_t(h)=\|Dp_t[h]\|_{L^1(\mu)}/2\) is jointly continuous. Thus the upper limit of the worst-case risks is at most the worst-case risk at \(t_0\). Continuity of the pointwise constant and the margin in the bound at \(t_0\) give \cref{eq:compact-general-chart-risk} in a neighborhood.

At \(\lambda=0\), put \(E_{t_0}=L^1_0(P_{t_0})\).
For a positive partition define the isometry
\begin{equation}
\label{eq:compact-histogram-embedding}
  (S_{\mathcal P,t_0}x)(z)
  =\sum_{j=1}^k
    \frac{x_j}{P_{t_0}(B_j)}\bm 1_{B_j}(z),
  \qquad x\in E_k.
\end{equation}
It satisfies
\[
  \frac12\norm{S_{\mathcal P,t_0}x}_{L^1(P_{t_0})}
  =\frac12\norm{x}_1,
  \qquad
  S_{\mathcal P,t_0}B_{\mathcal P,t_0}h
  =h^\top\E_{t_0}(s_{t_0}\mid\mathcal P).
\]
Take an ambient kernel within \(\xi/4\) of \(C_{\kappa,0}(t_0;W)\) and restrict it by \(L_x=K_{S_{\mathcal P,t_0}x}\).
The isometry preserves the profile. After projecting the outputs onto the common ball, let \(Z_L\) have the projected output law of \(L\) at \(B_{\mathcal P,t_0}h\), and let \(M_R\) bound the loss. Set
\[
  d_{\mathcal P,R}
  =\sup_{h\in R\mathbb{B}_{t_0}}
   \frac12\norm{
     h^\top s_{t_0}
     -h^\top\E_{t_0}(s_{t_0}\mid\mathcal P)
   }_{L^1(P_{t_0})}.
\]
The two ordered profile inequalities imply
\begin{equation}
\label{eq:compact-ambient-partition-bound}
  \sup_{h\in R\mathbb{B}_{t_0}}
  \E\norm{Z_L-D\psi(t_0)h}_W^2
  \le
  e^{\kappa d_{\mathcal P,R}}
  \{C_{\kappa,0}(t_0;W)+\xi/4\}
  +M_R\Delta_\kappa(d_{\mathcal P,R}).
\end{equation}
By \Cref{lem:score-approximating-partitions}, refining partitions can make \(d_{\mathcal P,R}\to0\) for every fixed \(R\).
Thus a finite histogram kernel achieves the desired anchor risk.
The same bounded-risk continuity argument used in the transition regime extends it to a neighborhood of \(t_0\).

At \(\lambda=\infty\), use the score-approximating partitions in \Cref{lem:score-approximating-partitions}.
Their information matrices increase to \(\mathcal I_{t_0}\), so a sufficiently fine partition has full rank and makes the left side of \cref{eq:compact-general-sampling-chart-risk} at most \(C_{\kappa,\infty}(t_0;W)+\xi/2\).
Continuity preserves the inequality on a neighborhood. Shrink it further, if necessary, so that the smallest eigenvalue of \(\mathcal I_{\mathcal P,t}\) is bounded away from zero on its closure intersected with \(\mathcal T\).

Compactness of \(\mathcal{T}\) gives a finite subcover in all three regimes.
For \(\lambda<\infty\), apply \Cref{lem:compact-uniform-count-state} separately to the finitely many partition probability maps. The projected losses are uniformly bounded on the fixed window. Moreover, \(\omega_\kappa(d)\le e d\) for all \(d\ge0\), so the conditional expected losses are uniformly Lipschitz in the input by \Cref{lem:profile-tv-modulus} and integration over loss levels. The count-space norm is equivalent to the Euclidean norm on each of the finitely many spaces. Thus the bounded-Lipschitz comparison controls these expected losses uniformly, and the \(C^2\) target expansion replaces the linearized targets by the normalized true targets with \(o(1)\) error.
\end{proof}

\subsection{Proof of the compact-set theorem}
\label{subsec:compact-main-proof}

\begin{proof}[Proof of \Cref{thm:compact-regular-main} and \cref{eq:compact-minimax-risk}]
The square-root differentiability assumption gives differentiability in quadratic mean at every interior point of \(\mathcal T\). The identifying moment gives positive definite Fisher information there, as shown in the preceding subsection. Thus \Cref{thm:all-regime-efficiency} applies at each such point, and \Cref{lem:compact-lower-transfer} gives both lower bounds. We construct a single sequence attaining the pointwise upper bounds uniformly on \(\mathcal T\).

Split the sample at deterministic sizes \(n_1\) and \(n_2=n-n_1\). Write
\[
  \sigma_{2,n}^2=n_2^{-1}+(n_2\gamma_n)^{-2},
  \qquad \lambda_{2,n}=n_2\gamma_n^2.
\]
Use \Cref{lem:compact-general-pilot} on the first block and write \(t=\widetilde\theta_n\) for its output.
Write \(M_{4,n}=\sup_{\theta\in\mathcal T}\E_\theta\|\widetilde\theta_n-\theta\|_2^4\).
Given \(t\), select the first local procedure in the finite cover from \Cref{lem:compact-general-charts} whose neighborhood contains \(t\).
This selection is Borel because the cover is finite and its neighborhoods are open.
The second-block release will be \((\varepsilon_n,\delta_n)\)-DP for each fixed pilot output.
If the changed record is in the first block, the final release is a post-processing of the private pilot with the second block fixed.
If it is in the second block, the pilot law is unchanged, and integrating the conditional privacy inequalities gives the same guarantee.

\smallskip
\noindent\emph{Privacy and attainment for finite \(\lambda\).}
Choose radii \(R_j\uparrow\infty\), tolerances \(\xi_j\downarrow0\), and integers \(\ell_j\ge2\) with \(\ell_j\uparrow\infty\) and \(\ell_j^2/R_j\to0\). Choose the covers for \(R_j,\xi_j\) using \Cref{lem:compact-general-charts}. On the \(j\)th block of sample sizes set
\[
  n_1=\lfloor n/\ell_j\rfloor,\qquad
  a_j=1-\ell_j^{-1},\qquad b_j=\sqrt{\frac{1+\lambda}{1+a_j\lambda}}.
\]
Let \(\mathcal P\) be the partition selected at \(t\), and let \(C_{2,n}\) be its count vector on the second data block. Draw \(Z_{n,t}\) from the selected kernel at input
\[
  \eta_n(C_{2,n}-n_2\pi_{\mathcal P,t})+V_t,
  \qquad V_t\sim N_{|\mathcal P|}(0,(1-a_j)\lambda\Sigma_{\pi_{\mathcal P,t}}),
\]
where \(V_t\) is generated independently of the second block given \(t\). Within each selected neighborhood, the covariance is continuous in \(t\), so its positive semidefinite square root gives a Borel construction of \(V_t\).
Release \(\widehat\psi_n=\psi(t)+\sigma_{2,n}b_jZ_{n,t}\).
For fixed \(t,V_t\), a replacement changes the input by at most \(\eta_n\) in the count-space norm.
Calibration and averaging over \(V_t\) give the conditional privacy guarantee.
At \(\lambda=0\) there is no Gaussian addition and \(b_j=1\).

Conditional on \(t\), the second block still consists of independent observations from \(P_\theta\).
For fixed \(j\), write \(h=(\theta-t)/\sigma_{2,n}\) and suppose \(q_t(h)\le R_j\).
By \cref{eq:compact-gaussian-completion}, the augmented input has the uniform Gaussian approximation for the direction \(h/b_j\), which also belongs to \(R_j\mathbb B_t\).
The profile modulus and bounded output transfer the local risk bound in \cref{eq:compact-general-chart-risk} to these inputs for the linearized target \(D\psi(t)(h/b_j)\).
Multiplying the output by \(b_j\) restores the target \(D\psi(t)h\) and multiplies the squared risk by \(b_j^2\).
Thus the conditional risk, normalized by \(\sigma_{2,n}^2\), is at most \(b_j^2\{C_{\kappa,\lambda}(t;W)+\xi_j\}+o(1)\), uniformly on this event for fixed \(j\).
The \(o(1)\) includes the Taylor remainder from replacing \(D\psi(t)h\) by \(\{\psi(\theta)-\psi(t)\}/\sigma_{2,n}\).

For each fixed \(j\), choose a threshold \(N_j\) so that for all \(n\ge N_j\) the risk approximation error is at most \(1/j\), \(n\ge2\ell_j\), \(n_1\gamma_n\ge j\), and \(\sigma_nR_j^2\le1/j\). Such thresholds exist because \(n\gamma_n\to\infty\) and \(\sigma_n\to0\).
Increase them strictly and use the \(j\)th rule for \(N_j\le n<N_{j+1}\).
This gives \(n_1/n\le1/\ell_j\to0\) and \(n_1\gamma_n\ge j\to\infty\), so the fourth-moment bound gives uniform pilot consistency along the selected blocks.

Let \(F\) be the event that \(q_t(\theta-t)>\sigma_{2,n}R_j\). By uniform norm equivalence, \(F\) implies \(\|\theta-t\|_2>c\sigma_{2,n}R_j\) for some \(c>0\). The projected output is bounded in norm by a constant times \(1+R_j\). The uniform Lipschitz bound for \(\psi\) on \(\mathcal T\), which follows from smoothness on a neighborhood and compactness, then bounds the squared error by a constant times \(\|\theta-t\|_2^2+\sigma_{2,n}^2 R_j^2\) on \(F\), taking \(R_j\ge1\). On \(F\), bounding the squared distance and the indicator by suitable multiples of the fourth power gives
\[
  \E_\theta[\|\theta-t\|_2^2\mathbf1_F]
  \le \frac{M_{4,n}}{c^2\sigma_{2,n}^2 R_j^2},
  \qquad
  \Pr_\theta(F)\le \frac{M_{4,n}}{c^4\sigma_{2,n}^4 R_j^4}.
\]
Since \(\sigma_{2,n}\ge\sigma_n\), the contribution of \(F\) to the risk divided by \(\sigma_n^2\) is \(O(M_{4,n}/(\sigma_n^4R_j^2))\). By \cref{eq:compact-general-pilot-moment}, \(n_1\ge n/(2\ell_j)\), \(n\sigma_n^2\ge1\), and \(n\gamma_n\sigma_n\ge1\), this ratio is bounded by a constant times \(\ell_j^2/R_j^2+\ell_j^4/R_j^2\), which tends to zero.

Finally, consistency of the pilot and uniform continuity replace \(C_{\kappa,\lambda}(t;W)\) in expectation by \(C_{\kappa,\lambda}(\theta;W)+o(1)\), uniformly in \(\theta\). Since \(b_j\to1\) and \(\sigma_{2,n}^2/\sigma_n^2\to1\), the normalized risk is at most \(C_{\kappa,\lambda}(\theta;W)+o(1)\) uniformly.

\smallskip
\noindent\emph{Attainment at the sampling endpoint.}
For \(\lambda=\infty\), take \(n_1=o(n)\) so that \(M_{4,n}=o(\sigma_n^2)\). This is possible by \cref{eq:compact-general-pilot-moment}: it suffices to choose \(n_1\) growing faster than both \(\sigma_n^{-1}\) and \((\gamma_n\sqrt{\sigma_n})^{-1}\), which are \(o(n)\). For fixed tolerance \(\xi>0\), select a partition \(\mathcal P\) from the cover for \cref{eq:compact-general-sampling-chart-risk} and put
\[
  T_t=D\psi(t)\mathcal I_{\mathcal P,t}^{-1}
         B_{\mathcal P,t}^\top\operatorname{diag}(\pi_{\mathcal P,t})^{-1}.
\]
Use the centered noise \(\zeta_{\kappa,T_t}\) from \Cref{lem:finite-dimensional-profile-noise}, independent of the second block given \(t\). Within each selected neighborhood, the noise is generated by rescaling independent unit-scale Laplace variables by multiples of the row norms of \(T_t\). These scales depend continuously on \(T_t\), including when a row vanishes, so this specifies a Borel release as a function of the pilot. Release
\[
  \widehat\psi_n
  =\psi(t)+T_t\bigl(C_{2,n}/n_2-\pi_{\mathcal P,t}\bigr)
       +\zeta_{\kappa,T_t}/(n_2\eta_n).
\]
This is a rescaled profile release from calibrated counts, so the conditional privacy argument applies again.

Given \(t\), the risk divided by \(\sigma_{2,n}^2\) is the sum of three terms:
\[
\begin{aligned}
  &\frac{\lambda_{2,n}}{1+\lambda_{2,n}}
    \operatorname{tr}(WT_t\Sigma_{\pi_{\mathcal P,\theta}}T_t^\top)
  + \frac{\E[\|\zeta_{\kappa,T_t}\|_W^2\mid t]}{(n_2\eta_n\sigma_{2,n})^2}\\
  &\quad+
    \sigma_{2,n}^{-2}
    \bigl\|T_t(\pi_{\mathcal P,\theta}-\pi_{\mathcal P,t})
               -(\psi(\theta)-\psi(t))\bigr\|_W^2 .
\end{aligned}
\]
For the fixed cover, \(T_t\) is uniformly bounded since the cell probabilities and information eigenvalues are bounded away from zero on the selected neighborhoods. The noise term vanishes uniformly because the noise scales are bounded and \(n_2\eta_n\sigma_{2,n}\to\infty\). Since \(T_t B_{\mathcal P,t}=D\psi(t)\), Taylor's formula bounds the norm in the bias term by a constant times \(\|\theta-t\|_2^2\) when the two points are sufficiently close. For points farther apart, compactness bounds that norm uniformly, and increasing the constant gives the same quadratic bound. This argument requires no convexity of \(\mathcal T\). The expected bias term is therefore \(O(M_{4,n}/\sigma_n^2)=o(1)\). For the sampling term, uniform pilot consistency and continuity of the finitely many cell probability maps allow \(\Sigma_{\pi_{\mathcal P,\theta}}\) to be replaced in expectation by \(\Sigma_{\pi_{\mathcal P,t}}\) at cost \(o(1)\). Then
\(\operatorname{tr}(WT_t\Sigma_{\pi_{\mathcal P,t}}T_t^\top)
=\operatorname{tr}\{WD\psi(t)\mathcal I_{\mathcal P,t}^{-1}D\psi(t)^\top\}\).
By \cref{eq:compact-general-sampling-chart-risk} and uniform continuity of the benchmark, its expectation is bounded by \(C_{\kappa,\infty}(\theta;W)+\xi+o(1)\) uniformly. Also \(\sigma_{2,n}^2/\sigma_n^2\to1\). Taking tolerances \(\xi=1/j\) on successive blocks of sample sizes, with thresholds making the uniform remainder at most \(1/j\), gives a single attaining sequence.

For either construction, uniform positivity of the benchmark converts the pointwise upper bound into the upper bound in \cref{eq:compact-regular-relative-main}. Taking the supremum without dividing by the benchmark gives the upper bound in \cref{eq:compact-minimax-risk}.
\end{proof}

\section{Scalar Targets}
\label{sec:scalar-target-proofs}

For scalar targets when privacy dominates, the exact constant is the product of the optimal noise variance at unit sensitivity and the square of the minimum range of a statistic whose mean has the prescribed derivative. We evaluate these factors separately, establish sharpness over all private estimators, and construct an attaining release from the original sample.

\subsection{Optimal noise in the scalar limit}

The scalar benchmark concerns estimating a location parameter under squared error from a release satisfying the real-line profile. We must justify restricting attention to additive noise before optimizing its distribution. Translation and reflection reduce the problem to symmetric additive noise; the profile then bounds its tail from below at each threshold.

\begin{proof}[Proof of \Cref{thm:line-profile-minimax}]
\emph{Reduction to additive noise.}
Apply \Cref{lem:vector-translation-averaging} with \(E=\R\), unit loss, and zero Gaussian noise.
The scalar minimax risk therefore equals the infimum of the second moment over centered additive noise laws satisfying the profile.

\emph{The sharp tail bound.}
Reflecting a feasible additive noise law preserves the two-sided profile, and mixtures preserve it as well.
We may therefore suppose that \(Z\sim\mu\) is centered and symmetric.

The law \(\mu\) has no atoms.
Indeed, if \(\mu\{z\}=b>0\), choose \(h_j \downarrow0\) such that \(z+h_j\) is not an atom.
Apply \cref{eq:privacy-profile-kernel-class} with \(u=0\), \(v=-h_j\), and \(A=\{z\}\) to obtain
\[
  b\le\Delta_\kappa(h_j)\longrightarrow0,
\]
a contradiction.
Thus symmetry gives \(\Pr(Z>0)=1/2\).

For \(x\ge0\), let \(S(x)=\Pr(Z>x)\), and write \(b_+=\max\{b,0\}\) for any \(b\in\R\).
Apply the line profile in \cref{eq:privacy-profile-kernel-class} to inputs \(x\) and \(0\) and the event \((x,\infty)\).
For \(0<\kappa<1\), this yields
\begin{equation}
\label{eq:survival-lower-bound}
  S(x)
  \ge
  \left[
    \left(\frac{1}{2}+\frac{1-\kappa}{\kappa}\right)e^{-\kappa x}
    -\frac{1-\kappa}{\kappa}
  \right]_+.
\end{equation}
The expression in brackets vanishes at \(x=L_\kappa\).
The integrated-tail identity and direct integration give
\begin{equation}
\label{eq:survival-moment-bound}
  \E Z^2
  =4\int_0^\infty xS(x)\,dx
  \ge v_\kappa.
\end{equation}
At the endpoints, the same event gives
\[
  S(x)\ge\frac{1}{2}e^{-x}
  \quad(\kappa=1),
  \qquad
  S(x)\ge\left(\frac{1}{2}-x\right)_+
  \quad(\kappa=0),
\]
whose integrated second moments are \(2\) and \(1/12\).

\emph{A feasible law attaining the bound.}
Consider first \(0<\kappa<1\).
The definition of \(t_\kappa\) gives
\[
  1-\frac{\kappa}{2}
  =\frac{\kappa}{2(1-e^{-t_\kappa})},
\]
so \cref{eq:optimal-limit-density} integrates to one, and
\[
  f_\kappa(L_\kappa)=1-\kappa.
\]
Fix a shift \(h\ge0\).
On the common part of the supports,
\[
  f_\kappa(z)\le e^{\kappa h} f_\kappa(z+h),
\]
so the hockey-stick excess can only come from the right boundary exposed by the shift.
Let \(\mu_\kappa\) be the law with density \(f_\kappa\), and let \(G(h)\) be the mass of this exposed part.
For every Borel set \(A\),
\[
  \mu_\kappa(A)-e^{\kappa h} \mu_\kappa(A+h)
  \le
  \int
  [f_\kappa(z)-e^{\kappa h} f_\kappa(z+h)]_+\,dz
  =G(h).
\]
For \(0\le h\le L_\kappa\),
\begin{equation}
\label{eq:exposed-boundary-mass}
  G(h)
  =\int_{L_\kappa-h}^{L_\kappa} f_\kappa(z)\,dz
  =\frac{1-\kappa}{\kappa}(e^{\kappa h}-1)
  =\Delta_\kappa(h).
\end{equation}
For \(L_\kappa<h\le2L_\kappa\),
\[
  G'(h)=f_\kappa(L_\kappa-h),
  \qquad
  \Delta_\kappa'(h)=(1-\kappa)e^{\kappa h}.
\]
The functions and their derivatives agree at \(h=L_\kappa\); thereafter \(G'\) decreases while \(\Delta_\kappa'\) increases.
Hence \(G(h)\le\Delta_\kappa(h)\).
At \(h=2L_\kappa\), \(G(h)=1\), so the inequality remains automatic for larger shifts.
Reflection symmetry gives the reverse comparison.
Thus the full line profile holds.

The survival function of this law equals the right side of \cref{eq:survival-lower-bound}, so it attains the integrated lower bound. To recover the closed form, integrate \(z^2\) against the symmetric density and substitute \(u=\kappa z\):
\[
  \E Z_\kappa^2
  =\frac{\int_0^{t_\kappa}u^2 e^{-u}\,du}
         {\kappa^2(1-e^{-t_\kappa})}.
\]
Two integrations by parts give the numerator \(2-e^{-t_\kappa}(t_\kappa^2+2t_\kappa+2)\), as in \cref{eq:kappa-risk-constant}.
At \(\kappa=1\), the Laplace density satisfies the pure likelihood-ratio bound.
At \(\kappa=0\), translating a unit-length uniform density by \(h\) exposes mass \(1\wedge h\le h=\Delta_0(h)\).
The endpoint second moments are immediate.
Thus every kernel with finite worst-case risk has risk at least \(v_\kappa\), and the additive kernel attains this value.
\end{proof}

This determines the limiting noise law. To use it on the original data, we calibrate its scale to the two privacy parameters at the given sample size.

\subsubsection{Finite-sample noise calibration}

For a query of unit replacement sensitivity, we choose a rescaling so that the privacy multiplier and additive allowance match \((\varepsilon_n,\delta_n)\). We also check that this exact calibration preserves the limiting second moment.

\begin{lemma}[Calibrated scalar noise for unit sensitivity]
\label{lem:truncated-laplace-query}
Let \(Q_n\) be a real query whose value changes by at most one under any record replacement. When \(\gamma_n>0\), draw \(N_n\) from \cref{eq:finite-budget-scalar-noise}, independently of the data, and release \(Q_n+N_n\).
Use a fixed data-independent output when \(\gamma_n=0\).
The resulting mechanism is \((\varepsilon_n,\delta_n)\)-DP for every \(n\).
If \(\gamma_n>0\) eventually, \(\gamma_n\to0\), and \(\kappa_n\to\kappa\in[0,1]\), then
\[
  \gamma_n^2 \E N_n^2 \longrightarrow v_\kappa.
\]
\end{lemma}

\begin{proof}
For \(\gamma_n>0\), apply the optimal additive kernel from \Cref{thm:line-profile-minimax} at \(\kappa_n\) to the input \(\beta_nQ_n\), then divide the output by \(\beta_n\).
Neighboring inputs differ by at most \(\beta_n\).
When \(\kappa_n>0\), the definition of \(\beta_n\) gives
\[
  \kappa_n\beta_n=\varepsilon_n,
  \qquad
  \Delta_{\kappa_n}(\beta_n)
  =\frac{1-\kappa_n}{\kappa_n}(e^{\varepsilon_n}-1)
  =\delta_n.
\]
When \(\kappa_n=0\), \(\varepsilon_n=0\) and \(\Delta_0(\beta_n)=\beta_n=\delta_n\).
The monotonicity of the profile in the input distance gives both ordered privacy inequalities, and rescaling the output preserves them.
The constant output at zero budget is private as well.

For \(\varepsilon_n>0\), \(\beta_n/\gamma_n=\varepsilon_n/(e^{\varepsilon_n}-1)\), and for \(\varepsilon_n=0\) with \(\gamma_n>0\), the ratio equals one.
Thus \(\beta_n/\gamma_n\to1\) as \(\gamma_n\to0\).
The formula for \(v_\kappa\) in \cref{eq:kappa-risk-constant} is continuous at \(\kappa=1\) since \(t_\kappa\to\infty\).
At \(\kappa=0\), use \(t_\kappa\sim\kappa/2\) and \(2-e^{-t}(t^2+2t+2)=\int_0^t x^2e^{-x}\,dx\sim t^3/3\) to obtain \(v_\kappa\to1/12\).
Consequently, \(\gamma_n^2\E N_n^2=(\gamma_n/\beta_n)^2v_{\kappa_n}\to v_\kappa\).
\end{proof}

The calibrated noise retains the optimal limiting second moment. The remaining contribution to the scalar constant is the sensitivity needed to match the target to first order.

\subsection{Minimum sensitivity}

For a prescribed derivative \(a\), we seek a statistic whose population mean has derivative \(a\) at \(\theta_0\). Its range over the whole sample space controls sensitivity, including at points of zero \(P_0\)-probability. Extending a linear functional determines the statistic up to almost-sure equality. A bounded representative gives the required range on the whole space.

\begin{proof}[Proof of \Cref{prop:linear-functional-sensitivity}]
Write \(d_a=q_0^*(a)\).
Local identifiability and \(a\ne0\) imply \(0<d_a<\infty\).
For any \(\varphi\in\mathcal F_a\), let \(m_\varphi\) be the midpoint of its range on the whole sample space.
Since \(\E_{\theta_0}s_0=0\),
\[
  |a^\top h|
  =|\E_{\theta_0}[(h^\top s_0)(\varphi-m_\varphi)]|
  \le\operatorname{osc}(\varphi)q_0(h).
\]
Taking the supremum over \(q_0(h)\le1\) shows that \(d_a\le\operatorname{osc}(\varphi)\).

For the reverse inequality, define the linear functional \(T(\mathcal{S} h)=a^\top h\) on the model tangent space \(\mathcal{S}\R^p\).
Its operator norm for \(\norm{f}_{E_0}=\E_{\theta_0}|f|/2\) is \(d_a\).
Hahn--Banach first extends \(T\) to \(E_0=L^1_0(P_0)\) with the same norm.
Viewed with the usual \(L^1(P_0)\) norm, this functional has norm \(d_a/2\), so a second Hahn--Banach extension to \(L^1(P_0)\) and its \(L^\infty(P_0)\) representation give a measurable \(b\) such that
\[
  T(f)=\E_{\theta_0}[bf]\quad(f\in E_0),
  \qquad
  \norm{b}_{L^\infty(P_0)}\le d_a/2.
\]
Choose a representative and truncate its values to \([-d_a/2,d_a/2]\) on the entire sample space; this changes it only on a \(P_0\)-null set.
Then \(\varphi_a=b-\E_{\theta_0}b\) is globally bounded, centered, and satisfies \(\E_{\theta_0}[s_0\varphi_a]=a\).
Moreover, \(\operatorname{osc}(\varphi_a)\le d_a\).
The lower inequality already proved forces equality and proves attainment of the minimum.
\end{proof}

The dual norm gives both an unavoidable range width and a statistic attaining it. To rule out gains from other private rules, we use the same norm to evaluate the scalar optimization over kernels.

\subsection{The scalar lower bound}

For a scalar target with nonzero derivative, a single direction suffices for a sharp lower bound. Let \(d_{\psi,0}=q_0^*(\dot\psi_0)>0\) and take \(h_*\) with \(q_0(h_*)=1\) and \(\dot\psi_0^\top h_*=d_{\psi,0}\), as in \cref{eq:scalar-target-sensitivity}. For any ambient kernel \(K\), restrict the input to \(\mathcal S(u h_*)\) and divide the output by \(d_{\psi,0}\). The restricted input distance is \(|u-u'|\), and the target after rescaling is \(u\). The resulting rule belongs to the line-profile class in \cref{eq:line-profile-minimax} and has worst-case risk at least \(v_\kappa\) by \cref{thm:line-profile-minimax}. Undoing the rescaling gives \(\mathfrak R_{J,1}(K)\ge d_{\psi,0}^2v_\kappa\) for every ambient kernel. The finite-sample construction below proves attainment.

\subsection{Attainment for scalar targets}

Derivative matching is only a first-order guarantee. To attain the scalar constant, the difference between the target and the estimating moment must remain negligible on the chosen expanding window after rescaling. We isolate that bias term, then show that the calibrated noise supplies the leading variance and the sampling variance is negligible in this regime.

\begin{proof}[Proof of \Cref{thm:scalar-target-efficiency}]
The line restriction in the preceding subsection gives \(\pCt(1)\ge d_{\psi,0}^2v_\kappa\) for the scalar target. By \Cref{thm:privacy-regime-lower-bound}, this bounds the normalized minimax risk from below on every admissible diverging window.

For the upper bound, use the estimator in \cref{eq:extremal-stat-estimator}.
Write \(\varphi=\varphi_{\dot\psi_0}\) and \(g(\theta)=\E_\theta\varphi(X)\).
The sum of \(\varphi(X_i)/d_{\psi,0}\) has global replacement sensitivity one, so \Cref{lem:truncated-laplace-query} proves privacy after rescaling.
Integrating the \(L^1\)-Fr\'echet expansion against the bounded statistic \(\varphi\) and using \(\E_{\theta_0}[s_0\varphi]=\dot\psi_0\) gives
\[
  g(\theta_0+t)-g(\theta_0)
  =\dot\psi_0^\top t+o(\norm{t}_2).
\]
Differentiability of \(\psi\) at the center therefore implies
\[
  b(t):=g(\theta_0+t)-g(\theta_0)
  -\{\psi(\theta_0+t)-\psi(\theta_0)\}
  =o(\norm{t}_2).
\]
Choose a nondecreasing remainder modulus \(\omega(r)\to0\) as \(r\downarrow0\), with \(|b(t)|\le\norm{t}_2\omega(\norm{t}_2)\) near zero.
Put \(C_0=\sup_{h\in \mathbb{B}_0}\norm{h}_2<\infty\).
For \(\theta_{n,u}=\theta_0+u/\tau_n\), let \(\mathcal B_n(u)=b(u/\tau_n)\).
Then
\[
  \sup_{u\in R_n\mathbb{B}_0}\tau_n|\mathcal B_n(u)|
  \le C_0R_n\omega(C_0R_n/\tau_n).
\]
Since \(\tau_n\to\infty\), choose \(R_n\to\infty\) sufficiently slowly that the right side tends to zero, \(R_n/\tau_n\to0\), and \(\Theta_n\subset\Theta\).
For example, for each fixed integer radius \(j\), take a threshold beyond which \(C_0j\omega(C_0j/\tau_n)\le1/j\), \(j/\tau_n\le1/j\), and the parameter inclusion holds, and use increasing thresholds to define the blocks.
Independence and centering give the exact decomposition
\begin{equation}
\label{eq:extremal-stat-risk-decomp}
  \E_{\theta_{n,u}}
  [(\widehat{\psi}_n-\psi(\theta_{n,u}))^2]
  =
  \mathcal{B}_n(u)^2
  +\frac{1}{n}\Var_{\theta_{n,u}}(\varphi(X))
  +\frac{d_{\psi,0}^2 \E N_n^2}{n^2}.
\end{equation}
The chosen window makes the normalized squared bias uniformly \(o(1)\).
Since \(\varphi\) has range width \(d_{\psi,0}\), the risk decomposition yields
\[
  \tau_n^2
  \sup_{u\in R_n\mathbb{B}_0}
  \E_{\theta_{n,u}}
  [(\widehat\psi_n-\psi(\theta_{n,u}))^2]
  \le
  o(1)+\frac{d_{\psi,0}^2}{4}n\gamma_n^2
  +d_{\psi,0}^2\gamma_n^2\E N_n^2
  \longrightarrow d_{\psi,0}^2v_\kappa.
\]
Together with the scalar lower bound, this proves the theorem. Since \Cref{thm:privacy-regime-lower-bound} holds on this same window, the upper bound also gives \(\pCt(1)\le d_{\psi,0}^2v_\kappa\). Thus the scalar extension constant equals \(d_{\psi,0}^2v_\kappa\).

\end{proof}

\section{Proofs for the Applications}
\label{sec:example-proofs}

We prove the results of \cref{sec:model-examples} in the order in which they appear.

\subsection{Bernoulli probabilities}
\label{subsec:bernoulli-proof}

For an interior Bernoulli probability, the count experiment reduces to one coordinate, so translation averaging separates Gaussian sampling variance from privacy noise.

\begin{proof}[Proof of \Cref{thm:bernoulli-local-efficiency}]
Represent the Bernoulli model by the two category probabilities \(\pi_\vartheta=(\vartheta,1-\vartheta)\).
At \(\vartheta_0\in(0,1)\), its derivative is \(Bh=(h,-h)\), the target has derivative \(Jh=h\), and
\[
  q_0(h)=\tfrac12\norm{(h,-h)}_1=|h|.
\]
Thus \(\mathbb{B}_0=[-1,1]\), as required for the windows in the Bernoulli theorem.
The map \((x,-x)\mapsto x\) identifies \(E_2\) isometrically with \(\R\), so its profile class becomes \(\mathcal K_\kappa^1(\R)\).
Put \(v=\vartheta_0(1-\vartheta_0)\). For \(\lambda<\infty\), the limiting count input in this coordinate is
\[
  \sqrt{1+\lambda}\,h+\sqrt\lambda\,G_v,\qquad G_v\sim N(0,v).
\]
Rescale the target and action by \(\sqrt{1+\lambda}\) and apply \Cref{lem:vector-translation-averaging} on \(\R\) with the identity query. The optimal additive noise contributes \(v_\kappa\) by \Cref{thm:line-profile-minimax}, and the Gaussian term contributes \(\lambda v\). Dividing back by \(1+\lambda\) gives the count risk \((\lambda v+v_\kappa)/(1+\lambda)\), including at \(\lambda=0\). \Cref{prop:finite-alphabet-lower-bound} transfers this lower bound to the original sample on every admissible diverging window. At \(\lambda=\infty\), the Fisher lower-bound argument in \cref{subsec:projective-efficiency} gives \(v\) because the Bernoulli Fisher information is \(1/v\).

The noisy empirical mean gives the upper bound on every such window, so the slow-window requirement in the general theorem is unnecessary here.
Use \cref{eq:bounded-mean-estimator} with \([\ell,r]=[0,1]\), and denote the resulting estimate by \(\widehat{\vartheta}_n\).
This estimator is exactly \((\varepsilon_n,\delta_n)\)-DP.
Projection does not increase squared error, and independence and centering give
\[
  \E_\vartheta(\widehat{\vartheta}_n-\vartheta)^2
  \le
  \frac{\vartheta(1-\vartheta)}{n}+\frac{\E N_n^2}{n^2}.
\]
Uniformly over \(|\vartheta-\vartheta_0|\le\sigma_nR_n\), \(\vartheta(1-\vartheta)\to\vartheta_0(1-\vartheta_0)\).
\Cref{eq:effective-risk-scale} and the moment conclusion of \Cref{lem:truncated-laplace-query} give the matching upper bound for every \(\lambda\), with a vanishing privacy term at \(\lambda=\infty\).
This completes the proof.
\end{proof}

The local result at probability \(1/2\) also supplies the sharp lower bound for bounded means, by placing the two Bernoulli outcomes at the endpoints of the interval.

\subsection{Bounded means}
\label{subsec:bounded-mean-proof}

A bounded questionnaire score or a loss clipped to a fixed public interval leads to this problem. The class includes every law on \([\ell,r]\); the variance bound controls the noisy mean uniformly. A Bernoulli submodel supported on the endpoints gives the matching lower bound without imposing a parametric model on the full class.

\begin{proof}[Proof of \Cref{thm:bounded-mean-global-efficiency}]
Put \(D=r-\ell\).
Use the estimator in \cref{eq:bounded-mean-estimator} with the same finite-budget noise \(N_n\).
Projection does not increase squared error, and \(\Var_P(X)\le D^2/4\), so
\[
  \sup_{P\in\mathfrak{P}_{[\ell,r]}}
  \E_P[(\widehat{\mu}_n-\mu_P)^2]
  \le
  \frac{D^2}{4n}+\frac{D^2 \E N_n^2}{n^2}.
\]
After division by \(\sigma_n^2\), \cref{eq:effective-risk-scale} and the moment conclusion of \Cref{lem:truncated-laplace-query} give the desired upper bound.

For the lower bound, let \(P_\vartheta\) put mass \(1-\vartheta\) at \(\ell\) and \(\vartheta\) at \(r\). Restrict attention to the local window about \(\vartheta_0=1/2\).
Estimating \(\mu_{P_\vartheta}=\ell+D\vartheta\) has squared error \(D^2\) times the error for estimating \(\vartheta\).
\Cref{thm:bernoulli-local-efficiency} therefore gives the matching lower bound.
\end{proof}

The global risk uses the largest sampling variance over the interval. For a categorical contrast, the local constant instead keeps the variance at the specified reference law.

\subsection{Categorical probability contrasts}
\label{subsec:categorical-contrast-proof}

A prespecified categorical contrast can be released as a noisy average. To show that no private rule using the full counts has smaller first-order risk, we use the fact that local probability shifts range over the whole zero-sum count space. Averaging over translations of that space reduces the converse to a noise calculation for the scalar output.

\begin{proof}[Proof of \Cref{thm:categorical-contrast-efficiency}]
If \(D_c=0\), the target is the common score and the constant release has risk zero, as does the right-hand side of the claimed identity. Assume \(D_c>0\).
Use the first \(k-1\) probabilities as free coordinates. A change \(u\in\R^{k-1}\) in those coordinates induces the change \(h=(u_1,\ldots,u_{k-1},-\sum_{j=1}^{k-1}u_j)^\top\) in the full vector. Thus the derivative is injective and has image \(E_k\). The score at category \(j\) in direction \(h\) is \(h_j/\pi_{0,j}\), so the norm defining the window is
\[
  q_{\pi_0}(h)
  =\frac12\sum_{j=1}^k\pi_{0,j}|h_j/\pi_{0,j}|
  =\|h\|_{E_k}.
\]
Since \(\pi_0\) is interior and \(\sigma_n R_n\to0\), the window in the theorem is entirely in the interior for large \(n\). For finite \(\lambda\), \cref{prop:finite-alphabet-lower-bound} applies on every such window.

For \(0\le\lambda<\infty\), its limiting input at direction \(h\) is
\(\sqrt{1+\lambda}\,h+\sqrt\lambda\,G_{\pi_0}\), where \(G_{\pi_0}\sim N_k(0,\Sigma_{\pi_0})\), and its target is \(c^\top h\).
Put \(t=\sqrt{1+\lambda}\,h\) and multiply the action by \(\sqrt{1+\lambda}\). By \cref{lem:vector-translation-averaging} with \(D(x)=c^\top x\), the lower bound on the original normalized risk is
\[
  \frac{\lambda\,c^\top\Sigma_{\pi_0}c+V_{\kappa,E_k,D}(1)}{1+\lambda}.
\]
This averaging applies to every kernel on the count space. It does not assume that the procedure first computes the contrast.

For \(h\in E_k\), the positive and negative parts each have mass \(\|h\|_{E_k}\), so \(|c^\top h|\le D_c\|h\|_{E_k}\). For indices \(j_+,j_-\) attaining the largest and smallest coefficients, set \(h_*=e_{j_+}-e_{j_-}\); then \(\|h_*\|_{E_k}=1\) and \(c^\top h_*=D_c\). Thus
\begin{equation}
\label{eq:categorical-functional-constant}
  \sup_{\|h\|_{E_k}\le1}|c^\top h|=D_c,
  \qquad V_{\kappa,E_k,D}(1)=D_c^2v_\kappa.
\end{equation}
For the second identity, restricting any feasible additive law \(Dx+Z\) to inputs \(t h_*\) and dividing the output by \(D_c\) gives a unit-distance scalar profile with noise \(Z/D_c\). Its second moment is at least \(v_\kappa\) by \cref{thm:line-profile-minimax}. Conversely, \(Dx+D_c Z_\kappa\) satisfies the profile because the real input \(Dx/D_c\) changes by at most the original input distance, and both terms of the comparison are nondecreasing in that distance. Since \(c^\top\Sigma_{\pi_0}c=s_c^2(\pi_0)\), this proves the lower bound for finite \(\lambda\).

At \(\lambda=\infty\), the score \(h_X/\pi_{0,X}\) spans all mean-zero functions as \(h\) ranges over \(E_k\).
The centered function \(c_X-c^\top\pi_0\) has inner product \(c^\top h\) with this score, so it is the efficient influence function for the contrast and has variance \(s_c^2(\pi_0)\).
Since \(\sqrt n\,\sigma_n\to1\) and \(R_n\to\infty\), the stated windows eventually contain every fixed root-\(n\) window.
The classical local asymptotic minimax lower bound therefore gives \(s_c^2(\pi_0)\) on the \(\sigma_n^2\) risk scale, and restricting the estimators to private releases preserves the bound.

For the upper bound, release
\begin{equation}
\label{eq:categorical-linear-functional-release}
  \widehat\psi_n=\frac1n\sum_{i=1}^n c_{X_i}+\frac{D_cN_n}{n}
\end{equation}
when \(\gamma_n>0\), and a fixed value otherwise. Replacing one label changes the mean by at most \(D_c/n\), so \cref{lem:truncated-laplace-query} proves privacy. By centering and independence its risk for positive \(\gamma_n\) is
\[
  \frac{s_c^2(\pi)}{n}+\frac{D_c^2\E N_n^2}{n^2}.
\]
The variance is continuous in \(\pi\), so it converges uniformly to \(s_c^2(\pi_0)\) on the stated windows. By \cref{lem:truncated-laplace-query}, \(\gamma_n^2\E N_n^2\to v_\kappa\). After division by \(\sigma_n^2\), the weights on the sampling variance and scaled noise variance tend to \(\lambda/(1+\lambda)\) and \(1/(1+\lambda)\), respectively. This proves attainment in all regimes without a slow-window condition.
\end{proof}

\subsection{Gaussian location contrasts}
\label{subsec:gaussian-contrast-proof}

With unbounded Gaussian observations, the privacy-dominated optimum is not a noisy raw average. We compute the largest change in the contrast per unit of total variation, then verify that a rescaled sign of the projected observation has the required derivative and attains the minimum range.

\begin{proof}[Proof of \Cref{prop:gaussian-location-contrast}]

For the model \(N_p(\theta,\Sigma)\), with fixed \(\Sigma\succ0\), the score at \(\theta_0\) is \(s_0(X)=\Sigma^{-1}(X-\theta_0)\).
Under the reference law \(N_p(\theta_0,\Sigma)\), \(h^\top s_0(X)\) is centered Gaussian with variance \(h^\top\Sigma^{-1}h\), giving
\[
  q_0(h)=\frac12\E_{\theta_0}|h^\top s_0|
  =\frac{\sqrt{h^\top\Sigma^{-1}h}}{\sqrt{2\pi}}.
\]
Cauchy--Schwarz in the \(\Sigma^{-1}\) inner product shows that
\[
  |a^\top h|
  \le\sqrt{a^\top\Sigma a}\sqrt{h^\top\Sigma^{-1}h}.
\]
Equality holds for \(h\) proportional to \(\Sigma a\).
Writing \(V_a=a^\top\Sigma a\), the choice \(h_a=\sqrt{2\pi}\Sigma a/\sqrt{V_a}\) has \(q_0(h_a)=1\) and \(a^\top h_a=\sqrt{2\pi V_a}\).
Thus
\begin{equation}
\label{eq:gaussian-linear-functional-constant}
  d_a^2=2\pi V_a,
  \qquad
  d_a^2v_\kappa=2\pi v_\kappa a^\top\Sigma a.
\end{equation}

The statistic used in the scalar release is
\begin{equation}
\label{eq:gaussian-linear-functional-statistic}
  \varphi_a(x)
  =\sqrt{\frac{\pi V_a}{2}}\,
    \sign\{a^\top(x-\theta_0)\},
\end{equation}
with \(\sign(0)=0\).
To verify its moment constraints under the reference law, put \(Y=X-\theta_0\) and \(T=a^\top Y\).
Then \(T\sim N(0,V_a)\) and \(\E[Y\mid T]=\Sigma aT/V_a\).
Consequently,
\[
  \E_{\theta_0}[s_0\sign(T)]
  =\frac{a}{V_a}\E|T|
  =\sqrt{\frac{2}{\pi V_a}}\,a.
\]
Symmetry gives \(\E\sign(T)=0\), so the statistic in \cref{eq:gaussian-linear-functional-statistic} satisfies both moment constraints in \(\mathcal F_a\).
Its global range width is \(\sqrt{2\pi V_a}=d_a\), proving that it minimizes sensitivity.
Inserting it in \cref{eq:extremal-stat-estimator} therefore attains the constant in \cref{eq:gaussian-linear-functional-constant}.
\Cref{thm:scalar-target-efficiency} now gives the asserted minimax identity.
\end{proof}

The sign statistic solves the minimum-range problem. In the transition, the choice of statistic must also account for sampling variance.

\subsubsection{Exact Gaussian transition constant for bounded-statistic releases}
\label{subsubsec:gaussian-transition-proof}

Within the class of noisy averages, the leading privacy variance depends on the range of the statistic, whereas the sampling variance depends on its entire distribution under the reference law. We first minimize the noise variance for a fixed statistic, then minimize the sum of the two risk terms over the statistic. This yields the clipping threshold.

\begin{proof}[Proof of \Cref{prop:gaussian-transition-bounds}]
\emph{The least possible noise for a fixed statistic.}
Fix \(f\) in the stated class and let \(\xi_n\) be any independent additive noise yielding privacy. We claim
\begin{equation}
\label{eq:gauss-transition-noise-lower}
  \liminf_{n\to\infty}\tau_n^2\operatorname{Var}(\xi_n)
  \ge D_f^2v_\kappa.
\end{equation}
To prove this, it suffices to consider a subsequence on which the normalized variances tend to a finite lower limit. Center the noise and let \(Q_n\) be the law of \(\tau_n(\xi_n-\E\xi_n)\). Bounded second moments give a weakly convergent further subsequence with limit \(Q\). For record values \(x_+,x_-\) with \(d=f(x_+)-f(x_-)>0\), replacing \(j\le n\) records of the second type by the first shifts the normalized query by \(j\gamma_n d\). Iterating the single-replacement inequality gives a multiplier \(e^{j\varepsilon_n}\) and additive allowance \(\delta_n\sum_{i=0}^{j-1}e^{i\varepsilon_n}\). Subtracting the same deterministic location from both outputs gives those comparisons for \(Q_n\) and its translate by \(j\gamma_n d\).

For any \(s\ge0\), choose \(j=\lfloor s/(\gamma_n d)\rfloor\), which is at most \(n\) eventually because \(\tau_n\to\infty\). Then \(j\gamma_n d\to s\), \(j\varepsilon_n\to\kappa s/d\), and the additive sum converges to \(\Delta_\kappa(s/d)\). The last assertion follows by writing the sum as \((1-\kappa_n)\gamma_n\sum_{i<j}e^{(i\gamma_n)(\varepsilon_n/\gamma_n)}\) and using \(\varepsilon_n/\gamma_n\to\kappa\). Passing to the limit in the two ordered comparisons is valid under weak convergence, by first testing against continuous functions with values in \([0,1]\). Therefore \(u\mapsto\mathcal L(u+Z)\), for \(Z\sim Q\), satisfies the profile on the line with norm \(|\cdot|/d\). The line constant gives \(\E Z^2\ge d^2v_\kappa\); Portmanteau bounds this moment by the lower limit of the normalized variances. Taking choices of \(x_+,x_-\) with \(d\uparrow D_f\) proves \cref{eq:gauss-transition-noise-lower}, without requiring the supremum or infimum of \(f\) to be attained.

At \(\theta=\theta_0\), independence gives a risk of at least \(\E f(G)^2/n+\operatorname{Var}(\xi_n)\).
Infinite variance gives infinite risk.
Since every local window contains the center, dividing the risk by \(\sigma_n^2\) and applying \cref{eq:gauss-transition-noise-lower,eq:effective-risk-scale} gives the asymptotic lower bound
\begin{equation}
\label{eq:gauss-transition-statistic-problem}
  \frac{\lambda\,\E f(G)^2+v_\kappa D_f^2}{1+\lambda}.
\end{equation}
For each fixed \(f\), take \(\xi_n=D_fN_n/n\), which gives exact DP for sensitivity \(D_f/n\).
The mean \(m(t)=\E[f(G+t)]\) has derivative one at zero by the Gaussian \(L^1\) expansion.
Since \(m(0)=0\), the bias \(m(t)-t\) is \(o(|t|)\).
For the upper bound, choose \(R_n\to\infty\) sufficiently slowly that \(\sigma_n R_n\to0\) and the bias is uniformly \(o(\sigma_n)\) for \(|t|\le\sigma_nR_n\).
On that window, \(\operatorname{Var}\{f(G+t)\}\) converges uniformly to \(\E f(G)^2\) by continuity of the first two moments of a bounded function under Gaussian shifts.
The noise is centered and independent, and \Cref{lem:truncated-laplace-query} gives its limiting contribution on the same risk scale.
Thus the normalized worst-case risk converges to \cref{eq:gauss-transition-statistic-problem}.

\medskip
\emph{Optimizing the statistic.}
Since \(1+\lambda\) is independent of \(f\), we minimize the numerator of \cref{eq:gauss-transition-statistic-problem}.
For a feasible \(f\), its odd part \(f_o(y)=(f(y)-f(-y))/2\) preserves the two moment conditions, has no larger second moment, and satisfies \(\sup_y|f_o(y)|\le D_f/2\). In particular \(D_{f_o}=2\sup|f_o|\le D_f\), so it suffices to optimize over odd functions. Write \(g_c(y)=\max(-c,\min(y,c))\) and \(H(c)=\E(|G|-c)_+\). The function \(H\) is continuous, strictly decreasing on \([0,\infty)\), positive at zero, and tends to zero. This gives a unique positive \(c_*\) solving \cref{eq:gaussian-optimal-clipping}. Integration by parts against the standard normal density gives \(\E[Gg_c(G)]=\Pr(|G|\le c)\). Also,
\[
  G=g_c(G)+\operatorname{sign}(G)(|G|-c)_+,\qquad
  \E[Gg_c(G)]=\E[g_c(G)^2]+cH(c).
\]
For an odd feasible \(f\) with \(M=\sup|f|\), taking \(c=c_*\) gives
\[
  \lambda=\lambda\E[Gf(G)]
  \le \lambda\E[g_c(G)f(G)]+4v_\kappa cM
  \le \bigl(\lambda\E g_c(G)^2+4v_\kappa c^2\bigr)^{1/2}
      \bigl(\lambda\E f(G)^2+4v_\kappa M^2\bigr)^{1/2}.
\]
The last step is Cauchy--Schwarz for the product of an \(L^2\) space and a scalar coordinate with the indicated weights. The first factor squared equals \(\lambda p_*\) by \cref{eq:gaussian-optimal-clipping}. Thus the numerator of \cref{eq:gauss-transition-statistic-problem} is at least \(\lambda/p_*\). Equality holds for \(f_*=g_{c_*}/p_*\), which is odd, has the required derivative, and has range width \(2c_*/p_*\).
Dividing the minimum numerator by \(1+\lambda\) gives the constant in \cref{eq:gaussian-transition-clipping-constant}.
As \(\lambda\downarrow0\), \(c_*\to0\), \(c_*/\lambda\to \E|G|/(4v_\kappa)\), and \(p_*/c_*\to2\phi(0)\), where \(\phi\) is the standard normal density. This gives the endpoint \(2\pi v_\kappa\). As \(\lambda\to\infty\), the clipping equation implies \(c_*\to\infty\), so \(p_*\to1\) and the constant tends to one.
\end{proof}

\smallskip
\subsection{Joint stratified binary rates}
\label{subsec:stratified-binary-proofs}

A replacement may change both the stratum \(S\) and the outcome \(Y\). A guarantee conditional on fixed stratum labels therefore does not suffice. The number of strata \(d\), the known positive probabilities \(\pi_j\), and the positive diagonal loss matrix \(W=\operatorname{diag}(w_1,\ldots,w_d)\) remain fixed. We solve the joint noise problem in rate coordinates, verify privacy for the original records, and derive the matching lower bound from the full counts.

\subsubsection{Optimal coordinate noise}

The coordinatewise lower bounds need not be attainable jointly for an arbitrary privacy constraint. Here the replacement norm in rate coordinates is \(q_\pi(x)=\sum_{j=1}^d\pi_j|x_j|\). Combining the privacy allowances for successive coordinate changes shows that independent optimal scalar noises attain the coordinate bounds while meeting the joint constraint.

\begin{lemma}[Optimal noise under a weighted \(\ell^1\) norm]
\label{lem:weighted-coordinate-profile}
For \(E=(\R^d,q_\pi)\) and diagonal \(W\succ0\),
\[
 V_{\kappa,E}(W)=v_\kappa \sum_{j=1}^d \frac{w_j}{\pi_j^2}.
\]
Independent coordinates \(Z_{\kappa,j}/\pi_j\), with each \(Z_{\kappa,j}\) distributed as in \cref{subsec:scalar-profile-constant}, attain this value.
\end{lemma}

\begin{proof}
Let \(Z\) be any feasible additive noise vector in the definition of \(V_{\kappa,E}(W)\).
Restrict inputs to the line \(x=t e_j/\pi_j\) and postprocess the output by multiplying coordinate \(j\) by \(\pi_j\).
The resulting scalar channel is \(t\mapsto\mathcal L(t+\pi_j Z_j)\), with the unit-distance scalar profile.
\Cref{thm:line-profile-minimax} therefore gives \(\E Z_j^2\ge v_\kappa/\pi_j^2\).
Summing with the nonnegative weights \(w_j\) gives the claimed lower bound.

For attainment take independent copies \(Z_{\kappa,j}\) of the scalar optimal noise, and set \(Z_j=Z_{\kappa,j}/\pi_j\).
The joint output satisfies the required profile.
Given inputs \(x,x'\), put \(t_j=\pi_j|x_j-x'_j|\).
Compare the two product output laws through the \(d\) intermediate laws that replace one coordinate at a time.
For a measurable output event, integrating the scalar comparison over the other coordinates gives the multiplier \(e^{\kappa t_j}\) and the additive allowance \(\Delta_\kappa(t_j)\) at step \(j\).
Iterating gives the additive allowance
\[
 \sum_{j=1}^d e^{\kappa\sum_{i<j}t_i}\Delta_\kappa(t_j)
 =\Delta_\kappa\left(\sum_{j=1}^d t_j\right),
\]
because \(\Delta_\kappa(s+t)=\Delta_\kappa(s)+ e^{\kappa s}\Delta_\kappa(t)\).
This identity includes \(\Delta_0(t)=t\) and \(\Delta_1(t)=0\).
Reversing the inputs proves the other ordered comparison.
Thus the product channel has precisely the required profile for \(q_\pi\).
Each coordinate is centered with second moment \(v_\kappa/\pi_j^2\), proving attainment.
\end{proof}

Independent noise is optimal for the weighted \(\ell^1\) norm and diagonal loss. Its use on the original sample is justified only after showing that replacements of either the stratum or the outcome are controlled in that norm.

\subsubsection{Privacy and risk of the estimator}

To implement the limiting calculation, we represent each record by a signed vector with nonzero contribution in only its own stratum. This makes the sensitivity bound apply to replacements across strata as well as within a stratum.

Define the signed-record vector \(\phi\in\R^d\) by
\[
 \phi_j(s,y)=\frac{\mathbf1\{s=j\}(2y-1)}{2\pi_j}.
\]
Every record satisfies \(q_\pi(\phi(s,y))=1/2\), and hence \(q_\pi(\phi(s,y)-\phi(s',y'))\le1\) for arbitrary replacement records, including those in different strata.
At indices with \(\eta_n>0\), the profile input \(x=\eta_n\sum_i\phi(S_i,Y_i)\) therefore changes by at most \(\eta_n\).
\Cref{lem:ambient-finite-calibration} and the preceding product-profile proof imply exact \((\varepsilon_n,\delta_n)\)-DP.
Dividing the output by \(n\eta_n\), adding \(1/2\) to each coordinate, and projecting each coordinate onto \([0,1]\) are all post-processing steps.

The unprojected estimator has expectation \(\theta\), since
\[
 \E_\theta\phi_j=\theta_j-1/2,\qquad
 \E_\theta\phi_j^2=\frac1{4\pi_j},\qquad
 \operatorname{Var}_\theta(\phi_j)
 =\frac1{4\pi_j}-(\theta_j-1/2)^2.
\]
The noise is independent of the sample and centered.
Diagonality of \(W\) gives the exact unprojected risk
\begin{equation}
\label{eq:stratified-exact-risk-supp}
 \frac1n\sum_j w_j\left\{\frac1{4\pi_j}-(\theta_j-1/2)^2\right\}
 +\frac{v_\kappa}{n^2\eta_n^2}\sum_j\frac{w_j}{\pi_j^2}.
\end{equation}
The unprojected risk is largest at \(\theta_*=(1/2,\ldots,1/2)\). Projection can only reduce risk, at this point and everywhere else in \([0,1]^d\).
The calibration satisfies \(\eta_n/\gamma_n\to1\); with \(\lambda_n=n\gamma_n^2\) and \(\sigma_n^2=n^{-1}+(n\gamma_n)^{-2}\), its normalized maximum converges to \(C_{\pi,W}^{\kappa,\lambda}\), including \(\lambda=\infty\).
When \(\lambda=0\), the normalized sampling term vanishes uniformly on the whole cube, leaving \(v_\kappa B_{\pi,W}\). The exact risk formula identifies the balanced point at which to prove the matching lower bound.

\subsubsection{Minimax lower bound}

The upper bound uses a release of the signed vector. The lower bound must cover all private mechanisms. At the balanced center, a Gaussian decomposition reduces the full count experiment to the rate coordinates without assuming that the mechanism used those coordinates.

\begin{proof}[Proof of \Cref{thm:stratified-binary-efficiency}]
The preceding calculation proves privacy and all required upper bounds.
For the converse over arbitrary private mechanisms, use the zero-sum space \(E_{2d}\) of category masses indexed by \((j,y)\), with norm \(\|x\|_{E_{2d}}=\frac12\sum_{j,y}|x_{j,y}|\). The derivative \(B:\R^d\to E_{2d}\) and the linear map \(T:E_{2d}\to\R^d\) are
\[
 (Bh)_{j,1}=\pi_jh_j,\quad (Bh)_{j,0}=-\pi_jh_j,
 \qquad (Tx)_j=\frac{x_{j,1}-x_{j,0}}{2\pi_j}.
\]
Consequently \(TB=I_d\), \(\norm{Bh}_{E_{2d}}=q_\pi(h)\), and \(q_\pi(Tx)\le\norm{x}_{E_{2d}}\).

First suppose \(\lambda<\infty\) and the center is \(\theta_*\).
The center probabilities are \(p_{j,y}=\pi_j/2\).
Set \(\Sigma=\operatorname{diag}(p)-pp^\top\), let \(G\sim N_{2d}(0,\Sigma)\), and put \(D_\pi=\operatorname{diag}(1/(4\pi_1),\ldots,1/(4\pi_d))\).
Direct multiplication gives
\[
 T\Sigma T^\top=D_\pi,\qquad \Sigma T^\top=B D_\pi.
\]
Indeed, \(Tp=0\); in column \(j\), the only nonzero entries of \(\operatorname{diag}(p)T^\top\) are \(1/4\) and \(-1/4\) in categories \((j,1)\) and \((j,0)\), respectively, exactly as in \(BD_\pi\).
Write \(G_{\parallel}=TG\) for the fluctuation in the rates and \(G_{\perp}=G-BG_{\parallel}\) for the residual. Then \(G_{\parallel}\sim N_d(0,D_\pi)\) and \(TG_{\perp}=0\). Their cross-covariance is \(\Sigma T^\top-BD_\pi=0\), so the jointly Gaussian terms are independent even if the residual covariance is singular.

The finite-alphabet limiting input in \cref{prop:finite-alphabet-lower-bound} is
\[
 X_h=\sqrt{1+\lambda}\,Bh+\sqrt\lambda\,G
 =B\{\sqrt{1+\lambda}\,h+\sqrt\lambda\,G_{\parallel}\}
   +\sqrt\lambda\,G_{\perp},
\]
and the target is \(h\).
For any profile kernel \(K\) on all of \(E_{2d}\), define \(L_u(A)=\E_{G_{\perp}} K_{Bu+\sqrt\lambda G_{\perp}}(A)\).
Applying the profile comparison with the same residual in both inputs shows that \(L\) has the profile associated with \(q_\pi\).
Independence of \(G_{\perp}\) and \(G_{\parallel}\) shows that its risk at input \(\sqrt{1+\lambda}h+\sqrt\lambda G_{\parallel}\) equals the original risk.
Rescale the action by \(\sqrt{1+\lambda}\) and set \(t=\sqrt{1+\lambda}h\).
The translation-averaging identity in finite dimensions \Cref{lem:vector-translation-averaging} now gives
\[
 \sup_h \E\int\norm{z-h}_W^2 K_{X_h}(dz)
 \ge \frac{\lambda\operatorname{tr}(WD_\pi)
                +V_{\kappa,(\R^d,q_\pi)}(W)}{1+\lambda}
 =C_{\pi,W}^{\kappa,\lambda},
\]
where the equality uses \cref{lem:weighted-coordinate-profile}. Taking the infimum over count kernels and applying \cref{prop:finite-alphabet-lower-bound} gives this lower bound on every admissible diverging local window about \(\theta_*\).

Finally, if \(\lambda=\infty\), the score covariance at \(\theta_*\) is \(\operatorname{diag}(4\pi_j)\): the \(j\)th score is \(\mathbf1\{S=j\}(Y-\theta_j)/(\theta_j(1-\theta_j))\).
The ordinary local asymptotic minimax lower bound, also used in \Cref{thm:all-regime-efficiency}, gives \(\operatorname{tr}(WD_\pi)=A_{\pi,W}\) on these windows.
It remains valid after restriction to private estimators.
The global parameter cube contains these windows about \(\theta_*\) eventually, so the local lower bound is a global lower bound as well.
Combining these lower bounds with the global upper bound from \cref{eq:stratified-exact-risk-supp} proves the theorem.
\end{proof}


\begin{thebibliography}{31}
%
\ifx \bisbn   \undefined \def \bisbn  #1{ISBN #1}\fi
\ifx \binits  \undefined \def \binits#1{#1}\fi
\ifx \bauthor  \undefined \def \bauthor#1{#1}\fi
\ifx \batitle  \undefined \def \batitle#1{#1}\fi
\ifx \bjtitle  \undefined \def \bjtitle#1{#1}\fi
\ifx \bvolume  \undefined \def \bvolume#1{\textbf{#1}}\fi
\ifx \byear  \undefined \def \byear#1{#1}\fi
\ifx \bissue  \undefined \def \bissue#1{#1}\fi
\ifx \bfpage  \undefined \def \bfpage#1{#1}\fi
\ifx \blpage  \undefined \def \blpage #1{#1}\fi
\ifx \burl  \undefined \def \burl#1{\textsf{#1}}\fi
\ifx \doiurl  \undefined \def \doiurl#1{\url{https://doi.org/#1}}\fi
\ifx \betal  \undefined \def \betal{\textit{et al.}}\fi
\ifx \binstitute  \undefined \def \binstitute#1{#1}\fi
\ifx \binstitutionaled  \undefined \def \binstitutionaled#1{#1}\fi
\ifx \bctitle  \undefined \def \bctitle#1{#1}\fi
\ifx \beditor  \undefined \def \beditor#1{#1}\fi
\ifx \bpublisher  \undefined \def \bpublisher#1{#1}\fi
\ifx \bbtitle  \undefined \def \bbtitle#1{#1}\fi
\ifx \bedition  \undefined \def \bedition#1{#1}\fi
\ifx \bseriesno  \undefined \def \bseriesno#1{#1}\fi
\ifx \blocation  \undefined \def \blocation#1{#1}\fi
\ifx \bsertitle  \undefined \def \bsertitle#1{#1}\fi
\ifx \bsnm \undefined \def \bsnm#1{#1}\fi
\ifx \bsuffix \undefined \def \bsuffix#1{#1}\fi
\ifx \bparticle \undefined \def \bparticle#1{#1}\fi
\ifx \barticle \undefined \def \barticle#1{#1}\fi
\bibcommenthead
\ifx \bconfdate \undefined \def \bconfdate #1{#1}\fi
\ifx \botherref \undefined \def \botherref #1{#1}\fi
\ifx \url \undefined \def \url#1{\textsf{#1}}\fi
\ifx \bchapter \undefined \def \bchapter#1{#1}\fi
\ifx \bbook \undefined \def \bbook#1{#1}\fi
\ifx \bcomment \undefined \def \bcomment#1{#1}\fi
\ifx \oauthor \undefined \def \oauthor#1{#1}\fi
\ifx \citeauthoryear \undefined \def \citeauthoryear#1{#1}\fi
\ifx \endbibitem  \undefined \def \endbibitem {}\fi
\ifx \bconflocation  \undefined \def \bconflocation#1{#1}\fi
\ifx \arxivurl  \undefined \def \arxivurl#1{\textsf{#1}}\fi
\csname PreBibitemsHook\endcsname

%
\bibitem[\protect\citeauthoryear{Abowd and
  Hawes}{2023}]{abowd2023_ConfidentialityProtection}
\begin{barticle}
\bauthor{\bsnm{Abowd}, \binits{J.M.}},
\bauthor{\bsnm{Hawes}, \binits{M.B.}}:
\batitle{Confidentiality protection in the 2020 {US Census of Population and
  Housing}}.
\bjtitle{Annual Review of Statistics and Its Application}
\bvolume{10},
\bfpage{119}--\blpage{144}
(\byear{2023})
\doiurl{10.1146/annurev-statistics-010422-034226}
\end{barticle}
\endbibitem

%
\bibitem[\protect\citeauthoryear{Abowd et~al.}{2022}]{abowd2022_TopDown}
\begin{barticle}
\bauthor{\bsnm{Abowd}, \binits{J.M.}},
\bauthor{\bsnm{Ashmead}, \binits{R.}},
\bauthor{\bsnm{Cumings-Menon}, \binits{R.}},
\bauthor{\bsnm{Garfinkel}, \binits{S.}},
\bauthor{\bsnm{Heineck}, \binits{M.}},
\bauthor{\bsnm{Heiss}, \binits{C.}},
\bauthor{\bsnm{Johns}, \binits{R.}},
\bauthor{\bsnm{Kifer}, \binits{D.}},
\bauthor{\bsnm{Leclerc}, \binits{P.}},
\bauthor{\bsnm{Machanavajjhala}, \binits{A.}},
\bauthor{\bsnm{Moran}, \binits{B.}},
\bauthor{\bsnm{Sexton}, \binits{W.}},
\bauthor{\bsnm{Spence}, \binits{M.}},
\bauthor{\bsnm{Zhuravlev}, \binits{P.}}:
\batitle{The 2020 {Census} disclosure avoidance system {TopDown} algorithm}.
\bjtitle{Harvard Data Science Review}
(\bissue{Special Issue 2})
(\byear{2022})
\doiurl{10.1162/99608f92.529e3cb9}
\end{barticle}
\endbibitem

%
\bibitem[\protect\citeauthoryear{Acharya
  et~al.}{2021}]{acharya2020_DifferentiallyPrivate}
\begin{bchapter}
\bauthor{\bsnm{Acharya}, \binits{J.}},
\bauthor{\bsnm{Sun}, \binits{Z.}},
\bauthor{\bsnm{Zhang}, \binits{H.}}:
\bctitle{Differentially private {Assouad}, {Fano}, and {Le} {Cam}}.
In: \bbtitle{Proceedings of the 32nd International Conference on Algorithmic
  Learning Theory}.
\bsertitle{Proceedings of Machine Learning Research},
vol. \bseriesno{132},
pp. \bfpage{48}--\blpage{78}.
\bpublisher{PMLR}
(\byear{2021}).
\burl{https://proceedings.mlr.press/v132/acharya21a.html}
Accessed 2025-04-21
\end{bchapter}
\endbibitem

%
\bibitem[\protect\citeauthoryear{Asi et~al.}{2025}]{asi2025_SingleParameter}
\begin{botherref}
\oauthor{\bsnm{Asi}, \binits{H.}},
\oauthor{\bsnm{Duchi}, \binits{J.C.}},
\oauthor{\bsnm{Talwar}, \binits{K.}}:
On Privately Estimating a Single Parameter.
arXiv:2503.17252
(2025).
\url{https://arxiv.org/abs/2503.17252}
\end{botherref}
\endbibitem

%
\bibitem[\protect\citeauthoryear{Asi
  et~al.}{2024}]{asi2024_UniversallyInstanceOptimal}
\begin{bchapter}
\bauthor{\bsnm{Asi}, \binits{H.}},
\bauthor{\bsnm{Duchi}, \binits{J.C.}},
\bauthor{\bsnm{Haque}, \binits{S.}},
\bauthor{\bsnm{Li}, \binits{Z.}},
\bauthor{\bsnm{Ruan}, \binits{F.}}:
\bctitle{Universally instance-optimal mechanisms for private statistical
  estimation}.
In: \bbtitle{Proceedings of the Thirty Seventh Conference on Learning Theory}.
\bsertitle{Proceedings of Machine Learning Research},
vol. \bseriesno{247},
pp. \bfpage{221}--\blpage{259}.
\bpublisher{PMLR}
(\byear{2024}).
\burl{https://proceedings.mlr.press/v247/asi24a.html}
\end{bchapter}
\endbibitem

%
\bibitem[\protect\citeauthoryear{Awan and
  Ramasethu}{2024}]{awan2024_OptimizingNoise}
\begin{barticle}
\bauthor{\bsnm{Awan}, \binits{J.}},
\bauthor{\bsnm{Ramasethu}, \binits{A.}}:
\batitle{Optimizing noise for {$f$}-differential privacy via anti-concentration
  and stochastic dominance}.
\bjtitle{Journal of Machine Learning Research}
\bvolume{25}(\bissue{351}),
\bfpage{1}--\blpage{32}
(\byear{2024})
\end{barticle}
\endbibitem

%
\bibitem[\protect\citeauthoryear{Awan and
  Slavkovi{\'c}}{2020}]{awan2019_DifferentiallyPrivate}
\begin{barticle}
\bauthor{\bsnm{Awan}, \binits{J.}},
\bauthor{\bsnm{Slavkovi{\'c}}, \binits{A.}}:
\batitle{Differentially private inference for binomial data}.
\bjtitle{Journal of Privacy and Confidentiality}
\bvolume{10}(\bissue{1}),
\bfpage{1}--\blpage{40}
(\byear{2020})
\doiurl{10.29012/jpc.725}
\end{barticle}
\endbibitem

%
\bibitem[\protect\citeauthoryear{Awan and
  Slavkovi{\'c}}{2021}]{awan2021_StructureSensitivity}
\begin{barticle}
\bauthor{\bsnm{Awan}, \binits{J.}},
\bauthor{\bsnm{Slavkovi{\'c}}, \binits{A.}}:
\batitle{Structure and sensitivity in differential privacy: Comparing
  {$K$}-norm mechanisms}.
\bjtitle{Journal of the American Statistical Association}
\bvolume{116}(\bissue{534}),
\bfpage{935}--\blpage{954}
(\byear{2021})
\doiurl{10.1080/01621459.2020.1773831}
\end{barticle}
\endbibitem

%
\bibitem[\protect\citeauthoryear{Awan and
  Vadhan}{2023}]{awan2023_CanonicalNoise}
\begin{barticle}
\bauthor{\bsnm{Awan}, \binits{J.}},
\bauthor{\bsnm{Vadhan}, \binits{S.}}:
\batitle{Canonical noise distributions and private hypothesis tests}.
\bjtitle{The Annals of Statistics}
\bvolume{51}(\bissue{2}),
\bfpage{547}--\blpage{572}
(\byear{2023})
\doiurl{10.1214/23-AOS2259}
\end{barticle}
\endbibitem

%
\bibitem[\protect\citeauthoryear{Balle
  et~al.}{2018}]{balle2018_PrivacyAmplification}
\begin{bchapter}
\bauthor{\bsnm{Balle}, \binits{B.}},
\bauthor{\bsnm{Barthe}, \binits{G.}},
\bauthor{\bsnm{Gaboardi}, \binits{M.}}:
\bctitle{Privacy amplification by subsampling: Tight analyses via couplings and
  divergences}.
In: \bbtitle{Advances in Neural Information Processing Systems},
vol. \bseriesno{31}.
\bpublisher{Curran Associates, Inc.}
(\byear{2018}).
\burl{https://proceedings.neurips.cc/paper_files/paper/2018/hash/3b5020bb891119b9f5130f1fea9bd773-Abstract.html}
\end{bchapter}
\endbibitem

%
\bibitem[\protect\citeauthoryear{Cai}{2026}]{cai2026_PrivacyCommunicationReview}
\begin{botherref}
\oauthor{\bsnm{Cai}, \binits{T.T.}}:
Optimal Statistical Inference under Privacy, Communication, and Federated
  Constraints.
Technical Report
(2026)
\end{botherref}
\endbibitem

%
\bibitem[\protect\citeauthoryear{Cai and
  Li}{2026}]{cai2026_ExactEfficiencyZCDP}
\begin{botherref}
\oauthor{\bsnm{Cai}, \binits{T.T.}},
\oauthor{\bsnm{Li}, \binits{Y.}}:
Exact Asymptotic Efficiency under {zCDP}: Diameter-Constrained Information
  Geometry.
arXiv:2609.16895
(2026).
\doiurl{10.48550/arXiv.2609.16895}
\end{botherref}
\endbibitem

%
\bibitem[\protect\citeauthoryear{Cai et~al.}{2026}]{cai2026_PrivateRanking}
\begin{barticle}
\bauthor{\bsnm{Cai}, \binits{T.T.}},
\bauthor{\bsnm{Chakraborty}, \binits{A.}},
\bauthor{\bsnm{Wang}, \binits{Y.}}:
\batitle{Optimal differentially private ranking from pairwise comparisons}.
\bjtitle{Journal of the American Statistical Association}
(\byear{2026})
\doiurl{10.1080/01621459.2026.2612773}
\end{barticle}
\endbibitem

%
\bibitem[\protect\citeauthoryear{Cai et~al.}{2021}]{cai2021_CostPrivacy}
\begin{barticle}
\bauthor{\bsnm{Cai}, \binits{T.T.}},
\bauthor{\bsnm{Wang}, \binits{Y.}},
\bauthor{\bsnm{Zhang}, \binits{L.}}:
\batitle{The cost of privacy: {Optimal} rates of convergence for parameter
  estimation with differential privacy}.
\bjtitle{The Annals of Statistics}
\bvolume{49}(\bissue{5}),
\bfpage{2825}--\blpage{2850}
(\byear{2021})
\doiurl{10.1214/21-AOS2058} .
Accessed 2024-05-19
\end{barticle}
\endbibitem

%
\bibitem[\protect\citeauthoryear{Cai et~al.}{2023}]{cai2023_ScoreAttack}
\begin{botherref}
\oauthor{\bsnm{Cai}, \binits{T.T.}},
\oauthor{\bsnm{Wang}, \binits{Y.}},
\oauthor{\bsnm{Zhang}, \binits{L.}}:
Score attack: {A} lower bound technique for optimal differentially private
  learning.
arXiv.
arXiv:2303.07152
(2023).
\url{https://arxiv.org/abs/2303.07152}
Accessed 2025-09-12
\end{botherref}
\endbibitem

%
\bibitem[\protect\citeauthoryear{Duchi and
  Ruan}{2024}]{duchi2024_RightComplexity}
\begin{barticle}
\bauthor{\bsnm{Duchi}, \binits{J.C.}},
\bauthor{\bsnm{Ruan}, \binits{F.}}:
\batitle{The right complexity measure in locally private estimation: {It} is
  not the {Fisher} information}.
\bjtitle{The Annals of Statistics}
\bvolume{52}(\bissue{1}),
\bfpage{1}--\blpage{51}
(\byear{2024})
\doiurl{10.1214/22-AOS2227} .
Accessed 2026-06-02
\end{barticle}
\endbibitem

%
\bibitem[\protect\citeauthoryear{Dwork and
  Roth}{2014}]{dwork2014_AlgorithmicFoundations}
\begin{barticle}
\bauthor{\bsnm{Dwork}, \binits{C.}},
\bauthor{\bsnm{Roth}, \binits{A.}}:
\batitle{The algorithmic foundations of differential privacy}.
\bjtitle{Foundations and Trends® in Theoretical Computer Science}
\bvolume{9}(\bissue{3--4}),
\bfpage{211}--\blpage{407}
(\byear{2014})
\doiurl{10.1561/0400000042} .
Accessed 2024-05-31
\end{barticle}
\endbibitem

%
\bibitem[\protect\citeauthoryear{Dwork
  et~al.}{2006}]{dwork2006_CalibratingNoise}
\begin{bchapter}
\bauthor{\bsnm{Dwork}, \binits{C.}},
\bauthor{\bsnm{McSherry}, \binits{F.}},
\bauthor{\bsnm{Nissim}, \binits{K.}},
\bauthor{\bsnm{Smith}, \binits{A.}}:
\bctitle{Calibrating noise to sensitivity in private data analysis}.
In: \bbtitle{Theory of Cryptography}.
\bsertitle{Lecture Notes in Computer Science},
vol. \bseriesno{3876},
pp. \bfpage{265}--\blpage{284}.
\bpublisher{Springer}
(\byear{2006}).
\doiurl{10.1007/11681878_14}
\end{bchapter}
\endbibitem

%
\bibitem[\protect\citeauthoryear{Geng et~al.}{2020}]{geng2020_TightAnalysis}
\begin{bchapter}
\bauthor{\bsnm{Geng}, \binits{Q.}},
\bauthor{\bsnm{Ding}, \binits{W.}},
\bauthor{\bsnm{Guo}, \binits{R.}},
\bauthor{\bsnm{Kumar}, \binits{S.}}:
\bctitle{Tight analysis of privacy and utility tradeoff in approximate
  differential privacy}.
In: \bbtitle{Proceedings of the Twenty-Third International Conference on
  Artificial Intelligence and Statistics}.
\bsertitle{Proceedings of Machine Learning Research},
vol. \bseriesno{108},
pp. \bfpage{89}--\blpage{99}.
\bpublisher{PMLR}
(\byear{2020}).
\burl{https://proceedings.mlr.press/v108/geng20a.html}
\end{bchapter}
\endbibitem

%
\bibitem[\protect\citeauthoryear{Hardt and
  Talwar}{2010}]{hardt2009_GeometryDifferential}
\begin{bchapter}
\bauthor{\bsnm{Hardt}, \binits{M.}},
\bauthor{\bsnm{Talwar}, \binits{K.}}:
\bctitle{On the geometry of differential privacy}.
In: \bbtitle{Proceedings of the Forty-Second ACM Symposium on Theory of
  Computing},
pp. \bfpage{705}--\blpage{714}.
\bpublisher{Association for Computing Machinery}
(\byear{2010}).
\doiurl{10.1145/1806689.1806786}
\end{bchapter}
\endbibitem

%
\bibitem[\protect\citeauthoryear{Huang
  et~al.}{2021}]{huang2021_InstanceOptimalMean}
\begin{bchapter}
\bauthor{\bsnm{Huang}, \binits{Z.}},
\bauthor{\bsnm{Liang}, \binits{Y.}},
\bauthor{\bsnm{Yi}, \binits{K.}}:
\bctitle{Instance-optimal mean estimation under differential privacy}.
In: \bbtitle{Advances in Neural Information Processing Systems},
vol. \bseriesno{34},
pp. \bfpage{25993}--\blpage{26004}
(\byear{2021}).
\burl{https://proceedings.neurips.cc/paper/2021/hash/da54dd5a0398011cdfa50d559c2c0ef8-Abstract.html}
\end{bchapter}
\endbibitem

%
\bibitem[\protect\citeauthoryear{Huber}{1964}]{huber1964_RobustLocation}
\begin{barticle}
\bauthor{\bsnm{Huber}, \binits{P.J.}}:
\batitle{Robust estimation of a location parameter}.
\bjtitle{The Annals of Mathematical Statistics}
\bvolume{35}(\bissue{1}),
\bfpage{73}--\blpage{101}
(\byear{1964})
\doiurl{10.1214/aoms/1177703732}
\end{barticle}
\endbibitem

%
\bibitem[\protect\citeauthoryear{Kulesza
  et~al.}{2024}]{kulesza2024_MeanEstimationa}
\begin{bchapter}
\bauthor{\bsnm{Kulesza}, \binits{A.}},
\bauthor{\bsnm{Suresh}, \binits{A.T.}},
\bauthor{\bsnm{Wang}, \binits{Y.}}:
\bctitle{Mean estimation in the add-remove model of differential privacy}.
In: \bbtitle{Proceedings of the 41st International Conference on Machine
  Learning}.
\bsertitle{Proceedings of Machine Learning Research},
vol. \bseriesno{235},
pp. \bfpage{25642}--\blpage{25661}.
\bpublisher{PMLR}
(\byear{2024}).
\burl{https://proceedings.mlr.press/v235/kulesza24a.html}
Accessed 2026-05-17
\end{bchapter}
\endbibitem

%
\bibitem[\protect\citeauthoryear{Kulesza
  et~al.}{2025}]{kulesza2025_GeneralStaircasea}
\begin{bchapter}
\bauthor{\bsnm{Kulesza}, \binits{A.}},
\bauthor{\bsnm{Suresh}, \binits{A.T.}},
\bauthor{\bsnm{Wang}, \binits{Y.}}:
\bctitle{General staircase mechanisms for optimal differential privacy}.
In: \bbtitle{Proceedings of {The} 28th {International} {Conference} on
  {Artificial} {Intelligence} And {Statistics}}.
\bsertitle{Proceedings of Machine Learning Research},
vol. \bseriesno{258},
pp. \bfpage{4564}--\blpage{4572}.
\bpublisher{PMLR}
(\byear{2025}).
\burl{https://proceedings.mlr.press/v258/kulesza25a.html}
Accessed 2026-05-17
\end{bchapter}
\endbibitem

%
\bibitem[\protect\citeauthoryear{Rohde and
  Steinberger}{2020}]{rohde2020_GeometrizingRates}
\begin{barticle}
\bauthor{\bsnm{Rohde}, \binits{A.}},
\bauthor{\bsnm{Steinberger}, \binits{L.}}:
\batitle{Geometrizing rates of convergence under local differential privacy
  constraints}.
\bjtitle{The Annals of Statistics}
\bvolume{48}(\bissue{5}),
\bfpage{2646}--\blpage{2670}
(\byear{2020})
\doiurl{10.1214/19-AOS1901}
\end{barticle}
\endbibitem

%
\bibitem[\protect\citeauthoryear{Ruckdeschel and
  Rieder}{2004}]{ruckdeschel2004_OptimalInfluence}
\begin{barticle}
\bauthor{\bsnm{Ruckdeschel}, \binits{P.}},
\bauthor{\bsnm{Rieder}, \binits{H.}}:
\batitle{Optimal influence curves for general loss functions}.
\bjtitle{Statistics \& Decisions}
\bvolume{22}(\bissue{3}),
\bfpage{201}--\blpage{223}
(\byear{2004})
\doiurl{10.1524/stnd.22.3.201.57067}
\end{barticle}
\endbibitem

%
\bibitem[\protect\citeauthoryear{Smith}{2011}]{smith2011_PrivacyPreserving}
\begin{bchapter}
\bauthor{\bsnm{Smith}, \binits{A.}}:
\bctitle{Privacy-preserving statistical estimation with optimal convergence
  rates}.
In: \bbtitle{Proceedings of the Forty-Third Annual ACM Symposium on Theory of
  Computing},
pp. \bfpage{813}--\blpage{822}.
\bpublisher{ACM}
(\byear{2011}).
\doiurl{10.1145/1993636.1993743}
\end{bchapter}
\endbibitem

%
\bibitem[\protect\citeauthoryear{Steinberger}{2024}]{steinberger2024_EfficiencyLocal}
\begin{barticle}
\bauthor{\bsnm{Steinberger}, \binits{L.}}:
\batitle{Efficiency in local differential privacy}.
\bjtitle{The Annals of Statistics}
\bvolume{52}(\bissue{5}),
\bfpage{2139}--\blpage{2166}
(\byear{2024})
\doiurl{10.1214/24-AOS2425}
\end{barticle}
\endbibitem

%
\bibitem[\protect\citeauthoryear{Takakura}{2026}]{takakura2026_InstanceOptimalMoment}
\begin{botherref}
\oauthor{\bsnm{Takakura}, \binits{S.}}:
Instance-Optimal Moment Estimation in the Add-Remove Model of Differential
  Privacy.
arXiv:2611.25425
(2026).
\doiurl{10.48550/arXiv.2611.25425}
\end{botherref}
\endbibitem

%
\bibitem[\protect\citeauthoryear{Takakura
  et~al.}{2026}]{takakura2025_OptimalVariance}
\begin{bchapter}
\bauthor{\bsnm{Takakura}, \binits{S.}},
\bauthor{\bsnm{Liew}, \binits{S.P.}},
\bauthor{\bsnm{Hasegawa}, \binits{S.}}:
\bctitle{Optimal variance and covariance estimation under differential privacy
  in the add-remove model and beyond}.
In: \bbtitle{Proceedings of The 29th International Conference on Artificial
  Intelligence and Statistics}.
\bsertitle{Proceedings of Machine Learning Research},
vol. \bseriesno{300},
pp. \bfpage{595}--\blpage{603}.
\bpublisher{PMLR}
(\byear{2026}).
\burl{https://proceedings.mlr.press/v300/takakura26b.html}
Accessed 2026-05-17
\end{bchapter}
\endbibitem

%
\bibitem[\protect\citeauthoryear{van~der
  Vaart}{1998}]{vaart1998_AsymptoticStatistics}
\begin{bbook}
\bauthor{\bparticle{van~der} \bsnm{Vaart}, \binits{A.W.}}:
\bbtitle{Asymptotic {Statistics}},
\bedition{1}st edn.
\bpublisher{Cambridge University Press}
(\byear{1998}).
\doiurl{10.1017/CBO9780511802256}
\end{bbook}
\endbibitem

\end{thebibliography}
\end{document}